\documentclass[12pt,letterpaper]{amsart}

\usepackage{amsmath,amssymb,amsfonts,amsthm}
\usepackage{mathrsfs}
\usepackage{enumerate}
\usepackage{tikz}
\usetikzlibrary{arrows.meta}

\usepackage[hidelinks]{hyperref}

\makeatletter

\renewcommand\subsection{%
  \@ifstar{\subsection@star}{\subsection@nostar}%
}

\newcommand{\subsection@nostar}[1]{%
  \par\addvspace{.70\baselineskip}%
  \refstepcounter{subsection}%
  \addcontentsline{toc}{subsection}{\protect\numberline{\thesubsection}#1}%
  \noindent{\normalfont\normalsize \thesubsection.\quad{\bfseries #1.}}%
  \par\nobreak\vspace{.05\baselineskip}%
  \@afterindentfalse\@afterheading
}

\newcommand{\subsection@star}[1]{%
  \par\addvspace{.70\baselineskip}%
  \noindent{\normalfont\normalsize{\bfseries #1.}}%
  \par\nobreak\vspace{.05\baselineskip}%
  \@afterindentfalse\@afterheading
}

\renewcommand\subsubsection{%
  \@ifstar{\subsubsection@star}{\subsubsection@nostar}%
}

\newcommand{\subsubsection@nostar}[1]{%
  \par\addvspace{.55\baselineskip}%
  \refstepcounter{subsubsection}%
  \addcontentsline{toc}{subsubsection}{\protect\numberline{\thesubsubsection}#1}%
  \noindent{\normalfont\normalsize \thesubsubsection.\quad{\bfseries #1.}}%
  \par\nobreak\vspace{.05\baselineskip}%
  \@afterindentfalse\@afterheading
}

\newcommand{\subsubsection@star}[1]{%
  \par\addvspace{.55\baselineskip}%
  \noindent{\normalfont\normalsize{\bfseries #1.}}%
  \par\nobreak\vspace{.05\baselineskip}%
  \@afterindentfalse\@afterheading
}

\makeatother

\numberwithin{equation}{section}
\newtheorem{theorem}{Theorem}[section]
\newtheorem{lemma}[theorem]{Lemma}
\newtheorem{proposition}[theorem]{Proposition}
\newtheorem{corollary}[theorem]{Corollary}

\theoremstyle{definition}
\newtheorem{assumptions}[theorem]{Assumptions}
\newtheorem{definition}[theorem]{Definition}
\newtheorem{example}[theorem]{Example}

\theoremstyle{remark}
\newtheorem{remark}[theorem]{Remark}

\newcommand{\R}{\mathbb R}
\newcommand{\N}{\mathbb N}
\newcommand{\e}{\varepsilon}
\newcommand{\supp}{\operatorname{supp}}
\newcommand{\g}{\mathfrak{g}}

\title[On the singular gradient flow of the Carnot--Carath\'eodory distance]{On the singular gradient flow of the Carnot--Carath\'eodory distance function}

\author[MARIANNA CHATZAKOU]{MARIANNA CHATZAKOU}

\address{Department of Mathematics: Analysis, Logic and Discrete Mathematics, Ghent University, Krijgslaan 281, Building S8, B 9000 Ghent, Belgium}
\email{marianna.chatzakou@ugent.be}

\begin{document}

\begin{abstract}
In the Euclidean and in the Riemannian setting, the singular set of the distance function from the
boundary of a bounded open set is invariant under the generalised gradient flow for all times. We show
that this fails in general in sub-Riemannian geometry (already in the first Heisenberg group
$\mathbb H^1$), while local invariance still holds in Carnot groups of step 2. To the best of our knowledge, this is the first work that constructs and studies the so-called
generalised characteristics, i.e.\ the curves along which singularities propagate, in the sub-Riemannian setting.

Developing a
notion of Fr\'echet superdifferential on Carnot groups (horizontal Fr\'echet superdifferential), we
construct generalised characteristics of $h$-semiconcave functions, issued from every
point. In Carnot groups of step $2$, we consider the Carnot--Carath\'eodory distance $\nu$ from the
boundary of a bounded open set $\Omega$, with no regularity assumption on $\partial\Omega$, and we
construct generalised characteristics issued from every point in $\Omega$. Every such curve issued from
$x_0\in\Omega$ reaches in finite time the set $\Sigma_H(\nu)$ of the points where $\nu$ is not horizontally differentiable,
and we show that if $x_0\in\Sigma_H(\nu)$, it remains in $\Sigma_H(\nu)$ for
some time. This local invariance cannot be improved: in $\mathbb H^1$ we give an explicit $\Omega$ and a
generalised characteristic which starts from $\Sigma_H(\nu)$ and is not in $\Sigma_H(\nu)$ at a later
time. Finally, in $\mathbb H^1$ we give a geometric condition which characterises when the invariance
for all times holds in an open set in which $\nu$ is the minimum of two smooth distance functions.
In this setting, singularity can be lost only at isolated times.
\end{abstract}



\maketitle

\tableofcontents

\section{Introduction}

The study of the eikonal equation in the sub-Riemannian setting, and in particular of the behaviour of
the Carnot--Carath\'eodory distance, is well-developed. However, as far as we know, the so-called
generalised characteristics and the propagation of singularities along them have so far not been understood
in the sub-Riemannian setting. In contrast, in the Euclidean and in the Riemannian setting this topic is well-understood.
 In particular, Albano, Cannarsa, Nguyen and Sinestrari \cite{ACNS13} proved that the
singular set of the distance function from the boundary of a bounded open set $\Omega$ is invariant under
the generalised gradient flow for all times, and, as an application, that $\Omega$ has the same homotopy
type as the singular set.

In this paper we show that this invariance fails in general in sub-Riemannian geometry, already in the
first Heisenberg group $\mathbb H^1$, while local invariance still holds in Carnot groups of step 2. More precisely, our main results are the following.
\begin{itemize}
\item We manage to construct generalised
characteristics of $h$-semiconcave functions on Carnot groups, issued from every point; see
Theorem~\ref{thm:selected-eikonal-branch}. We achieve this via the introduction of a horizontal Fr\'echet superdifferential in this setting, the theory on which we develop.
\item In Carnot groups of step $2$, for the Carnot--Carath\'eodory distance $\nu$ from the boundary of a
bounded open set $\Omega$, with no regularity assumption on $\partial\Omega$, we construct a piecewise
generalised characteristic of $\nu$ issued from every point of $\Omega$. Every such curve reaches in finite
time the set $\Sigma_H(\nu)$ of the points where $\nu$ is not horizontally differentiable, and, if it is
issued from a point already in $\Sigma_H(\nu)$, it remains in $\Sigma_H(\nu)$ for some time; see
Theorem~\ref{thm:step2-distance}.
\item This local invariance cannot be improved: in $\mathbb H^1$ we give an explicit $\Omega$ and a
piecewise generalised characteristic of $\nu$ which starts from $\Sigma_H(\nu)$ and is not in
$\Sigma_H(\nu)$ at a later time; see Proposition~\ref{prop:two-branch-example} and
Section~\ref{sec:topology}.
\item In $\mathbb H^1$, in any open set in which $\nu$ is the minimum of two smooth distance functions, we
give a geometric condition which characterises when the invariance for all times holds, and we show that
singularity can be lost only at isolated times; see Theorem~\ref{thm:two-branch-criterion}.
\item In $\mathbb H^1$, unlike in $\R^n$, the singular set $\Sigma_H(\nu)$ is in general different from the
set $M(\Omega)$ of the points of $\Omega$ with at least two nearest points on $\partial\Omega$; see
Proposition~\ref{prop:M-vs-Sigma}. In Section~\ref{sec:topology} we discuss the consequences for the
homotopy type of $\Omega$, in comparison with \cite[Theorem~6]{ACNS13}.
\end{itemize}
Let us now recall in more detail what is known in the Euclidean and in the Riemannian setting.

\subsubsection*{The Euclidean and Riemannian case}

In the Euclidean setting the distance function from the boundary of a bounded open set $\Omega\subset\R^n$, with no regularity assumption on $\partial\Omega$,
i.e.\ the function
\[
d_{\partial\Omega}(x):=\min_{y\in\partial\Omega}|x-y|,\qquad x\in\Omega,
\]
is $1$-Lipschitz, hence differentiable at a.e.\ $x\in\Omega$. If $d_{\partial\Omega}$ is differentiable at
$x\in\Omega$ and $y\in\partial\Omega$ is a nearest point to $x$, then we have 
\[
\nabla d_{\partial\Omega}(x)=\frac{x-y}{|x-y|} ,
\]
and so  $d_{\partial\Omega}$ satisfies the eikonal equation
\[
|\nabla d_{\partial\Omega}(x)|=1\qquad\text{at every } x\in\Omega \text{ at which } d_{\partial\Omega}
\text{ is differentiable},
\]
that is, almost everywhere in $\Omega$. Consequently, the set 
\[
\Sigma(d_{\partial\Omega}):=\{x\in\Omega:\ d_{\partial\Omega}\text{ is not differentiable at }x\},
\]
which is usually called  the singular set of $d_{\partial\Omega}$, has measure zero. Moreover, $d_{\partial\Omega}$ is a typical example of a function which  is locally semiconcave in
$\Omega$, and $x\in\Sigma(d_{\partial\Omega})$ if and only if $x$ has at least two nearest points on
the boundary of $\Omega$, $\partial\Omega$; see e.g.\ \cite[Proposition~2.2.2 and Corollary~3.4.5]{CS04}.

The propagation of the singularities of semiconcave functions has been studied for a long time,
see, for example, the works of Cannarsa and Soner \cite{CS87}, of Ambrosio, Cannarsa and Soner
\cite{ACS93} and of Albano and Cannarsa \cite{AC99}, and the monograph of Cannarsa and
Sinestrari \cite{CS04}. For semiconcave solutions $u$ of Hamilton--Jacobi equations
$H(x,u,Du)=0$, with $H$ convex in the last variable, Albano and Cannarsa \cite{AC02} proved that, under
suitable conditions, the singularities propagate along generalised characteristics, see also the work of Yu
\cite{Y06} which, among other things, provides a simpler proof. For the eikonal equation, the generalised characteristics are the Lipschitz arcs $\gamma$
satisfying $\dot\gamma(t)\in D^+u(\gamma(t))$ for a.e.\ $t$, where $D^+u$ is the superdifferential of $u$.
Later, Cannarsa and Yu \cite[Theorem~3.2 and Example~3.6]{CY09} proved that, if $u:\Omega\to\R$ is bounded,
Lipschitz continuous and semiconcave with linear modulus, see \cite[(2.4)]{CY09}, then for every
point $x_0$${}\in\Omega$ there is such an arc $\gamma$ starting at $x_0$, that is, $\gamma(0)=x_0$. Moreover, the
right derivative of $\gamma$ at $0$ is the element of minimal norm of $D^+u(x_0)$, see
Theorem~\ref{thm:CY} below.

For $u=d_{\partial\Omega}$ the differential inclusion
\begin{equation}\label{eq:intro-flow}
\dot\gamma(t)\in D^+d_{\partial\Omega}(\gamma(t))\qquad\text{for a.e.\ }t\ge0
\end{equation}
is called the generalised gradient flow. Albano, Cannarsa, Nguyen and Sinestrari \cite{ACNS13} studied it
when $\Omega$ is a bounded open subset of $\R^n$ or of a complete Riemannian manifold.
In the second case $d_{\partial\Omega}$ is the Riemannian distance from $\partial\Omega$. In particular, they proved that for every $x\in\Omega$ there is a unique
 generalised gradient flow $\gamma_x:[0,\infty)\to\Omega$ with $\gamma_x(0)=x$, see \cite[Theorem~4]{ACNS13}. They also proved that the singular set is invariant
under this flow, that is, we have the implication
\begin{equation}\label{eq:intro-invariance}
\gamma_x(t_0)\in\Sigma(d_{\partial\Omega})\quad\Longrightarrow\quad
\gamma_x(t)\in\Sigma(d_{\partial\Omega})\quad\text{for every }t\ge t_0 ,
\end{equation}
see \cite[Theorem~5]{ACNS13}. Before \cite{ACNS13}, it was only known that a generalised
characteristic which starts from a point of $\Sigma(d_{\partial\Omega})$ remains in
$\Sigma(d_{\partial\Omega})$ for some time, see \cite[Corollary~3.3]{CY09}. As an application, they showed that $\Omega$ has the same homotopy type as
$\Sigma(d_{\partial\Omega})$, see \cite[Theorem~6]{ACNS13}. For $\Omega\subset\R^n$ this is a theorem of
Lieutier \cite[Theorem~4.19]{Lie04}. For further results on the topology of singular sets and of the cut
locus we refer to \cite{Alb15,CCF17,CCF21}. For an overview of the propagation of singularities and  its connections to weak KAM theory, optimal transport and mean field control,  we refer
to the surveys \cite{CC21,CH26}.

\subsubsection*{The sub-Riemannian case}

The aim of this paper is to study the counterpart of \eqref{eq:intro-flow} and of
\eqref{eq:intro-invariance} in sub-Riemannian geometry. More precisely, we replace the Euclidean distance
with the Carnot--Carath\'eodory distance $d_{CC}$, and for a bounded open set $\Omega$ of a Carnot
group $G$ we consider the function
\[
\nu(x):=d_{CC}(x,\partial\Omega)=\min_{y\in\partial\Omega}d_{CC}(x,y),\qquad x\in\Omega .
\]
As in the Euclidean case, $\nu$ is $1$-Lipschitz with respect to $d_{CC}$, and so it is
horizontally differentiable at a.e.\ $x\in\Omega$, that is, the derivatives
$X_1\nu(x),\dots,X_m\nu(x)$ of $\nu$ along the horizontal vector fields $X_1,\dots,X_m$ of $G$
exist, see \cite[Theorem~2.5]{MSC01}. Moreover, $\nu$ satisfies the horizontal eikonal equation
\[
|\nabla_H\nu(x)|=1\qquad\text{for a.e.\ } x\in\Omega,
\]
where $\nabla_H\nu=(X_1\nu,\dots,X_m\nu)$ is the horizontal gradient of $\nu$, see
\cite[Theorem~3.1]{MSC01}. Note that the horizontal eikonal equation $|\nabla_Hu|=1$ is of the form
$H(x,Du)=0$ with $H(x,p)=\sum_{j=1}^m\langle p,X_j(x)\rangle^2-1$.

There are several reasons why the study of this problem is more involved in the sub-Riemannian
setting. First, the function $\nu$ is in general not semiconcave in the Euclidean sense. Indeed, in
a Carnot group of step $2$ which has abnormal minimising curves,  the function $d_{CC}(\cdot,y)$ is not locally semiconcave in the Euclidean sense in
$G\setminus\{y\}$, see \cite[Theorem~1.1]{MM16}. In particular, one can only expect semiconcavity along the
horizontal directions, see \cite[Proposition~6.5]{DLZ25}, and in Carnot groups of step $3$ even this
may fail, see Remark~\ref{rem:not-general-carnot} on the Engel group.

Second, for the Hamiltonian $H$ of the horizontal eikonal equation given above, the function
$H(x,\cdot)$ is constant along straight lines. For example, in the first Heisenberg group
$\mathbb H^1$, where $X_1=\partial_x-\frac y2\partial_z$ and $X_2=\partial_y+\frac x2\partial_z$, we have
\[
H(\xi,p)=\Bigl(p_1-\frac y2p_3\Bigr)^2+\Bigl(p_2+\frac x2p_3\Bigr)^2-1,\qquad
\xi=(x,y,z),\ p=(p_1,p_2,p_3)\in\R^3,
\]
and
\[
H(\xi,p+t\lambda)=H(\xi,p)\qquad\text{for all } t\in\R,
\]
where $\lambda=\bigl(\frac y2,-\frac x2,1\bigr)$. Hence every level set of $H(\xi,\cdot)$ contains
straight lines. On the other hand, the results of \cite{Y06,CY09}
assume that the level sets of the Hamiltonian do not contain any line segment, see
\cite[Section~1]{Y06} and \cite[Section~3]{CY09}.

Third, the inequalities given by $h$-semiconcavity hold only along horizontal segments, see
Proposition~\ref{prop:general.semiconcavity}(3). We recall that two points $x,y\in G$ are joined by a horizontal
segment only if $x^{-1}\cdot y\in\mathcal H_e$, where $\mathcal H_e:=\exp(V_1)$, see
Section~\ref{sec2} for the relevant definitions. For the points $\gamma(t)$ and
$\tilde\gamma(t)$ of two generalised characteristics $\gamma$ and $\tilde\gamma$ the condition
$\gamma(t)^{-1}\cdot\tilde\gamma(t)\in\mathcal H_e$ is in general not true. For this reason the argument
which gives the uniqueness and the continuous dependence on the
initial point of the solutions of the generalised gradient flow \eqref{eq:intro-flow}, see
\cite[Lemma~1]{ACNS13}, does not apply in our case, see Section~\ref{sec:topology}. A further difference, which concerns the minimising geodesics of
$\mathbb H^1$, is explained in Subsection~\ref{subsec:main-results} and, in more detail, in
Section~\ref{sec:heisenberg}.

Let us briefly recall some related known results in the sub-Riemannian setting. In
\cite[Theorem~4.1]{ACS18a} the authors prove that, for vector fields which satisfy H\"ormander's
condition and for a bounded open set $\Omega\subset\R^n$ with $C^\infty$ boundary, the corresponding
Carnot--Carath\'eodory distance from $\partial\Omega$ is locally semiconcave in $\Omega$ if and only if
it is locally Lipschitz continuous, where here both notions are in the Euclidean sense. If this distance is locally semiconcave, Albano
\cite[Theorem~5.2]{Alb17} states that $\Omega$ has the same homotopy type as its singular support,
which has  measure zero \cite[Theorem~1.2]{ACS18b}. For a bounded open set $\Omega$ of $\mathbb H^1$ with $C^\infty$ boundary, $\nu$ is smooth near every
point $p\in\partial\Omega$ at which the tangent plane of $\partial\Omega$ is not horizontal, that is, it is
not spanned by $X_1(p)$ and $X_2(p)$, see \cite[Theorem~1.1]{AF07} and \cite[Theorem~4.2]{Rit21}.
On the other hand, near every characteristic point of $\partial\Omega$, that is, a point at which the
tangent plane of $\partial\Omega$ is horizontal, there are points of $\Omega$ with more than one
nearest point on $\partial\Omega$, see \cite[Corollary~3.14]{Rit21}. Dragoni, Liu and Zhang \cite[Theorem~1.1]{DLZ25} proved that in a Carnot
group $G$ of step $2$ the function $d_{CC}^{2}(\cdot,y)$, for some $y \in G$, is $h$-semiconcave in
$G$ and  applied this result to prove the $h$-semiconcavity of
the viscosity solutions of a class of evolutive Hamilton--Jacobi equations, see
\cite{DLZ25}. We note that  $h$-semiconcavity is the semiconcavity along the horizontal
directions, see Definition~\ref{DEF:h-semiconcave}. This notion goes back to Bardi and Dragoni
\cite{BD11}.

\subsection{Statement of the main results}\label{subsec:main-results}

Let $G$ be a Carnot group, with the notation of Section~\ref{sec2}. We briefly recall the notation used in the three definitions below. The Lie algebra of $G$ is stratified as $\g=V_1\oplus\cdots\oplus V_r$, we set $m:=\dim V_1$, and $X_1,\dots,X_m$ is a fixed orthonormal basis of $V_1$, identified with the corresponding left-invariant vector fields. We denote $H_e:=V_1$ and $\mathcal H_e:=\exp(H_e)\subset G$, and for $h=\exp(v)\in\mathcal H_e$ we set $|h|:=|v|$ and $\tau h:=\exp(\tau v)$, $\tau\in\R$. For $x\in G$, $L_x(y):=x\cdot y$ is the left translation by $x$, and $H_x:=(dL_x)_eH_e$. We start with three definitions. The first one goes back to Bardi and Dragoni
\cite[Definition~5.3]{BD11}, see also \cite[Definition~2.17]{DLZ25}.

\begin{definition}[$h$-semiconcavity]\label{DEF:h-semiconcave}
Given an open set $\Omega \subset G$, and $u : \Omega \to \R$ lower semicontinuous, we say that
$u$ is \textit{$h$-semiconcave} if there exists $C\geq 0$ such that
\begin{equation}\label{def.semiconcave}
 u(p \cdot h)+u(p \cdot h^{-1})-2u(p)\leq C |h|^2,
\end{equation}
for all $p \in \Omega$ and all $h \in \mathcal H_e$ such that $p\cdot\tau h\in\Omega$ for every
$\tau\in[-1,1]$. We say that $u$ is \emph{locally $h$-semiconcave} in $\Omega$ if it is
$h$-semiconcave in every open set $V\Subset\Omega$.
\end{definition}

The following notion, which we introduce in this paper, is the sub-Riemannian counterpart of the
Fr\'echet superdifferential of a function on $\R^n$, see e.g.\ \cite[Section~3.1]{CS04}. In this
definition, only the increments along the horizontal directions are tested, and the elements of the
horizontal Fr\'echet superdifferential of a function at a point $x$ are covectors on the horizontal
space $H_x$.

\begin{definition}[Horizontal Fr\'echet superdifferential]\label{def:hor.frechet.superd_alt}
Let $\Omega\subset G$ be open, $u:\Omega\to\mathbb{R}$ and $x\in\Omega$.
We define
\[
D_H^+u(x):=\left\{p_x\in H_x^*:
\limsup_{\substack{v\to 0\\ v\in H_e}}
\frac{u(x\cdot\exp(v))-u(x)-\langle p_x,(dL_x)_e v\rangle}{|v|}
\le 0\right\},
\]
where $\langle\cdot,\cdot\rangle$ denotes the duality pairing between $H_x^*$ and $H_x$.
\end{definition}

\begin{definition}[Horizontal differentiability]\label{def:hor-diff}
Let $\Omega\subset G$ be open, $u:\Omega\to\R$ and $x\in\Omega$. We say that $u$ is
\emph{horizontally differentiable} at $x$ if the derivatives
\[
X_ju(x):=\frac{d}{dt}\Big|_{t=0}u\bigl(x\cdot\exp(tX_j)\bigr),\qquad j=1,\dots,m,
\]
exist. In that case the \emph{horizontal gradient (or subgradient)} is defined as
\[\nabla_H u(x):=(X_1u(x),\dots,X_mu(x))\in\R^m.\]
We identify $\nabla_H u(x)$ with the covector in $H_x^*$ mapping $X_j(x)$ to $X_ju(x)$. We denote by
\[
\Sigma_H(u):=\{x\in\Omega:\ u\text{ is not horizontally differentiable at }x\}
\]
the singular set of $u$.
\end{definition}

We endow $H_x$ with the inner product for which $X_1(x),\dots,X_m(x)$ is an orthonormal basis, we denote
by $|\cdot|$ the induced norms on $H_x$ and on $H_x^*$, and for $p\in H_x^*$ we set
\begin{equation}\label{eq:sharp}
p^\sharp:=\sum_{i=1}^m\langle p,X_i(x)\rangle\,X_i(x)\in H_x .
\end{equation}
Notice that $(dL_{x^{-1}})_x\bigl(\sum_{i=1}^ma_iX_i(x)\bigr)=\sum_{i=1}^ma_iX_i(e)\in V_1$ for all
$a_1,\dots,a_m\in\R$. As in the Euclidean case, if $u$ is $h$-semiconcave, then for every $x\in\Omega$
the set $D_H^+u(x)$ is
nonempty, compact and convex, and $x\in\Sigma_H(u)$ if and only if $D_H^+u(x)$ is not a singleton, see
Proposition~\ref{prop:general.semiconcavity}. In particular, $D_H^+u(x)$ has exactly one element of
minimal norm. Finally, we note that Lipschitz continuity of curves in $G$ is meant with respect to the
Euclidean distance in the exponential coordinates of Section~\ref{sec2}.\footnote{Since
the curves in Theorems~\ref{thm:selected-eikonal-branch} and~\ref{thm:step2-distance} satisfy
$\dot\gamma(t)\in H_{\gamma(t)}$ for a.e.\ $t$, they are also locally Lipschitz continuous with respect
to $d_{CC}$.} Our first result
is the following.

\begin{theorem}\label{thm:selected-eikonal-branch}
Let $G$ be a Carnot group and let $\Omega\subset G$ be an open set.
Let $u:\Omega\to\R$ be $h$-semiconcave, let $x_0\in\Omega$, and let $p_0$ be the element of minimal
norm of $D_H^+u(x_0)$. Then there exist $\tau>0$ and a Lipschitz continuous curve
$\gamma:[0,\tau]\to\Omega$ with $\gamma(0)=x_0$ such that
\begin{enumerate}
\item For a.e.\ $t\in[0,\tau]$,
\begin{equation}\label{eq:selected-inclusion}
\dot\gamma(t)\in\bigl\{p^\sharp:\ p\in D_H^+u(\gamma(t))\bigr\}.
\end{equation}
\item The right derivative $\dot\gamma_+(0)$ exists and $\dot\gamma_+(0)=p_0^\sharp$.
\item We have
\begin{equation}\label{eq:selected-control-limit}
\lim_{t\to0^+}\operatorname*{ess\,sup}_{s\in[0,t]}
\bigl|(dL_{\gamma(s)^{-1}})_{\gamma(s)}\dot\gamma(s)-(dL_{x_0^{-1}})_{x_0}p_0^\sharp\bigr|=0 .
\end{equation}
\item The function $t\mapsto u(\gamma(t))$ is nondecreasing on $[0,\tau]$.
\end{enumerate}
Moreover, for every compact set $K\subset\Omega$ there is $\tau_K>0$ such that, for every $x_0\in K$, the
above holds with $\tau=\tau_K$.
\end{theorem}

\noindent Following the terminology of \cite{ACNS13} (see also \cite{CY09}), we call a curve $\gamma$ as in
Theorem~\ref{thm:selected-eikonal-branch} a \emph{generalised characteristic} of $u$ issued from $x_0$.
The inclusion \eqref{eq:selected-inclusion} is the counterpart of
\eqref{eq:intro-flow}. As in \cite{CY09}, see Theorem~\ref{thm:CY} below, the right
derivative of $\gamma$ at $0$ is given by the element of minimal norm.

Let now $\Omega\subset G$ be a bounded open set and let $\nu=d_{CC}(\cdot,\partial\Omega)$. If $G$ has
step $2$, then $\nu$ is locally $h$-semiconcave in $\Omega$, see
Proposition~\ref{prop:dK-local-h-semiconcave}. Hence, for every $x_0\in\Omega$, applying
Theorem~\ref{thm:selected-eikonal-branch} locally to $\nu$ gives a generalised characteristic of $\nu$
issued from $x_0$. By the last part of Theorem~\ref{thm:selected-eikonal-branch}, applied with the compact set $K:=\{x\in\Omega:\ \nu(x)\ge\nu(x_0)\}$, these curves can all be taken on intervals of the same length, and they remain in $K$, since $\nu$ is nondecreasing along them. Hence such curves can be joined one after the other, so that we finally get a locally
Lipschitz curve $\gamma:[0,\infty)\to\Omega$ with $\gamma(0)=x_0$. We call $\gamma$ a
\emph{piecewise generalised characteristic} of $\nu$ issued from $x_0$ if there is a sequence
$0=T_0<T_1<\cdots$ with $T_k\to\infty$ such that, for every $k$, the curve $t\mapsto\gamma(T_k+t)$,
$t\in[0,T_{k+1}-T_k]$, is a generalised characteristic of $\nu$ issued from $\gamma(T_k)$. Our second
result is the following.

\begin{theorem}\label{thm:step2-distance}
Let $G$ be a Carnot group of step $2$, let $\Omega\subset G$ be a bounded open set, and let
$\nu(x):=\min_{y\in\partial\Omega}d_{CC}(x,y)$ for $x\in\Omega$. Then for every $x_0\in\Omega$ there
exists a piecewise generalised characteristic $\gamma:[0,\infty)\to\Omega$ of $\nu$ issued from $x_0$.
Moreover, every such curve $\gamma$ has the following properties.
\begin{enumerate}
\item For a.e.\ $t\ge0$ we have $\dot\gamma(t)\in\bigl\{p^\sharp:\ p\in D_H^+\nu(\gamma(t))\bigr\}$.
\item The function $t\mapsto\nu(\gamma(t))$ is nondecreasing on $[0,\infty)$.
\item There is $T\in[0,\sup_\Omega\nu-\nu(x_0)]$ such that $\gamma(T)\in\Sigma_H(\nu)$.
\item If $x_0\in\Sigma_H(\nu)$, then there is $\sigma>0$ such that $\gamma(t)\in\Sigma_H(\nu)$ for every
$t\in[0,\sigma]$.
\end{enumerate}
\end{theorem}

\noindent We point out that in Theorem~\ref{thm:step2-distance} no regularity of $\partial\Omega$ is
assumed. The assumption on the step of $G$ is used only to ensure that $\nu$ is locally $h$-semiconcave
in $\Omega$, a property which may fail in Carnot groups of step $3$, see
Remark~\ref{rem:not-general-carnot}. By Theorem~\ref{thm:step2-distance}(3), every connected component
of $\Omega$ meets $\Sigma_H(\nu)$, see Corollary~\ref{cor:component-meets-singular}.

Theorem~\ref{thm:step2-distance}(4) gives the invariance of $\Sigma_H(\nu)$ only for small times,
contrary to what one might expect in view of the invariance \eqref{eq:intro-invariance} in the
Euclidean and the Riemannian case. Indeed, in Section~\ref{sec:heisenberg} we show that this is false already in $\mathbb H^1$, the
simplest (non-commutative) Carnot group. Let $\Omega\subset\mathbb H^1$ be a bounded open set, and let $U\subset\Omega$ be an open set in which
$\nu=\min\{d_1,d_2\}$, where $d_1$ and $d_2$ are the Carnot--Carath\'eodory distances from two closed
subsets of $\partial\Omega$, see Assumptions~\ref{ass:two-branches} in Section~\ref{sec:heisenberg}, and assume that $d_1,d_2\in C^2(U)$.
In Theorem~\ref{thm:two-branch-criterion} we prove that every curve in $U$ which satisfies the
inclusion as in Theorem~\ref{thm:step2-distance}(1) and starts from a point of $\Sigma_H(\nu)$ remains in
$\Sigma_H(\nu)$ if and only if the set $\{x\in U:\ d_1(x)=d_2(x)\}$ satisfies a certain geometric condition.
In Proposition~\ref{prop:two-branch-example} we give an explicit bounded open set
$\Omega\subset\mathbb H^1$ for which this condition fails, and as a result, a piecewise generalised
characteristic of $\nu$ that starts from a point of $\Sigma_H(\nu)$ is not in $\Sigma_H(\nu)$ at a
later time.

This is related to the fact that a geodesic of $\mathbb H^1$ is not determined only by its
position and its horizontal velocity at one point, but it also depends on its curvature, a phenomenon
that has been pointed out
also in \cite[Remark~3.8]{Rit21}. In other words, two minimising geodesics from two different points
of $\partial\Omega$ may arrive at the same point $x$ with the same horizontal velocity, and then
$x\notin\Sigma_H(\nu)$, although $x$ has two nearest points on $\partial\Omega$, see
Figure~\ref{fig:euclid-vs-heisenberg} in Section~\ref{sec:heisenberg}.

Finally, in Section~\ref{sec:topology} we compare our results with \cite[Theorem~6]{ACNS13}. The proof of \cite[Theorem~6]{ACNS13} uses the
uniqueness of the curves $\gamma_x$ and their continuous dependence on $x$, the existence of $T>0$ with
$\gamma_x(T)\in\Sigma(d_{\partial\Omega})$ for every $x\in\Omega$, and the invariance
\eqref{eq:intro-invariance}. On the other hand, for $\Sigma_H(\nu)$ in $\mathbb H^1$, the first property is not available,
as explained above, the second holds only in the weaker form of Theorem~\ref{thm:step2-distance}(3),
and the third holds only for small times, see Theorem~\ref{thm:step2-distance}(4). We point out that
$\Sigma_H(\nu)$ is in general different from the set of the points where $\nu$ is not differentiable in
the Euclidean sense, see Remark~\ref{rem:related-results}. Moreover, $\Sigma_H(\nu)$ is contained in
the singular support considered in \cite[Theorem~5.2]{Alb17}, and in general does not coincide with the latter. Concerning the topology, the argument of \cite[Theorem~6]{ACNS13}, which shows that $\Omega$ has the
same homotopy type as $\Sigma(d_{\partial\Omega})$, does not apply to $\Sigma_H(\nu)$. However,
Proposition~\ref{prop:S-in-M} suggests that in $\mathbb H^1$ the set $\Omega$ might have the same
homotopy type as the set $M(\Omega)$ of the points of $\Omega$ with at least two nearest points on
$\partial\Omega$, rather than as $\Sigma_H(\nu)$.

\section{Preliminary definitions and results}\label{sec2}

Let $G$ be a Carnot group of step $r$, that is, a connected and simply
connected nilpotent Lie group whose Lie algebra $\g$ admits a stratification
\[
\g = V_1\oplus\cdots\oplus V_r,\qquad
[V_1,V_j]=V_{j+1}\ \ (1\le j\le r-1),\qquad
[V_1,V_r]=\{0\},\qquad V_r\neq\{0\},
\]
and set $m:=\dim V_1$, the dimension of the first stratum.
We fix an inner product on $V_1$ and let $\{X_1,\dots,X_m\}$ be an orthonormal basis
of $V_1$, identified with the corresponding left-invariant horizontal vector fields.
Since $G$ is connected, simply connected and nilpotent, the exponential map
$\exp:\g\to G$ is a global diffeomorphism. We fix a basis of each stratum $V_2,\dots,V_r$. Together with
$X_1,\dots,X_m$ these bases form a basis of $\g$, and we identify the group $G$ with its Lie algebra $\g\cong\R^n$, $n:=\dim\g$,
via the corresponding exponential coordinates.
In these coordinates the Lebesgue measure is a bi-invariant Haar measure of $G$
(see e.g.\ \cite{BLU07}, \cite{FR16}). Hence, throughout, when we write ``a.e.'' in $G$ we mean with respect to the
Lebesgue measure.
As usual, we identify $\mathfrak g\simeq T_eG$, where $T_eG$ denotes the tangent space at the
identity $e$, by evaluating left-invariant vector fields at $e$. We denote
\[
 H_e := V_1 \subset T_eG,
\qquad
H_x := (dL_x)_e V_1 \subset T_xG \quad (x\in G),
\]
where $L_x(y):=x\cdot y$ is the left translation by $x$, and we denote by $H_x^*$ its dual.
On the group side, $\mathcal H_e$ is defined as
\[
\mathcal H_e := \exp(H_e)\subset G .
\]
Whenever $h\in\mathcal H_e$ we write $h=\exp(v)$ for some  $v\in H_e$, and we use the shorthand
\[
\tau h := \exp(\tau v)=\exp\bigl(\tau\,\exp^{-1}(h)\bigr)\in\mathcal H_e,
\qquad \tau\in\mathbb R.
\]
For $v\in V_1$ we write $|v|:=\langle v,v\rangle^{1/2}$ for the norm induced by the
fixed inner product as above, and for $h=\exp(v)\in\mathcal H_e$ we set
$|h|:=|v|=|\exp^{-1}(h)|$.

For $\lambda\ge0$, the \emph{dilation} $\delta_\lambda:G\to G$ is the map
\[
\delta_\lambda(x):=\bigl(\lambda x^{(1)},\lambda^2x^{(2)},\dots,\lambda^r x^{(r)}\bigr),
\qquad x=\bigl(x^{(1)},\dots,x^{(r)}\bigr)\in G,
\]
where, in the exponential coordinates fixed above, $x^{(j)}\in\R^{n_j}$,
$n_j:=\dim V_j$, denotes the component of $x$ in the $j$-th stratum $V_j$. For
$\lambda>0$ the map $\delta_\lambda$ is a group automorphism. If $h=\exp(v)\in\mathcal H_e$, then $h^{(1)}=v$ and $h^{(j)}=0$
for $j\ge2$, and so $\tau h=\delta_\tau(h)$ for every $\tau\ge0$.
The quantity $Q:=\sum_{j=1}^r j\,n_j$ is called the \emph{homogeneous dimension} of $G$.
Since $\delta_\lambda$ is linear with determinant $\lambda^{Q}$, we have
$|\delta_\lambda(E)|=\lambda^{Q}|E|$ for every measurable $E\subset G$ and $\lambda>0$, where $|E|$
denotes the Lebesgue measure of $E$.
By the Baker--Campbell--Hausdorff formula, the first-stratum component of the group law is
additive, i.e., we have
\[
(x\cdot y)^{(1)}=x^{(1)}+y^{(1)},\qquad x,y\in G.
\]
In particular, if $h=\exp(v)\in\mathcal H_e$, then $|h|=|h^{(1)}|$ and
$(p\cdot h^{\pm1})^{(1)}=p^{(1)}\pm v$ for every $p\in G$. Here the Euclidean norm
of $h^{(1)}\in\R^m$ coincides with $|v|$.

Following the standard terminology, a curve $\gamma:[0,T]\to G$ will be called \emph{horizontal} if it is absolutely continuous and
$\dot\gamma(t)=\sum_{i=1}^m a_i(t)X_i(\gamma(t))$ for a.e.\ $t\in[0,T]$, with
$a=(a_1,\dots,a_m)\in L^1([0,T];\R^m)$. Its length is
$\operatorname{Length}_{CC}(\gamma):=\int_0^T|a(t)|\,dt$, and the \emph{Carnot--Carath\'eodory distance} is defined as
\[
d_{CC}(x,y):=\inf\bigl\{\operatorname{Length}_{CC}(\gamma):\ \gamma:[0,T]\to G
\text{ horizontal},\ \gamma(0)=x,\ \gamma(T)=y\bigr\}.
\]
By Chow  \cite{Chow41} $d_{CC}$ is finite. Additionally, $d_{CC}$ is left-invariant and homogeneous, that is, we have 
$d_{CC}(z\cdot x,z\cdot y)=d_{CC}(x,y)$ and
$d_{CC}(\delta_\lambda(x),\delta_\lambda(y))=\lambda\, d_{CC}(x,y)$ for $\lambda\ge0$.
Moreover, it can easily be verified that 
\begin{equation*}
d_{CC}(e,h)=|h|\qquad\text{for every } h\in\mathcal H_e .
\end{equation*}
For $x\in G$ and $R>0$ we write $B_R(x):=\{y\in G:\ d_{CC}(x,y)<R\}$ for the ball of radius $R$
centred at $x$ with respect to the distance $d_{CC}$. Note that by left-invariance and homogeneity
we have $|B_R(x)|=R^{Q}|B_1(e)|$.

The notion of $h$-concavity in the following definition is the concave counterpart of the notion
of weakly $H$-convex functions, introduced at the same time by Lu, Manfredi and Stroffolini
\cite{LMS04} on the Heisenberg group and by Danielli, Garofalo and Nhieu \cite{DGN03} on general
Carnot groups.

\begin{definition}[$h$-concavity]
Let $\Omega \subset G$ be an open set, and let $u : \Omega \to \R$ be lower semicontinuous.
Then $u$ is called \textit{$h$-concave} if and only if we have
\begin{equation}\label{eq:hconcavity}
u(p \cdot h) + u(p \cdot h^{-1}) - 2u(p) \le 0,
\end{equation}
for every $p \in \Omega$ and every $h \in \mathcal H_e$ such that
\[
[p \cdot h^{-1},\, p \cdot h]
:= \{\, p \cdot \tau h \;\mid\; \tau \in [-1,1] \,\}
\subset \Omega.
\]
\end{definition}

\noindent
Analogously, $u:\Omega\to\R$ is called \textit{$h$-convex} if $-u$ is $h$-concave.

\noindent
The notion of $h$-semiconcavity in Definition~\ref{DEF:h-semiconcave} is equivalent to the following two-point formulation.
Let $u:\Omega\to\R$ be lower semicontinuous. We say that $u$ is $h$-semiconcave
with constant $C\ge0$ if for every $x,y\in\Omega$
with $x^{-1}y\in\mathcal H_e$ such that the horizontal segment
\[
[x,y]_H:=\{\,x\cdot\delta_\lambda(x^{-1}y):\ \lambda\in[0,1] \,\}
\]
is contained in $\Omega$, we have
\begin{equation}\label{eq:hconcavity.B}
u(x_\lambda)\ge (1-\lambda)u(x)+\lambda u(y)
-\frac{C}{2}\,\lambda(1-\lambda)\,d_{CC}(x,y)^2,
\qquad \forall\,\lambda\in[0,1],
\end{equation}
where $x_\lambda:=x\cdot\delta_\lambda(x^{-1}y)$.
In other words, writing $h:=x^{-1}y\in\mathcal H_e$, we have $x_\lambda=x\cdot(\lambda h)$ for $\lambda\in[0,1]$.

\medskip

\noindent
As in the Euclidean case, for lower semicontinuous $u$, condition \eqref{eq:hconcavity}
is equivalent to \eqref{eq:hconcavity.B} with $C=0$ (see the proof of
Proposition~\ref{prop:hsemiconcave-lip}).

\begin{remark}\label{REM: semiconcave-concave}
It is easy to see that $u$ is $h$-semiconcave with constant $C$ if and only if
$u-\phi$ is $h$-concave, where
\[
\phi(p):=\frac{C}{2}\,|p^{(1)}|^2
\]
and $p^{(1)}$ denotes the first-stratum (or the horizontal) component of $p$. Indeed, by the additivity of the
first-stratum component we have $\phi(p\cdot h)+\phi(p\cdot h^{-1})-2\phi(p)=C|h|^2$ for all
$p\in G$ and $h\in\mathcal H_e$.
\end{remark}

\noindent

We also use the notion of $h$-differentiability of \cite[Definition~2.6]{MS14}, which is stronger than
horizontal differentiability, see Definition~\ref{def:hor-diff}. A function $u$ is
\emph{$h$-differentiable} at $x$ if there is $g\in V_1$ such that
\[
u(x\cdot z)=u(x)+\langle g,\pi(z)\rangle+o\bigl(d_{CC}(e,z)\bigr)\qquad\text{as } z\to e,
\]
where $\pi:G\to V_1$ is the projection onto the first stratum. Indeed, taking $z=\exp(tX_j)$ in the above, shows that $u$ is
then horizontally differentiable at $x$, with $X_ju(x)=\langle g,X_j(e)\rangle$.

The notion of horizontal Fr\'echet superdifferential should be compared with the notion of $h$-subdifferential used by Magnani and Scienza in  \cite{MS14} to characterise the 
 differentiability of $h$-convex functions in Carnot groups. Precisely:

\begin{remark}[Relation between $\partial_H$, as in  \cite{MS14}, and $D_H^+$]\label{rem:partialH-DH}
Let $\Omega\subset G$ be open, let $u:\Omega\to\R$ be $h$-semiconcave with constant $C\ge0$, and let
$x\in\Omega$. We set
\[
\phi(p):=\frac C2\,|p^{(1)}|^2,\qquad w:=\phi-u .
\]
By Remark~\ref{REM: semiconcave-concave}, $w$ is $h$-convex in $\Omega$, and since $w$ is upper
semicontinuous, it is also measurable. Following \cite{MS14}, a vector $q\in V_1$ is an
\emph{$h$-subdifferential} of $w$ at $x$ if
\begin{equation*}
w(x\cdot\exp(v))\ge w(x)+\langle q,v\rangle
\quad\text{whenever } v\in V_1 \text{ and } x\cdot\exp(tv)\in\Omega \text{ for all } t\in[0,1],
\end{equation*}
and $\partial_H w(x)\subset V_1$ denotes the set of all such $q$. To compare $\partial_H w(x)\subset V_1$
with the horizontal Fr\'echet superdifferential $D_H^+u(x)\subset H_x^*$ of
Definition~\ref{def:hor.frechet.superd_alt}, we associate with each $q\in V_1$ the covector $q_x\in H_x^*$
defined by
\[
q_x\bigl((dL_x)_e v\bigr):=\langle q,v\rangle,\qquad v\in V_1.
\]
Since $(dL_x)_e:V_1\to H_x$ is a linear isomorphism, the map $q\mapsto q_x$ is a linear bijection
from $V_1$ onto $H_x^*$. We now show that
\begin{equation}\label{eq:DH-partialH}
D_H^+u(x)=\nabla_H\phi(x)-\{q_x:\ q\in\partial_H w(x)\}.
\end{equation}
Indeed, since $\phi$ is smooth, we have
$\phi(x\cdot\exp(v))-\phi(x)=\langle \nabla_H\phi(x),(dL_x)_e v\rangle+o(|v|)$ as $v\to0$. Hence, since
$u=\phi-w$, for $p_x\in H_x^*$ and $q\in V_1$ with $q_x=\nabla_H\phi(x)-p_x$ we have that
$p_x\in D_H^+u(x)$ if and only if
\[
w(x\cdot\exp(v))-w(x)\ge\langle q_x,(dL_x)_e v\rangle+o(|v|)
\quad\text{as } v\to0,\ v\in V_1 .
\]
Now, since $w$ is $h$-convex and measurable, by \cite[Remark~3.9]{MS14} the above inequality holds if and
only if $q\in\partial_H w(x)$, and \eqref{eq:DH-partialH} follows.
\end{remark}

\begin{proposition}\label{prop:hsemiconcave-lip}
Let $u:\Omega\to\mathbb{R}$ be $h$-semiconcave in the open set
$\Omega \subset G$. Then $u$ is locally Lipschitz continuous with respect to $d_{CC}$.
\end{proposition}

\begin{proof}
Let $C\ge 0$ be an $h$-semiconcavity constant for $u$ in $\Omega$ and set
\[
\phi(x):=\frac{C}{2}\,|x^{(1)}|^2,
\qquad
w(x):=\phi(x)-u(x).
\]
By Remark~\ref{REM: semiconcave-concave}, the function $w$ is $h$-convex on $\Omega$, i.e., we have 
\[
w(p\cdot h)+w(p\cdot h^{-1})-2w(p)\ge 0
\]
whenever $[p\cdot h^{-1},p\cdot h]\subset\Omega$. Moreover $w$ is upper semicontinuous on $\Omega$
since $u$ is lower semicontinuous and $\phi$ is continuous.

Fix $x,y\in\Omega$ with $x^{-1}y\in\mathcal H_e$ and $[x,y]_H\subset\Omega$, and define
\[
\sigma(\lambda):=x\cdot\delta_\lambda(x^{-1}y),\qquad
f(\lambda):=w(\sigma(\lambda)),\qquad \lambda\in[0,1].
\]
Using the $h$-convexity of $w$ on $\Omega$, it is straightforward to check that
$f$ is midpoint convex on $[0,1]$. Moreover, $f$ is upper semicontinuous on $[0,1]$,
since $w$ is upper semicontinuous and $\sigma$ is continuous. Hence, by a standard argument, $f$ is
convex on $[0,1]$, and so  $w$ is convex along every horizontal segment contained in $\Omega$, that is, $w$ is
$H$-convex in the sense of \cite[Definition~3.4]{M06}, and since it is also
upper semicontinuous, \cite[Corollary~3.19]{M06} implies that $w$ is locally Lipschitz with
respect to $d_{CC}$ in $\Omega$. Since $|x^{(1)}-y^{(1)}|=|(x^{-1}y)^{(1)}|\le d_{CC}(x,y)$, the function
$\phi(x)=\frac C2|x^{(1)}|^2$ is locally $d_{CC}$-Lipschitz. Summarising, $u=\phi-w$ is locally
$d_{CC}$-Lipschitz in $\Omega$, and this finishes the proof.
\end{proof}

\begin{proposition}[Basic properties of $h$-semiconcave functions]
\label{prop:general.semiconcavity}
Let $\Omega\subset G$ be open and let $u:\Omega\to\R$ be $h$-semiconcave in $\Omega$
with semiconcavity constant $C\ge0$. Then:
\begin{enumerate}
\item $u$ is horizontally differentiable for a.e. $x\in\Omega$.
In particular, $\nabla_H u(x)$ exists for a.e.\ $x \in \Omega$.

\item For every $x\in\Omega$ the horizontal Fr\'echet superdifferential $D_H^{+}u(x)$ is nonempty.
Moreover, $D_H^{+}u(x)$ is a singleton if and only if $u$ is horizontally differentiable at $x$,
and in that case we have $D_H^{+}u(x)=\{\nabla_H u(x)\}$, while also that
\begin{equation}\label{eq:dir-deriv}
\frac{d}{dt}\Big|_{t=0}u(x\cdot\exp(tv))=\langle\nabla_H u(x),(dL_x)_ev\rangle
\qquad\forall v\in V_1 .
\end{equation}
Moreover, $u$ is then $h$-differentiable at $x$, that is, we have
\begin{equation}\label{eq:h-diff-expansion}
u(x\cdot z)=u(x)+\bigl\langle\nabla_Hu(x),(dL_x)_e\pi(z)\bigr\rangle+o\bigl(d_{CC}(e,z)\bigr)
\qquad\text{as } z\to e .
\end{equation}

\item For any $x\in\Omega$, any $h\in\mathcal H_e$ such that $[x\cdot h^{-1},\,x\cdot h]\subset\Omega$,
and any $p_x\in D_H^{+}u(x)$ we have
\begin{equation}\label{eq:oneside-x-final}
u(x\cdot h)-u(x)\le\bigl\langle (dL_x)_e^{*}p_x,\ \exp^{-1}(h)\bigr\rangle+\frac C2\,|h|^2 .
\end{equation}
Consequently, setting $y:=x\cdot h$, for any $p_y\in D_H^{+}u(y)$ we have
\begin{equation}\label{eq:monotonicity}
\big\langle (dL_y)_e^{*}p_y-(dL_x)_e^{*}p_x,\ \exp^{-1}(x^{-1}y)\big\rangle
\le C\,d_{CC}(x,y)^2.
\end{equation}

\item Let $u_n:\Omega\to\R$ be $h$-semiconcave with constant $C$ and such that
$u_n\to u$ locally uniformly in $\Omega$. Let $x_n\to x$ in $\Omega$ and
$p_n\in D_H^{+}u_n(x_n)$ be such that $(dL_{x_n})_e^{*}p_n\to q$ in $H_e^{*}\simeq\R^m$. Then
$q=(dL_x)_e^{*}p$ for some $p\in D_H^{+}u(x)$. In particular, $D_H^{+}u(x)$ is closed.

\item For every $x\in\Omega$ and every $p\in D_H^{+}u(x)$ we have $|(dL_x)_e^{*}p|\le L$, where $L$
is any $d_{CC}$-Lipschitz constant of $u$ on a neighbourhood of $x$. In particular, $D_H^{+}u(x)$
is bounded.
\end{enumerate}
\end{proposition}

\begin{proof}
\textit{1.}
By Proposition~\ref{prop:hsemiconcave-lip} the function $u$ is locally $d_{CC}$-Lipschitz on
$\Omega$. Hence by \cite[Theorem~2.5]{MSC01}, applied on every $\Omega'\Subset\Omega$, we get that $u$ is
horizontally differentiable a.e.\ in $\Omega$.

\medskip
\noindent
\textit{2.}
Fix $x\in\Omega$ and let $\phi$, $w=\phi-u$ be as in Remark~\ref{rem:partialH-DH}. Since $w$ is
$h$-convex and measurable, $\partial_H w(x)\neq\varnothing$ by \cite[Remark~3.7]{MS14}. Hence,
by \eqref{eq:DH-partialH}, $D_H^+u(x)\neq\varnothing$, and $D_H^+u(x)$ is a
singleton if and only if $\partial_H w(x)$ is. By \cite[Corollary~3.17]{MS14}, for every $v\in V_1$ we
have
\begin{equation}\label{eq:MS-dir-deriv}
\lim_{\lambda\to0^+}\frac{w(x\cdot\exp(\lambda v))-w(x)}{\lambda}
=\max_{q\in\partial_H w(x)}\langle q,v\rangle .
\end{equation}
Applying \eqref{eq:MS-dir-deriv} with $v$ and with $-v$, we see that the derivative of
$\lambda\mapsto w(x\cdot\exp(\lambda v))$ at $\lambda=0$ exists if and only if $\langle q,v\rangle$ is the
same for all $q\in\partial_H w(x)$, and that it is then equal to $\langle q,v\rangle$ for every
$q\in\partial_H w(x)$. Taking $v=X_1(e),\dots,X_m(e)$ we obtain
that $w$ is horizontally differentiable at $x$ if and only if $\partial_H w(x)=\{q\}$ for some $q\in V_1$, and then, with
$q_x\in H_x^*$ as in Remark~\ref{rem:partialH-DH}, we have
$X_jw(x)=\langle q,X_j(e)\rangle=q_x(X_j(x))$ for $j=1,\dots,m$, that is,
$q_x=\nabla_Hw(x)$. Since $\phi$ is smooth, $w$ is horizontally differentiable at $x$ if and only if $u$
is, and then $\nabla_Hw(x)=\nabla_H\phi(x)-\nabla_Hu(x)$. Hence $D_H^+u(x)$ is a singleton if and only if
$u$ is horizontally differentiable at $x$, and in that case \eqref{eq:DH-partialH} gives
\[
D_H^+u(x)=\{\nabla_H\phi(x)-\nabla_H w(x)\}=\{\nabla_H u(x)\}.
\]
Moreover, in that case, for every $v\in V_1$ the derivative of $\lambda\mapsto w(x\cdot\exp(\lambda v))$ at
$\lambda=0$ is $\langle q,v\rangle=\langle\nabla_Hw(x),(dL_x)_ev\rangle$, and since $u=\phi-w$ with $\phi$
smooth, we obtain \eqref{eq:dir-deriv}. Finally, since $\partial_Hw(x)$ is a singleton, $w$ is
$h$-differentiable at $x$ by \cite[Theorem~1.4]{MS14}, and so is $u=\phi-w$, and we proved that  there is $g\in V_1$
such that
\[
u(x\cdot z)=u(x)+\langle g,\pi(z)\rangle+o\bigl(d_{CC}(e,z)\bigr)\qquad\text{as } z\to e .
\]
Taking $z=\exp(tX_j)$ in the latter expansion gives $\langle g,X_j(e)\rangle=X_ju(x)$, and so
$\langle g,v\rangle=\langle\nabla_Hu(x),(dL_x)_ev\rangle$ for every $v\in V_1$. With $v=\pi(z)$, the above
expansion becomes \eqref{eq:h-diff-expansion}.

\medskip
\noindent
\textit{3.}
Fix $x$, $h$ and $p_x$ as in the statement, and write $h=\exp(v)$ with $v\in V_1$, so that
$|h|=|v|$. For $\lambda\in(0,1)$, \eqref{eq:hconcavity.B} with $y:=x\cdot h$ and
$x_\lambda=x\cdot\exp(\lambda v)$ gives
\[
u(x_\lambda)\ge (1-\lambda)u(x)+\lambda u(x\cdot h)-\frac{C}{2}\lambda(1-\lambda)|v|^2,
\]
or, after rearranging,
\[
u(x\cdot h)-u(x)\le \frac{u(x\cdot\exp(\lambda v))-u(x)}{\lambda}+\frac{C}{2}(1-\lambda)|v|^2.
\]
Since $p_x\in D_H^+u(x)$, we have
\[
\limsup_{\lambda\to0^+}\frac{u(x\cdot\exp(\lambda v))-u(x)}{\lambda}
\le \langle (dL_x)_e^\ast p_x,\,v\rangle ,
\]
and letting $\lambda\to0^+$ we obtain \eqref{eq:oneside-x-final}.
The same argument at $y=x\cdot h$, with $-v$ and $p_y$ in place of $v$ and $p_x$, which only uses that the
segment between $x$ and $y$ lies in $\Omega$, gives
$u(x)-u(y)\le-\langle (dL_y)_e^\ast p_y,\,v\rangle+\frac C2|v|^2$. Adding the latter to
\eqref{eq:oneside-x-final} and recalling that $v=\exp^{-1}(x^{-1}y)$ and $|v|=d_{CC}(x,y)$, we obtain
\eqref{eq:monotonicity}.

\medskip
\noindent
\textit{4.}
Let $u_n$, $x_n\to x$ and $p_n\in D_H^+u_n(x_n)$ be as in the statement, with
$q_n:=(dL_{x_n})_e^\ast p_n \to q$ in $H_e^{\ast}$.
Set $p:=(dL_x)_e^{-*}q\in H_x^\ast$. We claim that $p\in D_H^+u(x)$.
Choose $r>0$ so that $x\cdot\exp(v)\in\Omega$ for all $v\in H_e$ with $|v|\le r$. Since
$\{v\in H_e:\ |v|\le r\}$ is compact and $(z,v)\mapsto z\cdot\exp(v)$ is continuous, we have
$x_n\cdot\exp(v)\in\Omega$ for all such $v$ and for $n$ large.
Let $v\in H_e$ with $|v|<r$. Applying \eqref{eq:oneside-x-final} to $u_n$ at $x_n$ with $h=\exp(v)$ gives
\[
u_n(x_n\cdot\exp(v))-u_n(x_n)\le \langle q_n,v\rangle+\frac{C}{2}|v|^2.
\]
Now, let $n\to\infty$ and using the locally uniform convergence $u_n\to u$ as well as the continuity of $u$
(by Proposition~\ref{prop:hsemiconcave-lip},
since the Euclidean topology and the topology induced by $d_{CC}$ coincide, see e.g.\
\cite[Proposition~5.15.1]{BLU07}) we obtain 
\[
u(x\cdot\exp(v))-u(x)\le \langle q,v\rangle+\frac{C}{2}|v|^2.
\]
Therefore, since $\langle q,v\rangle=\langle p,(dL_x)_e v\rangle$, we have
\[
\frac{u(x\cdot\exp(v))-u(x)-\langle p,(dL_x)_e v\rangle}{|v|}
\le \frac{C}{2}|v|\xrightarrow[v\to0]{}0,
\]
and so $p\in D_H^+u(x)$ by Definition~\ref{def:hor.frechet.superd_alt}.

\medskip
\noindent
\textit{5.}
Let $p\in D_H^+u(x)$, $q:=(dL_x)_e^{*}p$ and $v\in V_1$. By Definition~\ref{def:hor.frechet.superd_alt} and
since $d_{CC}(x,x\cdot\exp(tv))=t|v|$, for $t>0$ small we have
\[
-L\,t|v|\le u(x\cdot\exp(tv))-u(x)\le t\langle q,v\rangle+o(t).
\]
Dividing by $t$ and letting $t\to0^+$ gives $\langle q,v\rangle\ge-L|v|$. Replacing $v$ by $-v$ we get
$|\langle q,v\rangle|\le L|v|$ for all $v\in V_1$, that is, $|q|\le L$. The proof is complete. 
\end{proof}

\noindent
We note that item (4) of Proposition~\ref{prop:general.semiconcavity} is the counterpart for $D_H^+$ of  \cite[Proposition~1.3]{MS14}.

\begin{lemma}\label{lem:dist-bound}
Let $u:\Omega\to\mathbb R$ be $h$-semiconcave in $\Omega$ with semiconcavity constant $C\ge0$.
Let
\[
X=\sum_{i=1}^m a_iX_i,
\]
where the coefficients $a_i\in\mathbb R$ are constants.
Then for every $\varphi\in C_c^\infty(\Omega)$ with $\varphi\ge0$ we have
\begin{equation}\label{eq:L09}
\int_\Omega u(x)\,X^2\varphi(x)\,dx \le C\,|a|^2\int_\Omega \varphi(x)\,dx,
\end{equation}
where $|a|^2:=\sum_{i=1}^m a_i^2$.
\end{lemma}

\begin{proof}
Let $\Phi_t(x):=x\cdot\exp(tX(e))$. Since $X$ is left-invariant, $\Phi_t$ is exactly the flow of
$X$, i.e.\ $\frac{d}{dt}\Phi_t(x)=X(\Phi_t(x))$.
Because $\varphi$ has compact support in $\Omega$, there exists $\delta>0$ such that for all
$|t|\le\delta$ and all $x\in\supp\varphi$ the horizontal segment
$[\Phi_{-t}(x),\Phi_t(x)]\subset\Omega$.
Define
\[
\Delta_t^Xu(x):=u(\Phi_t(x))+u(\Phi_{-t}(x))-2u(x).
\]
By Definition~\ref{DEF:h-semiconcave} with $h=\exp(tX(e))\in\mathcal H_e$, for which
$|h|=|t|\,|X(e)|=|t|\,|a|$, we have
\begin{equation}\label{eq:Delta_bound}
\Delta_t^Xu(x)\le C|a|^2t^2,
\qquad \forall x\in\supp\varphi,\ |t|\le\delta,
\end{equation}
Now, multiplying \eqref{eq:Delta_bound} by $\varphi(x)\ge0$ and integrating gives
\begin{equation}\label{eq:int_Delta_u}
\int_\Omega \Delta_t^X u(x)\,\varphi(x)\,dx
\le C|a|^2 t^2 \int_\Omega \varphi(x)\,dx.
\end{equation}
After the change of variables $y=\Phi_t(x)$, we obtain
\[
\int_\Omega u(\Phi_t(x))\varphi(x)\,dx = \int_\Omega u(y)\varphi(\Phi_{-t}(y))\,dy,
\]
and similarly
\[
\int_\Omega u(\Phi_{-t}(x))\varphi(x)\,dx = \int_\Omega u(y)\varphi(\Phi_t(y))\,dy.
\]
Therefore, we have
\[
\int_\Omega \Delta_t^X u(x)\,\varphi(x)\,dx
=\int_\Omega u(y)\,\Delta_t^X\varphi(y)\,dy.
\]
Dividing \eqref{eq:int_Delta_u} by $t^2>0$ we get
\begin{equation}\label{eq:int_Delta_phi}
\int_\Omega u(y)\,\frac{\Delta_t^X\varphi(y)}{t^2}\,dy
\le C|a|^2\int_\Omega \varphi(y)\,dy.
\end{equation}
Now, fix $y$ and define $g \in C^{\infty}(\R)$ by  $g(t):=\varphi(\Phi_t(y))$.  Moreover we have $g'(t)=X\varphi(\Phi_t(y))$ and
$g''(t)=X^2\varphi(\Phi_t(y))$.
For $0<|t|\le\delta$, Taylor's formula gives
\[
g(t)=g(0)+g'(0)t+\frac12 g''(\xi_1)t^2,
\qquad
g(-t)=g(0)-g'(0)t+\frac12 g''(\xi_2)t^2,
\]
for some $\xi_1$ between $0$ and $t$ and some $\xi_2$ between $-t$ and $0$. Hence
\[
\frac{\Delta_t^X\varphi(y)}{t^2}
=\frac{g''(\xi_1)+g''(\xi_2)}{2}
=\frac{X^2\varphi(\Phi_{\xi_1}(y))+X^2\varphi(\Phi_{\xi_2}(y))}{2}.
\]
Since $X^2\varphi$ is continuous and $\xi_1,\xi_2\to0$ as $t\to0$, it follows that
\[
\frac{\Delta_t^X\varphi(y)}{t^2}\to X^2\varphi(y)\quad\text{as } t\to0,
\]
and so also that 
\[
\Bigl|\frac{\Delta_t^X\varphi(y)}{t^2}\Bigr|\le M:=\sup|X^2\varphi| < \infty.
\]
Moreover,  $\Delta_t^X\varphi$ vanishes outside the compact set
$K:=\{\Phi_s(x):\ x\in\supp\varphi,\ |s|\le\delta\}\subset\Omega$. Since $u$ is continuous,
$|u|\le M_K$ on $K$ for some $M_K\ge0$, and so 
\[
\Bigl|u(y)\frac{\Delta_t^X\varphi(y)}{t^2}\Bigr|\le M_K\,M
\qquad\text{for all } y\in K \text{ and } 0<|t|\le\delta,
\]
while the left-hand side vanishes for $y\notin K$. Hence by the dominated convergence theorem, letting $t\to0$ in \eqref{eq:int_Delta_phi} we get \eqref{eq:L09}, and this completes the proof.
\end{proof}

\medskip

\noindent The following notation will be used until the end of the Section \ref{sec2}. Let $u:\Omega\to\R$ be $h$-semiconcave. At the points $x\in\Omega$ where $u$ is horizontally
differentiable we set
\begin{equation}\label{eq:Q-def}
\mathcal Q(x):=(dL_x)_e^*\nabla_Hu(x)\in H_e^*\simeq\R^m.
\end{equation}
We fix $\rho\in C_c^\infty(G)$, $\rho\ge0$, with
$\int_G\rho\,dy=1$ and $\supp\rho\subset B_1(e)$, and for $\e>0$ we set
\begin{equation}\label{eq:mollifier}
\rho_\e(x):=\e^{-Q}\rho(\delta_{1/\e}(x)),
\end{equation}
so that $\rho_\e\ge0$, $\int_G\rho_\e\,dy=1$ and $\supp\rho_\e\subset B_\e(e)$. If $W\subset\Omega$
is open and $y^{-1}x\in\Omega$ for all $y\in B_\e(e)$, $x\in W$, we define the left convolution by
\begin{equation}\label{eq:left-conv}
u_\e(x):=\int_G\rho_\e(y)\,u(y^{-1}x)\,dy,\qquad x\in W .
\end{equation}

\begin{lemma}\label{lem:horizontal-caratheodory}
Let $u:\Omega\to\R$ be $h$-semiconcave, $x_0\in\Omega$,
$p_{x_0}\in D_H^+u(x_0)$ and $q_{x_0}:=(dL_{x_0})_e^*p_{x_0}\in H_e^*\simeq\R^m$.
Let also $N\subset\Omega$ be any set of full  measure.
Then for every $j\in\N$ there exist points $x_{j,1},\dots,x_{j,m+1}\in N$ and
coefficients $\lambda_{j,i}\ge0$ with $\sum_{i=1}^{m+1}\lambda_{j,i}=1$ such that
\begin{enumerate}
\item $x_{j,i}\to x_0$ as $j\to\infty$, $i=1,\dots,m+1$.
\item $u$ is horizontally differentiable at each $x_{j,i}$.
\item $\displaystyle\Bigl|\sum_{i=1}^{m+1}\lambda_{j,i}(dL_{x_{j,i}})_e^*\nabla_Hu(x_{j,i})-q_{x_0}\Bigr|\le\frac1j .$
\end{enumerate}
\end{lemma}

\begin{proof}
Let
\[
A:=\{x\in\Omega:\ u \text{ is horizontally differentiable at }x\},\qquad D:=A\cap N.
\]
By Proposition~\ref{prop:general.semiconcavity}(1), $D$ has full  measure in $\Omega$.
Let $\mathcal Q$ be as in \eqref{eq:Q-def}.

\medskip 

\noindent We claim that for every open set $U$ with $x_0\in U\Subset\Omega$ we have
\begin{equation}\label{eq:convex-hull-claim}
q_{x_0}\in C:=\overline{\operatorname{co}}\,\mathcal Q(D\cap U).
\end{equation}
Here $\operatorname{co}$ and $\overline{\operatorname{co}}$ denote the convex hull and the closed convex hull, respectively.
Assume by contradiction that \eqref{eq:convex-hull-claim} fails for some such $U$, that is we have $q_{x_0}\notin C$. By the strong separation theorem (see e.g. \cite[Cor.~11.4.2]{Roc70}),
there exist $a\in V_1\setminus\{0\}$ and $\alpha\in\R$ such that
\begin{equation}\label{eq:strict-separation}
\langle q_{x_0},a\rangle<\alpha\le\langle z,a\rangle\qquad\forall z\in C.
\end{equation}
In particular, we have $\langle \mathcal Q(x),a\rangle\ge\alpha$ for all $x\in D\cap U$.
Write $a=\sum_{i=1}^m a_iX_i(e)$ and set $X:=\sum_{i=1}^m a_iX_i$, so that $X(x)=(dL_x)_ea$.
For $x\in D$, by \eqref{eq:dir-deriv} with $v=a$ we get
\begin{equation}\label{eq:Xu-lower}
Xu(x)=\frac{d}{dt}\Big|_{t=0}u(x\cdot\exp(ta))=\langle \mathcal Q(x),a\rangle\ge\alpha
\qquad\forall x\in D\cap U .
\end{equation}
For $U$ as above, we can choose $t_*>0$ so small that
\[
K:=\{x_0\cdot\exp(ta):\ 0\le t\le t_*\}\subset U,
\]
and an open set $U_0$ with $K\subset U_0\Subset U$. Fix $\e_0>0$ such that
$y^{-1}\cdot\overline{U_0}\subset U$ for all $y\in\overline{B_{\e_0}(e)}$, and for
$0<\e<\e_0$ let $u_\e$ be the left convolution on $U_0$.

\noindent For $x\in U_0$ and $0<|t|<\delta_x$, where $\delta_x>0$ is such that $x\cdot\exp(sa)\in U_0$
for $|s|<\delta_x$, we have
\[
\frac{u_\e(x\cdot\exp(ta))-u_\e(x)}{t}
=\int_G\rho_\e(y)\,\frac{u\bigl(y^{-1}x\cdot\exp(ta)\bigr)-u(y^{-1}x)}{t}\,dy .
\]
Since $d_{CC}(y^{-1}x, y^{-1}x\cdot\exp(ta))=|t|\,|a|$, the integrand is bounded in absolute value by
$L|a|\rho_\varepsilon \in L^1(G)$,  where $L$ is a $d_{CC}$-Lipschitz constant of $u$ on $\overline U$ by   Proposition~\ref{prop:hsemiconcave-lip}. By the choice of $\e_0$, we have $y^{-1}x\in U$ for every $y\in B_\e(e)$. Moreover, since $\Omega\setminus D$ is a null set, so is $x\,(\Omega\setminus D)^{-1}$, and so
$y^{-1}x\in D$ for a.e.\ $y\in\supp\rho_\e$, and for such $y$, by \eqref{eq:Xu-lower} we have
\[
\lim_{t\to0}\frac{u\bigl(y^{-1}x\cdot\exp(ta)\bigr)-u(y^{-1}x)}{t}=Xu(y^{-1}x).
\]
By the above, applying the dominated convergence theorem and using \eqref{eq:Xu-lower}, we get
\[
Xu_\e(x)=\int_G\rho_\e(y)\,Xu(y^{-1}x)\,dy\ \ge\ \alpha\int_G\rho_\e(y)\,dy=\alpha
\qquad\forall x\in U_0 .
\]
Since $x_0\cdot\exp(ta)\in K\subset U_0$ for $t\in[0,t_*]$, the latter inequality gives
$\frac{d}{dt}u_\e(x_0\cdot\exp(ta))=Xu_\e(x_0\cdot\exp(ta))\ge\alpha$, and hence by the mean value theorem
\begin{equation}\label{eq:uuvare}
u_\e(x_0\cdot\exp(ta))-u_\e(x_0)\ge\alpha t,\qquad t\in[0,t_*] .
\end{equation}
Moreover, for every $x\in K$ we have
\[
|u_\e(x)-u(x)|=\Bigl|\int_G\rho_\e(y)\bigl(u(y^{-1}x)-u(x)\bigr)\,dy\Bigr|
\le\sup_{y\in B_\e(e)}|u(y^{-1}x)-u(x)|\xrightarrow[\e\to0]{}0
\]
by the continuity of $u$. Letting $\e\to0$ in \eqref{eq:uuvare} we obtain
\begin{equation}\label{eq:curve-lower-bound}
u(x_0\cdot\exp(ta))-u(x_0)\ge\alpha t,\qquad t\in[0,t_*] .
\end{equation}
On the other hand, since $p_{x_0}\in D_H^+u(x_0)$, Definition~\ref{def:hor.frechet.superd_alt}
with $v=ta$ gives, as $t\to0^+$,
\[
u(x_0\cdot\exp(ta))-u(x_0)\le t\,\langle p_{x_0},(dL_{x_0})_ea\rangle+o(t)
=t\,\langle q_{x_0},a\rangle+o(t).
\]
Together with \eqref{eq:curve-lower-bound}, dividing by $t$ and letting $t\to0^+$ yields
$\alpha\le\langle q_{x_0},a\rangle$, which contradicts \eqref{eq:strict-separation}, and we have proved the claim \eqref{eq:convex-hull-claim}.

Now let $(U_j)_{j\in\N}$ be open sets with $x_0\in U_j\Subset\Omega$ and $\operatorname{diam}U_j\to0$.
By the claim, $q_{x_0}\in\overline{\operatorname{co}}\,\mathcal Q(D\cap U_j)$, and so for every $j$ there
is $z_j\in\operatorname{co}\,\mathcal Q(D\cap U_j)$ with $|z_j-q_{x_0}|\le 1/j$. By
Carath\'eodory's theorem in $H_e^*\simeq\R^m$ (see e.g.\ \cite[Theorem~17.1]{Roc70}), there are points
$x_{j,1},\dots,x_{j,m+1}\in D\cap U_j$ and coefficients $\lambda_{j,i}\ge0$ with
$\sum_{i=1}^{m+1}\lambda_{j,i}=1$ such that $z_j=\sum_{i=1}^{m+1}\lambda_{j,i}\mathcal Q(x_{j,i})$.
Hence we have
\[
\Bigl|\sum_{i=1}^{m+1}\lambda_{j,i}(dL_{x_{j,i}})_e^*\nabla_Hu(x_{j,i})-q_{x_0}\Bigr|
\le\frac1j,
\]
which is (3). Since $x_{j,i}\in D=A\cap N$, (2) holds and $x_{j,i}\in N$. Finally, since
$x_{j,i}\in U_j$, we have $x_{j,i}\to x_0$, which is (1), and the proof is complete.
\end{proof}

\begin{lemma}\label{lem:Lebesgue-point-convolution}
Let $u:\Omega\to\R$ be $h$-semiconcave, let $\mathcal Q$ be as in \eqref{eq:Q-def}, extended arbitrarily
on the null set $\Sigma_H(u)$, and let $W\Subset\Omega$ be
open. Fix $\e_0>0$ such that $y^{-1}\cdot\overline W\subset\Omega$ for all $y\in\overline{B_{\e_0}(e)}$,
and for $0<\e<\e_0$ let $u_\e$ be the left convolution on $W$. Then:
\begin{enumerate}
\item[(i)] $\mathcal Q\in L^1_{\mathrm{loc}}(\Omega;\R^m)$, and the set $\mathcal L$ of the points $x\in\Omega$
such that
\begin{equation}\label{eq:Lebesgue_points}
\lim_{r\to0^+}\frac{1}{|B_r(e)|}\int_{B_r(e)^{-1}x}|\mathcal Q(z)-\mathcal Q(x)|\,dz=0
\end{equation}
has full measure in $\Omega$.
\item[(ii)] $u_\e\in C^\infty(W)$ and, for every $x\in W$, we have
\begin{equation}\label{eq:Q-eps}
(dL_x)_e^*\nabla_Hu_\e(x)=\int_G\rho_\e(y)\,\mathcal Q(y^{-1}x)\,dy .
\end{equation}
\item[(iii)] For every $x\in\mathcal L\cap W$, we have $(dL_x)_e^*\nabla_Hu_\e(x)\to \mathcal Q(x)$ as $\e\to0$.
\end{enumerate}
\end{lemma}

\begin{proof}
(i) By Proposition~\ref{prop:hsemiconcave-lip}, $u$ is locally $d_{CC}$-Lipschitz. Hence by Proposition~\ref{prop:general.semiconcavity}(2) and (5), $\mathcal Q$ is locally bounded on
$\Omega\setminus\Sigma_H(u)$, and so $\mathcal Q\in L^1_{\mathrm{loc}}(\Omega;\R^m)$.
Since
\[
\bigl(B_r(e)^{-1}x\bigr)^{-1}=x^{-1}B_r(e)=B_r(x^{-1}),
\]
the Lebesgue differentiation theorem, applied to
$z\mapsto \mathcal Q(z^{-1})$, shows that
\eqref{eq:Lebesgue_points} holds for a.e.\ $x\in\Omega$.

(ii) Clearly, $u_\e\in C^\infty(W)$. Let $W'$ be open with
$\overline{B_{\e_0}(e)}^{-1}\cdot\overline W\subset W'\Subset\Omega$. For $x\in W$ and $v\in V_1$, arguing as in
the proof of Lemma~\ref{lem:horizontal-caratheodory}, with $W'$ and $v$ in place of $U$ and $a$, we get
\[
\frac{d}{dt}\Big|_{t=0}u_\e(x\cdot\exp(tv))=\int_G\rho_\e(y)\,\langle \mathcal Q(y^{-1}x),v\rangle\,dy ,
\]
which is \eqref{eq:Q-eps}.

(iii) Let $x\in\mathcal L\cap W$. By \eqref{eq:Q-eps} we have
\[
\begin{aligned}
\bigl|(dL_x)_e^*\nabla_Hu_\e(x)-\mathcal Q(x)\bigr|
&\le\int_G\rho_\e(y)\,|\mathcal Q(y^{-1}x)-\mathcal Q(x)|\,dy\\
&\le\|\rho\|_{L^\infty}\e^{-Q}\int_{B_\e(e)}|\mathcal Q(y^{-1}x)-\mathcal Q(x)|\,dy .
\end{aligned}
\]
With the change of variables $z=y^{-1}x$, and since $|B_\e(e)|=\e^{Q}|B_1(e)|$, we get
\[
\bigl|(dL_x)_e^*\nabla_Hu_\e(x)-\mathcal Q(x)\bigr|
\le\|\rho\|_{L^\infty}|B_1(e)|\,\frac{1}{|B_\e(e)|}\int_{B_\e(e)^{-1}x}|\mathcal Q(z)-\mathcal Q(x)|\,dz ,
\]
which tends to $0$ as $\e\to0$ by \eqref{eq:Lebesgue_points}, completing the proof.
\end{proof}

\noindent
The following proposition is the counterpart on Carnot groups of \cite[Lemma~2.1]{CY09}, and its proof
follows the same scheme.

\begin{proposition}
    \label{prop:smooth-approx}
    Let $\Omega \subset G$ be open and let $u: \Omega \to \R$ be an $h$-semiconcave function. Let $x_0 \in \Omega$, $V$ an open set with $x_0\in V\Subset\Omega$, and $p_{x_0} \in D_{H}^{+}u(x_0)$. Then there exist a sequence $(u_j)_j \subset C^\infty(V)$ and constants $M_0,M_1,M_2\ge0$, depending only on $u$ and $V$, such that:
    \begin{enumerate}
        \item $|u_j| \leq M_0$ on $V$.
        \item  $|\nabla_H u_j| \le M_1$ on $V$.
        \item For all $x\in V$ and $a\in\R^m$ we have
        \[
        \sum_{i,k=1}^{m}a_ia_k \frac{X_i X_k+X_k X_i}{2}u_j(x) \le M_2 |a|^2.
        \]
        \item  $u_j \rightarrow u$ uniformly on $V$.
        \item $\nabla_H u_j(x_0) \rightarrow p_{x_0}$ in $H^{\ast}_{x_0}$.
    \end{enumerate}
\end{proposition}
\begin{proof}
Let $W,W'$ be open sets with $V\Subset W\Subset W'\Subset \Omega$, let $\mathcal Q$ be as in \eqref{eq:Q-def},
fix $\e_0>0$ such that $y^{-1}\cdot\overline W\subset W'$ for all $y\in\overline{B_{\e_0}(e)}$,
and let $u_\e$, where $0<\e<\e_0$, and $\mathcal L$ be as in Lemma~\ref{lem:Lebesgue-point-convolution}.
Let $L$ be the $d_{CC}$-Lipschitz constant of $u$ in $W'$, and $M_0:=\sup_{W'}|u|<\infty$. Then we have $|u_\e(x)|\le\int_G\rho_\e(y)|u(y^{-1}x)|\,dy\le M_0$ for
$x\in W$, which gives (1).

By Proposition~\ref{prop:general.semiconcavity}(2) and (5), we have $|\mathcal Q(x)|\le L$ for every
$x\in W'\setminus\Sigma_H(u)$, and so by \eqref{eq:Q-eps} we get $|\nabla_Hu_\e(x)|\le M_1:=L$ for all
$x\in W$, which is (2).

Now fix $a\in\R^m$, set $X:=\sum_{i=1}^m a_iX_i$, fix $x\in W$ and let
$\psi_x(z):=\rho_\e(xz^{-1})$, so that $u_\e(x)=\int_G u(z)\psi_x(z)\,dz$. Since
$\rho_\e\bigl(x\exp(tX(e))z^{-1}\bigr)=\rho_\e\bigl(x\,(z\exp(-tX(e)))^{-1}\bigr)$, differentiating
twice in $t$ gives
\[
X^2u_\e(x)=\int_G u(z)\,X^2\psi_x(z)\,dz .
\]
Since $\operatorname{supp}\psi_x=(\operatorname{supp}\rho_\e)^{-1}x\subset W'$, we have
$\psi_x\in C_c^\infty(W')$, and so applying Lemma~\ref{lem:dist-bound} in $W'$ with $\varphi=\psi_x\ge0$,
we get $X^2u_\e(x)\le C|a|^2\int_G\psi_x\,dz=C|a|^2$, where $C$ is the $h$-semiconcavity constant of $u$.
For every $w\in C^\infty(W)$ we have
\begin{equation}\label{eq:sym-identity}
X^2w=\sum_{i,k=1}^m a_ia_kX_iX_kw=\sum_{i,k=1}^m a_ia_k\frac{X_iX_k+X_kX_i}{2}\,w ,
\end{equation}
and we have proved (3) with $M_2:=C$.

Next, for $x\in W$ we have
\[
|u_\e(x)-u(x)|\le\int_G\rho_\e(y)\,|u(y^{-1}x)-u(x)|\,dy\le L\,\omega(\e),\]
where
\[
\omega(\e):=\sup\bigl\{d_{CC}(y^{-1}x,x):\ y\in\overline{B_\e(e)},\ x\in\overline W\bigr\},
\]
and $\omega(\e)\to0$ as $\e\to0$, because $(y,x)\mapsto d_{CC}(y^{-1}x,x)$ is continuous, vanishes
for $y=e$, and $\overline{B_{\e_0}(e)}\times\overline W$ is compact. Hence $u_\e\to u$ uniformly on $W$.

By Lemma~\ref{lem:Lebesgue-point-convolution}(i), $\mathcal L$ has full measure. Set
$q_{x_0}:=(dL_{x_0})^*_ep_{x_0}$. By Lemma~\ref{lem:horizontal-caratheodory} with $N:=\mathcal L$,
for every $j\in\N$ there exist points $x_{j,1},\dots,x_{j,m+1}\in\mathcal L$ with
$x_{j,i}\to x_0$, at which $u$ is horizontally differentiable, and coefficients
$\lambda_{j,i}\ge0$ with $\sum_{i=1}^{m+1}\lambda_{j,i}=1$, such that
\begin{equation}\label{eq:lemma-215-input}
\Bigl|\sum_{i=1}^{m+1}\lambda_{j,i}(dL_{x_{j,i}})^*_e\nabla_Hu(x_{j,i})-q_{x_0}\Bigr|\le \frac1j.
\end{equation}
Set $g_{j,i}:=x_{j,i}x_0^{-1}$. Since $g_{j,i}\to e$ and $\overline V\subset W$, there is $j_0$
such that $g_{j,i}\cdot\overline V\subset W$ for all $j\ge j_0$ and all $i$, and in particular
$x_{j,i}=g_{j,i}x_0\in W$. By Lemma~\ref{lem:Lebesgue-point-convolution}(iii),
$(dL_{x_{j,i}})^*_e\nabla_Hu_\e(x_{j,i})\to(dL_{x_{j,i}})^*_e\nabla_Hu(x_{j,i})$ as $\e\to0$.
Therefore, for each $j\ge j_0$, we may choose $\e_j\in(0,\min\{\e_0,1/j\})$ such that
\begin{equation}\label{eq:Lebesgue-approx}
\Bigl|(dL_{x_{j,i}})^*_e\nabla_Hu_{\e_j}(x_{j,i})
-(dL_{x_{j,i}})^*_e\nabla_Hu(x_{j,i})\Bigr|
\le \frac1j,
\qquad i=1,\dots,m+1.
\end{equation}
For $j\ge j_0$ define
\[
u_j(x):=\sum_{i=1}^{m+1}\lambda_{j,i}\,u_{\e_j}(g_{j,i}x),
\qquad x\in V.
\]
Since $g_{j,i}\cdot V\subset W$, left translations commute with the left-invariant vector fields
$X_1,\dots,X_m$, and $u_j$ is a convex combination, the bounds (1)--(3) for $u_{\e_j}$ on $W$ give (1)--(3)
for $u_j$ on $V$ with the same constants $M_0,M_1,M_2$.

For $x\in V$ we have
\[
\begin{aligned}
|u_j(x)-u(x)|
&\le \sum_{i=1}^{m+1}\lambda_{j,i}\Bigl(
|u_{\e_j}(g_{j,i}x)-u(g_{j,i}x)|+|u(g_{j,i}x)-u(x)|\Bigr)\\
&\le L\,\omega(\e_j)+L\max_i d_{CC}(g_{j,i}x,x).
\end{aligned}
\]
The first term tends to $0$ as $j\to\infty$, since $\e_j\to0$. The second tends to $0$ uniformly in
$x\in\overline V$, since $g_{j,i}\to e$ and $\overline V$ is compact. Hence $u_j\to u$ uniformly on $V$, proving (4).
Finally, since $g_{j,i}x_0=x_{j,i}$, we have
\[
(dL_{x_0})^*_e\nabla_Hu_j(x_0)
=\sum_{i=1}^{m+1}\lambda_{j,i}(dL_{x_{j,i}})^*_e\nabla_Hu_{\e_j}(x_{j,i}).
\]
Therefore, by \eqref{eq:lemma-215-input} and \eqref{eq:Lebesgue-approx} we get
\[
\bigl|(dL_{x_0})^*_e\nabla_Hu_j(x_0)-q_{x_0}\bigr|
\le \sum_{i=1}^{m+1}\lambda_{j,i}
\Bigl|(dL_{x_{j,i}})^*_e\nabla_Hu_{\e_j}(x_{j,i})
-(dL_{x_{j,i}})^*_e\nabla_Hu(x_{j,i})\Bigr|
+\frac1j
\le \frac2j.
\]
Since $(dL_{x_0})^*_e:H_{x_0}^*\to H_e^*$ is an isomorphism, the latter gives
$\nabla_Hu_j(x_0)\to p_{x_0}$ in $H_{x_0}^*$, i.e.\ we have (5). Hence the sequence $(u_j)_{j\ge j_0}$ has the required properties, and the proof is complete.
\end{proof}

\begin{remark}\label{rem:h-semiconcavityu_j}
    It is easy to see that each $u_j$ as in Proposition \ref{prop:smooth-approx} is h-semiconcave with constant $M_2$, which is independent of $j$. By Proposition~\ref{prop:smooth-approx}(3), for every \(j\), every \(x\in V\), and every
\(a=(a_1,\dots,a_m)\in\mathbb R^m\), we have
\[
\sum_{i,k=1}^m a_i a_k \frac{X_iX_k+X_kX_i}{2}u_j(x)\le M_2|a|^2.
\]
Fix \(x,y\in V\) with \(x^{-1}y=\exp(v)\in \mathcal H_e\) and \([x,y]_H\subset V\). Write
\[
v=\sum_{i=1}^m v_iX_i(e), \qquad x_\lambda:=x\cdot\exp(\lambda v), \qquad
g_j(\lambda):=u_j(x_\lambda), \quad \lambda\in[0,1].
\]
Then we have
\[
\dot x_\lambda=\sum_{i=1}^m v_i X_i(x_\lambda),
\qquad
g_j'(\lambda)=\sum_{i=1}^m v_i\,X_i u_j(x_\lambda),
\]
and therefore
\[
g_j''(\lambda)=\sum_{i,k=1}^m v_i v_k\,X_kX_i u_j(x_\lambda).
\]
Hence, by \eqref{eq:sym-identity} with $a=v$ we get
\[
g_j''(\lambda)
=
\sum_{i,k=1}^m v_i v_k\,\frac{X_kX_i+X_iX_k}{2}u_j(x_\lambda)
\le M_2|v|^2.
\]
Since \(h(\lambda):=g_j(\lambda)-\frac{M_2|v|^2}{2}\lambda^2\) satisfies \(h''\le0\), it is
concave on \([0,1]\), and the inequality \(h(\lambda)\ge(1-\lambda)h(0)+\lambda h(1)\) rearranges to
\[
g_j(\lambda)\ge (1-\lambda)g_j(0)+\lambda g_j(1)
-\frac{M_2}{2}\lambda(1-\lambda)|v|^2.
\]
Since \(|v|=d_{CC}(x,y)\), the latter is \eqref{eq:hconcavity.B} with \(C=M_2\), and we have shown that \(u_j\) is
\(h\)-semiconcave on \(V\) with constant \(M_2\).
\end{remark}

\section{Generalised characteristics and local invariance of the singular set}\label{sec3}

In this section we prove Theorems~\ref{thm:selected-eikonal-branch} and~\ref{thm:step2-distance}. We first
construct generalised characteristics of $h$-semiconcave functions and prove Theorem~\ref{thm:selected-eikonal-branch},
and then we study the distance function from the boundary in Carnot groups of step $2$.

For $\xi\in H_x$ we set $\xi^\flat:=\langle\xi,\cdot\rangle_{H_x}\in H_x^*$, so that by \eqref{eq:sharp} the maps
$p\mapsto p^\sharp$ and $\xi\mapsto\xi^\flat$ are inverse to each other. Moreover, if $q:=(dL_x)_e^*p$, then
$q(X_i(e))=p(X_i(x))$ for $i=1,\dots,m$, and so by \eqref{eq:sharp} we have
\begin{equation}\label{eq:sharp-translate}
p^\sharp=(dL_x)_e\,q^\sharp=\sum_{i=1}^m q(X_i(e))\,X_i(x),
\qquad\text{equivalently}\qquad q^\sharp=(dL_{x^{-1}})_x\,p^\sharp .
\end{equation}

\begin{lemma}\label{lem:F-map}
Let $u:\Omega\to\mathbb R$ be $h$-semiconcave. Then the set-valued map
\begin{equation}\label{eq:F-def}
\mathcal F_u(x):=\bigl\{p^\sharp:\ p\in D_H^+u(x)\bigr\}\subset H_x\subset T_xG,\qquad x\in\Omega,
\end{equation}
has nonempty compact convex values, is locally bounded and is upper semicontinuous. Consequently,
for every $x_0\in\Omega$ there exist $\tau>0$ and an absolutely continuous curve
$\gamma:[0,\tau]\to\Omega$ with $\gamma(0)=x_0$ and
\begin{equation}\label{eq:inclusion}
\dot\gamma(t)\in\mathcal F_u(\gamma(t))\qquad\text{for a.e. }t\in[0,\tau].
\end{equation}
\end{lemma}

\begin{proof}
Fix $x\in\Omega$. By Proposition~\ref{prop:general.semiconcavity}(2), (4) and (5), $D_H^+u(x)$ is
nonempty and compact, and it is convex by Definition~\ref{def:hor.frechet.superd_alt}. Since $p\mapsto p^\sharp$ is linear, $\mathcal F_u(x)$ carries the same properties. 

For $p\in H_x^*$ we write $q:=(dL_x)_e^*p$. To see that $\mathcal F_u$ is locally bounded, let
$K\Subset\Omega$, let $L$ be a $d_{CC}$-Lipschitz constant of $u$ on a neighbourhood of $K$, and let $M_K$ be such that  $|X_i|\le M_K$ on $K$ for $i=1,\dots,m$. For $x\in K$ and $p\in D_H^+u(x)$, by
Proposition~\ref{prop:general.semiconcavity}(5), the Euclidean norm of
$p^\sharp=\sum_{i=1}^m q(X_i(e))\,X_i(x)\in T_xG$ is at most
\[
|p^\sharp| \le M_K\sum_{i=1}^m|q(X_i(e))|\le M_K\sqrt m\,\Bigl(\sum_{i=1}^m q(X_i(e))^2\Bigr)^{1/2}=M_K\sqrt m\,|q|\le M_K\sqrt m\,L ,
\]
Now, since $\mathcal F_u$ is locally bounded with compact values, it is upper semicontinuous provided that
its graph is closed. To prove the latter, let $x_j\to x$ in $\Omega$ and $p_j\in D_H^+u(x_j)$ be such that $(p_j^\sharp)_j$ converges in $\R^n$, and set
$q_j:=(dL_{x_j})_e^*p_j$ and $\xi:=\lim_jp_j^\sharp$. Since $x_j\to x$, we have
\[
q_j^\sharp=(dL_{x_j^{-1}})_{x_j}\,p_j^\sharp\ \longrightarrow\ a:=(dL_{x^{-1}})_x\,\xi\in V_1 .
\]
Hence $q_j\to a^\flat$ in $V_1^*$, and
Proposition~\ref{prop:general.semiconcavity}(4) with $u_n=u$ gives $a^\flat=(dL_x)_e^*p$ for some
$p\in D_H^+u(x)$. Therefore $\xi=(dL_x)_e\,a=p^\sharp\in\mathcal F_u(x)$.

Finally, we apply, see e.g.  \cite[Chapter~2, Section~1, Theorem~3]{AC84}  to the map $F(t,x):=\mathcal F_u(x)$ on the open set $\R\times\Omega\ni(0,x_0)$, and see that  there exist $\tau>0$ and an absolutely
continuous $\gamma:[0,\tau]\to\Omega$ with $\gamma(0)=x_0$ satisfying \eqref{eq:inclusion}, and this finishes the proof.
\end{proof}

\begin{lemma}\label{lem:m_u-semicontinuous}
Let $u:\Omega\to\R$ be $h$-semiconcave. Then the function
\begin{equation}\label{eq:m_u}
m_u(x):=\min\{|p|:\ p\in D_H^+u(x)\}, \qquad x\in\Omega,
\end{equation}
is lower semicontinuous, and the minimum in \eqref{eq:m_u} is attained at exactly one point of
$D_H^+u(x)$.
\end{lemma}

\begin{proof}
The minimum exists, since $D_H^+u(x)$ is nonempty and compact by
Proposition~\ref{prop:general.semiconcavity}(2), (4) and (5), and it is attained at exactly one
point, since $D_H^+u(x)$ is convex and $p\mapsto|p|^2$ is
strictly convex. Let $x_j\to x$ in $\Omega$. Passing to
a subsequence, we may assume that $m_u(x_j)\to\ell:=\liminf_{j\to\infty}m_u(x_j)$. Choose
$p_j\in D_H^+u(x_j)$ with $|p_j|=m_u(x_j)$ and set $q_j:=(dL_{x_j})_e^*p_j$, so that $|q_j|=|p_j|$.
By Proposition~\ref{prop:general.semiconcavity}(5), the sequence $(q_j)$ is bounded, and so, up to
a further subsequence, $q_j\to q$ in $H_e^*$, and $|q|=\ell$. By
Proposition~\ref{prop:general.semiconcavity}(4) with $u_n=u$ we have $q=(dL_x)_e^*p$ for some $p\in D_H^+u(x)$.
Therefore $m_u(x)\le|p|=|q|=\ell$, and this completes the proof. 
\end{proof}

Theorem~\ref{thm:selected-eikonal-branch} is the counterpart on Carnot groups of the following theorem of Cannarsa and Yu \cite{CY09}.  We recall it here. 

\begin{theorem}[{\cite[Theorem~3.2 and Example~3.6]{CY09}}]\label{thm:CY}
Let $\Omega\subset\R^n$ be open, let $u:\Omega\to\R$ be semiconcave with linear modulus, let
$x_0\in\Omega$, and let $p_0$ be the element of minimal norm of $D^+u(x_0)$.
Then there exist $\sigma>0$ and a Lipschitz continuous curve $\xi:[0,\sigma]\to\Omega$ with
$\xi(0)=x_0$ such that
\begin{enumerate}
\item $\dot\xi(s)\in D^+u(\xi(s))$ for a.e.\ $s\in[0,\sigma]$.
\item The right derivative $\dot\xi_+(0)$ exists and $\dot\xi_+(0)=p_0$.
\item $\displaystyle\lim_{t\to0^+}\operatorname*{ess\,sup}_{s\in[0,t]}\bigl|\dot\xi(s)-p_0\bigr|=0$.
\end{enumerate}
\end{theorem}

\begin{proof}[Proof of Theorem~\ref{thm:selected-eikonal-branch}]
By Lemma~\ref{lem:m_u-semicontinuous}, $D_H^+u(x_0)$ has exactly one element of minimal norm, so $p_0$
is well-defined. Let $V$ be an open set such that $x_0\in V\Subset \Omega$, and choose $r>0$ so that
\[
U:=\overline{B_{\mathbb R^n}(x_0,r)}\subset V.
\]
Applying Proposition~\ref{prop:smooth-approx} in $V$ with $p_{x_0}=p_0$, we obtain smooth
functions $u_j\in C^\infty(V)$ and constants $M_0,M_1,M_2\ge0$ such that
\begin{equation}\label{eq:approx-bounds-proof}
\begin{gathered}
u_j\to u \quad\text{uniformly on }V,\\
|u_j|\le M_0,\qquad |\nabla_Hu_j|\le M_1\quad\text{on }V,\\
\sum_{i,k=1}^{m}a_ia_k\frac{X_iX_k+X_kX_i}{2}u_j\le M_2|a|^2\quad\text{on }V,\ \forall a\in\R^m,\\
\nabla_Hu_j(x_0)\to p_0 \quad\text{in }H_{x_0}^*.
\end{gathered}
\end{equation}
For every $j$, we define the function $F_j \in C^{\infty}(V)$ by 
\[ 
F_j(x):=\sum_{i=1}^m (X_i u_j)(x)\,X_i(x),\qquad x\in V.
\]
We have 
\[
|F_j(x)|
=\Bigl|\sum_{i=1}^m (X_i u_j)(x)\,X_i(x)\Bigr|
\le C_U |\nabla_Hu_j(x)|
\le C_U M_1
\qquad \forall x\in U,
\]
where we have set \[
C_U:=\sup_{x\in U}\Bigl(\sum_{i=1}^m |X_i(x)|^2\Bigr)^{1/2}<\infty
\]
We now set
\[
\tau:=\frac{r}{2\sqrt n\,C_U(M_1+1)} ,
\]
and, for every $j$, we consider the Cauchy problem
\begin{equation}\label{eq:smooth-char-ode-proof}
\dot\gamma_j(t)=F_j(\gamma_j(t)),\qquad \gamma_j(0)=x_0.
\end{equation}
For $x\in\R^n$ let $\|x\|:=\sum_{i=1}^n|x_i|$,  so that $|x|\le\|x\|\le\sqrt n\,|x|$. We apply the Cauchy--Peano theorem, cf. \cite[Chapter~1, Theorem~1.2 and Section~5]{CL84}, on the set $[-\tau,\tau]\times\{x:\ \|x-x_0\|\le r\} \subset [-\tau,\tau]\times U$.
By the above, we have $\|F_j\|\le\sqrt n\,|F_j|\le M:=\sqrt n\,C_UM_1$, and the theorem provides a $C^1$
solution $\gamma_j$ of \eqref{eq:smooth-char-ode-proof} on $|t|\le\min\{\tau,r/M\}$, which
satisfies $\|\gamma_j(t)-x_0\|\le M|t|$. By the choice of $\tau$ we have $r/M\ge2\tau$, so
$\gamma_j$ is defined on $[0,\tau]$, and $M\tau\le r/2$, so
$|\gamma_j(t)-x_0|\le\|\gamma_j(t)-x_0\|\le r/2$ for $t\in[0,\tau]$. Hence
$\gamma_j([0,\tau])\subset U\subset V$ and $|\dot\gamma_j|=|F_j(\gamma_j)|\le C_UM_1$ on $[0,\tau]$.
Now let $K\subset\Omega$ be compact and $x_0\in K$. We take the same $V$ with $K\subset V\Subset\Omega$ for all
$x_0\in K$ and $r:=\frac12\operatorname{dist}(K,\partial V)$. Since $C_U\le C_V:=\sup_{V}(\sum_i|X_i|^2)^{1/2}$,
all the above holds with $C_V$ in place of $C_U$. Since $M_1$ depends only on $V$, see
Proposition~\ref{prop:smooth-approx}, $\tau$ is independent of $x_0\in K$, which proves the last part of the theorem.
For $j\ge1$, we define
\[
a_j(t):=\Bigl((dL_{\gamma_j(t)})_e^*\nabla_Hu_j(\gamma_j(t))\Bigr)^\sharp\in V_1,\qquad t\in[0,\tau].
\]
Hence we can write
\[
a_j(t)=\sum_{i=1}^m a_{j,i}(t)\,X_i(e)\qquad\text{with}\qquad a_{j,i}(t)=(X_iu_j)(\gamma_j(t)).
\]
By the definition of $F_j$ and \eqref{eq:smooth-char-ode-proof} we have
\begin{equation}\label{eq:aj-definition-proof}
(dL_{\gamma_j(t)^{-1}})_{\gamma_j(t)}\dot\gamma_j(t)=a_j(t)
\qquad\forall t\in[0,\tau],
\end{equation}
and by \eqref{eq:approx-bounds-proof} we have
\begin{equation}\label{eq:aj-bound-proof}
|a_j(t)|=|\nabla_Hu_j(\gamma_j(t))|\le M_1\qquad \forall t\in[0,\tau].
\end{equation}
Differentiating, we get
\[
\dot a_{j,i}(t)
=\sum_{k=1}^m a_{j,k}(t)\,X_kX_i u_j(\gamma_j(t)).
\]
Therefore, by \eqref{eq:sym-identity} and \eqref{eq:approx-bounds-proof} we can obtain
\begin{equation}\label{eq:energy-ineq-proof}
\frac d{dt}\frac{|a_j(t)|^2}{2}=\sum_{i,k=1}^m a_{j,i}(t)a_{j,k}(t)\frac{X_kX_i+X_iX_k}{2}u_j(\gamma_j(t))\le M_2|a_j(t)|^2
\qquad\forall t\in[0,\tau].
\end{equation}
Applying Gr\"onwall's lemma to the function $t\mapsto|a_j(t)|^2$ gives
\begin{equation}\label{eq:aj-gronwall-proof}
|a_j(t)|^2\le e^{2M_2t}|a_j(0)|^2
\qquad \forall t\in[0,\tau].
\end{equation}
Set $a_0:=\bigl((dL_{x_0})_e^*p_0\bigr)^\sharp\in V_1$.
We claim that for every $\varepsilon>0$ there exist $j_\varepsilon\in\N$ and $t_\varepsilon>0$ such that
\begin{equation}\label{eq:aj-near-p0-proof}
|a_j(s)-a_0|\le\varepsilon\qquad\forall\, j\ge j_\varepsilon,\ \forall\, s\in[0,t_\varepsilon].
\end{equation}
Assume by contradiction that the latter is not true. Then there exist
$\varepsilon_0>0$, a subsequence $j_\ell\to\infty$, and  $s_\ell\rightarrow0$ such that
\[
|a_{j_\ell}(s_\ell)-a_0|\ge \varepsilon_0
\qquad \forall \ell.
\]
By \eqref{eq:aj-bound-proof}, the sequence $(a_{j_\ell}(s_\ell))_\ell$ is bounded in $V_1$, and so, up to a
further subsequence, we have
\[
a_{j_\ell}(s_\ell)\to b\qquad\text{for some } b\in V_1 .
\]
Letting $\ell\to\infty$ in $|a_{j_\ell}(s_\ell)-a_0|\ge \varepsilon_0$, we get $|b-a_0|\ge \varepsilon_0$.
Set
\[
x_\ell:=\gamma_{j_\ell}(s_\ell),
\qquad
p_\ell:=\nabla_Hu_{j_\ell}(x_\ell)\in D_H^+u_{j_\ell}(x_\ell).
\]
 Then we have
\[
\bigl((dL_{x_\ell})_e^*p_\ell\bigr)^\sharp
=\bigl((dL_{\gamma_{j_\ell}(s_\ell)})_e^*\nabla_H u_{j_\ell}(\gamma_{j_\ell}(s_\ell))\bigr)^\sharp
=a_{j_\ell}(s_\ell)\to b.
\]
Now, since $\gamma_{j_\ell}(0)=x_0$ and $|\dot\gamma_{j_\ell}|\le C_U M_1$ on $[0,\tau]$, we have
\[
|x_\ell-x_0|
=|\gamma_{j_\ell}(s_\ell)-x_0|
\le C_U M_1 s_\ell \to 0,
\]
and we have proved that $x_\ell\to x_0$. Moreover, by Remark~\ref{rem:h-semiconcavityu_j} the functions $u_{j_\ell}$ are $h$-semiconcave on $V$ with a common
semiconcavity constant and converge uniformly to $u$ on $V$. We can then apply Proposition~\ref{prop:general.semiconcavity}(4) and get
$b^\flat=(dL_{x_0})_e^*p$ for some $p\in D_H^+u(x_0)$.
On the other hand by \eqref{eq:aj-gronwall-proof} we have
\[
|a_{j_\ell}(s_\ell)|\le e^{M_2s_\ell}|a_{j_\ell}(0)|.
\]
Since $\gamma_j(0)=x_0$ and $\nabla_Hu_j(x_0)\to p_0$ by \eqref{eq:approx-bounds-proof}, we have
$a_j(0)\to a_0$, and so letting $\ell\to\infty$ in the latter inequality we get $|b|\le|p_0|$.
Since $|p|=|b|$, $p$ is an element of minimal norm of $D_H^+u(x_0)$, and so by
Lemma~\ref{lem:m_u-semicontinuous} we have $p=p_0$. Therefore $b^\flat=(dL_{x_0})_e^*p_0$, i.e.\ $b=a_0$,
contradicting $|b-a_0|\ge \varepsilon_0$, and we have proved \eqref{eq:aj-near-p0-proof}. By the above, the curves $\gamma_j$ are $C_UM_1$-Lipschitz on $[0,\tau]$ and take values in
$U$. By the Arzel\`a--Ascoli theorem, after passing to a subsequence, we have
\begin{equation}\label{eq:gammaj-unif-proof}
\gamma_j\to\gamma\quad\text{uniformly on }[0,\tau]
\end{equation}
for some $C_UM_1$-Lipschitz curve $\gamma:[0,\tau]\to U$.
Also, by \eqref{eq:aj-bound-proof}, the sequence $(a_j)_j$ is bounded in
$L^\infty(0,\tau;V_1)$. Hence, after passing to a further subsequence,
\begin{equation}\label{eq:aj-weakstar-proof}
a_j \stackrel{*}{\rightharpoonup} a
\qquad\text{weakly-* in }L^\infty(0,\tau;V_1)
\end{equation}
for some $a\in L^\infty(0,\tau;V_1)$. Write $a=\sum_{i=1}^m a_iX_i(e)$. By
\eqref{eq:aj-definition-proof}, we can write
\[
\dot\gamma_j=\sum_{i=1}^m a_{j,i}\,X_i(\gamma_j)
=\sum_{i=1}^m a_{j,i}\bigl(X_i(\gamma_j)-X_i(\gamma)\bigr)+\sum_{i=1}^m a_{j,i}\,X_i(\gamma).
\]
The first sum tends to $0$ uniformly on $[0,\tau]$, since the $a_{j,i}$ are bounded by
\eqref{eq:aj-bound-proof} and $X_i(\gamma_j)\to X_i(\gamma)$ uniformly by \eqref{eq:gammaj-unif-proof}.
Now, for the second, notice that for every $\varphi\in L^1(0,\tau;\R^n)$ the function $X_i(\gamma)\cdot\varphi$ belongs
to $L^1(0,\tau)$, since $X_i(\gamma)$ is bounded, and so \eqref{eq:aj-weakstar-proof} gives
$\int_0^\tau a_{j,i}\,X_i(\gamma)\cdot\varphi\,dt\to\int_0^\tau a_i\,X_i(\gamma)\cdot\varphi\,dt$. Hence
\begin{equation}\label{eq:gammadot-weak-proof}
\dot\gamma_j \stackrel{*}{\rightharpoonup} \sum_{i=1}^m a_iX_i(\gamma)\qquad\text{in }L^\infty(0,\tau;\R^n).
\end{equation}
Now fix $t\in[0,\tau]$. We have $\gamma_j(t)=x_0+\int_0^t\dot\gamma_j(s)\,ds$.
Applying \eqref{eq:gammadot-weak-proof} with $\varphi=\mathbf 1_{[0,t]}e_k$, $k=1,\dots,n$, where $(e_k)_k$ is the
standard basis of $\R^n$, and using that $\gamma_j(t)\to\gamma(t)$ by \eqref{eq:gammaj-unif-proof}, we obtain
\[
\gamma(t)=x_0+\int_0^t\sum_{i=1}^m a_i(s)\,X_i(\gamma(s))\,ds\qquad\text{for all }t\in[0,\tau].
\]
The integrand is bounded, hence
\begin{equation}\label{eq:gamma-a-proof}
\dot\gamma(t)=\sum_{i=1}^m a_i(t)\,X_i(\gamma(t)),\qquad\text{i.e.}\qquad
(dL_{\gamma(t)^{-1}})_{\gamma(t)}\dot\gamma(t)=a(t)
\qquad\text{for a.e. }t\in[0,\tau].
\end{equation}

We now prove \eqref{eq:selected-inclusion}. Let $\mathcal F_u$ be the set-valued map \eqref{eq:F-def},
extended by $\mathcal F_u(x):=\R^n$ for $x\in\R^n\setminus\Omega$. By Lemma~\ref{lem:F-map} the map $\mathcal F_u$ is upper
semicontinuous with nonempty closed convex values. We claim that
\begin{equation}\label{eq:dist-to-F-proof}
\operatorname{dist}\bigl(\dot\gamma_j(t),\mathcal F_u(\gamma(t))\bigr)\to0\qquad\text{for every }t\in[0,\tau].
\end{equation}
Fix $t\in[0,\tau]$. Since $(\dot\gamma_j(t))_j$ is bounded, it suffices to show that the limit of every convergent
subsequence of $(\dot\gamma_j(t))_j$ belongs to $\mathcal F_u(\gamma(t))$. Let $\dot\gamma_{j_k}(t)\to c$, and set $x_k:=\gamma_{j_k}(t)\to\gamma(t)$ and
$p_k:=\nabla_Hu_{j_k}(x_k)\in D_H^+u_{j_k}(x_k)$. By
the definition of $a_j$ and \eqref{eq:aj-definition-proof} we have
\[
(dL_{x_k})_e^*p_k=a_{j_k}(t)^\flat,\qquad
a_{j_k}(t)=(dL_{x_k^{-1}})_{x_k}\dot\gamma_{j_k}(t)\longrightarrow c_0:=(dL_{\gamma(t)^{-1}})_{\gamma(t)}c \in V_1.
\]
Since the $u_j$ are $h$-semiconcave on $V$
with a common semiconcavity constant and converge uniformly to $u$ on $V$,
Proposition~\ref{prop:general.semiconcavity}(4), applied in $V$, gives $c_0^\flat=(dL_{\gamma(t)})_e^*p$
for some $p\in D_H^+u(\gamma(t))$, so that $c=(dL_{\gamma(t)})_e\,c_0=p^\sharp\in\mathcal F_u(\gamma(t))$, and we have proved the claim  \eqref{eq:dist-to-F-proof}. By \eqref{eq:gammaj-unif-proof} and \eqref{eq:dist-to-F-proof}, for every $t\in[0,\tau]$ we have
\[
\operatorname{dist}\Bigl(\bigl(\gamma_j(t),\dot\gamma_j(t)\bigr),\operatorname{Graph}(\mathcal F_u)\Bigr)\to0.
\]
Moreover,
$\gamma_j\to\gamma$ uniformly, and by \eqref{eq:gammadot-weak-proof} and \eqref{eq:gamma-a-proof} we have
$\dot\gamma_j\stackrel{*}{\rightharpoonup}\dot\gamma$ in $L^\infty(0,\tau;\R^n)$, and so
$\dot\gamma_j\rightharpoonup\dot\gamma$ weakly in $L^1(0,\tau;\R^n)$. Hence, by the Convergence Theorem, see e.g.\
\cite[Chapter~1, Section~4, Theorem~1]{AC84}, we get $\dot\gamma(t)\in\mathcal F_u(\gamma(t))$ for a.e.\
$t\in[0,\tau]$, which is \eqref{eq:selected-inclusion}.
We now prove
\begin{equation}\label{eq:selected-control-limit-proof}
\lim_{t\to0^+}\operatorname*{ess\,sup}_{s\in[0,t]}|a(s)-a_0|=0,
\end{equation}
which, by \eqref{eq:gamma-a-proof} and since $a_0=(dL_{x_0^{-1}})_{x_0}p_0^\sharp$ by \eqref{eq:sharp-translate}, is
\eqref{eq:selected-control-limit}. Let $\varepsilon>0$ and let $j_\varepsilon$, $t_\varepsilon$ be as in
\eqref{eq:aj-near-p0-proof}. By \eqref{eq:aj-weakstar-proof}, $(a_j)_{j\ge j_\varepsilon}$ converges weakly
to $a$ in $L^2(0,t_\varepsilon;V_1)$, so by Mazur's lemma $a$ is the a.e.\ limit on $[0,t_\varepsilon]$ of
a sequence of convex combinations of the $a_j$, $j\ge j_\varepsilon$. By \eqref{eq:aj-near-p0-proof}, the $a_j$ with $j\ge j_\varepsilon$ take values in the closed convex set
$\{v\in V_1:\ |v-a_0|\le\varepsilon\}$ on $[0,t_\varepsilon]$, hence so do their convex combinations, and so does
$a(s)$ for a.e.\ $s\in[0,t_\varepsilon]$, that is, $\operatorname*{ess\,sup}_{s\in[0,t_\varepsilon]}|a(s)-a_0|\le\varepsilon$.
Since $\varepsilon>0$ was arbitrary, we get \eqref{eq:selected-control-limit-proof}.
By \eqref{eq:gamma-a-proof} we have $\dot\gamma(s)=(dL_{\gamma(s)})_e\,a(s)$ for a.e.\ $s\in[0,\tau]$,
and by \eqref{eq:sharp-translate} we have $p_0^\sharp=(dL_{x_0})_e\,a_0$. Hence, for $t\in(0,\tau]$ we have
\[
\frac{\gamma(t)-x_0}{t}-p_0^\sharp
=\frac1t\int_0^t(dL_{\gamma(s)})_e\bigl(a(s)-a_0\bigr)\,ds
+\frac1t\int_0^t\bigl((dL_{\gamma(s)})_e-(dL_{x_0})_e\bigr)a_0\,ds .
\]
Since $\gamma([0,\tau])\subset U$, we have $|(dL_{\gamma(s)})_ev|\le C_U|v|$ for $v\in V_1$, and so the first
term is bounded by
\[
C_U\operatorname*{ess\,sup}_{s\in[0,t]}|a(s)-a_0|,
\]
which tends to $0$ as $t\to0^+$ by \eqref{eq:selected-control-limit-proof}, and since the second term
tends to $0$ as well, the right derivative $\dot\gamma_+(0)$ exists and we have $\dot\gamma_+(0)=p_0^\sharp$,
which is (2).
Finally, by \eqref{eq:aj-definition-proof} and the definition of $a_j$ we have
\[
\frac{d}{dt}u_j(\gamma_j(t))=\sum_{i=1}^m a_{j,i}(t)\,(X_iu_j)(\gamma_j(t))=|a_j(t)|^2\ge0,
\]
and so
$u_j\circ\gamma_j$ is nondecreasing on $[0,\tau]$. Now, since $u_j\to u$ uniformly on $V$ and
$\gamma_j\to\gamma$ uniformly, the function $u\circ\gamma$ is also nondecreasing on $[0,\tau]$, which is (4), and the proof is complete.
\end{proof}

Recall, see \cite[Section~4 and Proposition~4.1]{EGV24}, that a continuous function $u:\Omega\to\R$ is a
\emph{viscosity subsolution} (resp.\ \emph{supersolution}) of $|\nabla_Hu|=1$ in $\Omega$ if and only if
$|q|\le1$ for all $x_0\in\Omega$ and $q\in\partial_X^+u(x_0)$ (resp.\ $|q|\ge1$ for all $x_0\in\Omega$
and $q\in\partial_X^-u(x_0)$), where the \emph{first order superjet} and \emph{subjet} of $u$ at
$x_0$ are
\[
\partial_X^+u(x_0):=\Bigl\{q\in V_1:\ u(x)\le u(x_0)+\langle q,\pi(x_0^{-1}x)\rangle+o\bigl(d_{CC}(x_0,x)\bigr)
\ \text{as } x\to x_0\Bigr\},
\]
\[
\partial_X^-u(x_0):=\Bigl\{q\in V_1:\ u(x)\ge u(x_0)+\langle q,\pi(x_0^{-1}x)\rangle+o\bigl(d_{CC}(x_0,x)\bigr)
\ \text{as } x\to x_0\Bigr\},
\]
with $\pi:G\to V_1$ the projection onto the first stratum as in the definition of $h$-differentiability in
Section~\ref{sec2}, see also
\cite[Proposition~2.2]{EGV24}. A \emph{viscosity solution} is a function which is both a subsolution and a
supersolution.

\begin{lemma}\label{lem:eikonal-superdiff}
Let $u:\Omega\to\R$ be $h$-semiconcave and a viscosity solution of $|\nabla_Hu|=1$ in $\Omega$. Then:
\begin{enumerate}
\item $|\nabla_Hu(x)|=1$ for every $x\in\Omega\setminus\Sigma_H(u)$.
\item $|p|\le1$ for every $x\in\Omega$ and every $p\in D_H^+u(x)$.
\end{enumerate}
\end{lemma}

\begin{proof}
(1) Let $x\in\Omega\setminus\Sigma_H(u)$. By Proposition~\ref{prop:general.semiconcavity}(2),
\eqref{eq:h-diff-expansion} holds at $x$, and so we have
\[
q:=\bigl((dL_x)_e^*\nabla_Hu(x)\bigr)^\sharp\in\partial_X^+u(x)\cap\partial_X^-u(x).
\]
Hence
\cite[Proposition~4.1]{EGV24} gives $|q|\le1$ and $|q|\ge1$. Since $|q|=|\nabla_Hu(x)|$ we get (1).

(2) Let $x_0\in\Omega$ and $p\in D_H^+u(x_0)$. By Proposition~\ref{prop:general.semiconcavity}(1),
$N:=\Omega\setminus\Sigma_H(u)$ has full measure, so Lemma~\ref{lem:horizontal-caratheodory} gives, for
every $j\in\N$, points $x_{j,i}\in N$ and $\lambda_{j,i}\ge0$ with $\sum_i\lambda_{j,i}=1$ such that
$\bigl|\sum_{i=1}^{m+1}\lambda_{j,i}(dL_{x_{j,i}})_e^*\nabla_Hu(x_{j,i})-(dL_{x_0})_e^*p\bigr|\le1/j$.
Since $u$ satisfies the eikonal equation at the points $x_{j,i}$, we have $|\nabla_Hu(x_{j,i})|=1$, and so
the convex combination has norm at most $1$. Hence $|p|\le1+1/j$ for every $j$, and letting $j\to\infty$
gives (2), and this finishes the proof.
\end{proof}

\noindent
The next corollary is the counterpart of \cite[Corollary~3.3]{CY09}.

\begin{corollary}\label{cor:selected-singular-persistence}
Let $u$, $x_0$, $\tau$ and $\gamma$ be as in Theorem~\ref{thm:selected-eikonal-branch}, and assume moreover
that $u$ is a viscosity solution of $|\nabla_Hu|=1$ in $\Omega$ and that $x_0\in\Sigma_H(u)$. Then there
is $\sigma\in(0,\tau]$ such that $\gamma(t)\in\Sigma_H(u)$ for all $t\in[0,\sigma]$.
\end{corollary}

\begin{proof}
Let $m_u$ be as in \eqref{eq:m_u}. We first prove that
\begin{equation}\label{eq:cor36-characterization}
x\in\Sigma_H(u)\quad\Longleftrightarrow\quad m_u(x)<1 .
\end{equation}
If $x\notin\Sigma_H(u)$, then $D_H^+u(x)=\{\nabla_Hu(x)\}$ by Proposition~\ref{prop:general.semiconcavity}(2),
hence $m_u(x)=|\nabla_Hu(x)|=1$ by Lemma~\ref{lem:eikonal-superdiff}(1). If $x\in\Sigma_H(u)$, then
$D_H^+u(x)$ is not a singleton by Proposition~\ref{prop:general.semiconcavity}(2), and it is convex and
contained in the closed unit ball by Lemma~\ref{lem:eikonal-superdiff}(2).  Hence the midpoint $\bar p:=\frac{p_1+p_2}{2}$ of two distinct $p_1,p_2\in D_H^+u(x)$, with $|p_1|,|p_2|\le1$, also
belongs to $D_H^+u(x)$, and
$|\bar p|^2=\frac12(|p_1|^2+|p_2|^2)-\frac14|p_1-p_2|^2<1$, and so $m_u(x)\le|\bar p|<1$.

Let $p_0$ be as in Theorem~\ref{thm:selected-eikonal-branch}. By \eqref{eq:cor36-characterization} we have $|p_0|=m_u(x_0)<1$. Let $c\in(|p_0|,1)$. By Theorem~\ref{thm:selected-eikonal-branch}(3), there is $\sigma\in(0,\tau]$ such
that $|(dL_{\gamma(t)^{-1}})_{\gamma(t)}\dot\gamma(t)|\le c$ for a.e.\ $t\in[0,\sigma]$. For such $t$, by
Theorem~\ref{thm:selected-eikonal-branch}(1) there is $p_t\in D_H^+u(\gamma(t))$ with $\dot\gamma(t)=p_t^\sharp$, and so
$m_u(\gamma(t))\le|p_t|=|(dL_{\gamma(t)^{-1}})_{\gamma(t)}\dot\gamma(t)|\le c$. Since $m_u\circ\gamma$ is lower semicontinuous, see
Lemma~\ref{lem:m_u-semicontinuous}, and every $t\in[0,\sigma]$ is a limit of points $t_k$ with
$m_u(\gamma(t_k))\le c$, we get $m_u(\gamma(t))\le\liminf_k m_u(\gamma(t_k))\le c<1$ for every
$t\in[0,\sigma]$, and \eqref{eq:cor36-characterization} gives $\gamma(t)\in\Sigma_H(u)$, and the proof is complete.
\end{proof}

\begin{corollary}\label{cor:global-piecewise-branch}
Let $\Omega\subset G$ be a bounded open set, and assume that $\nu(x):=d_{CC}(x,G\setminus\Omega)$ is
locally $h$-semiconcave in $\Omega$ and a viscosity solution of $|\nabla_H\nu|=1$ in $\Omega$. Then for
every $x_0\in\Omega$ there exists a piecewise generalised characteristic
$\gamma:[0,\infty)\to\Omega$ of $\nu$ issued from $x_0$, see Subsection~\ref{subsec:main-results}.
Moreover, every such curve $\gamma$ satisfies the differential inclusion
\begin{equation}\label{eq:cor37-inclusion}
\dot\gamma(t)\in\bigl\{p^\sharp:\ p\in D_H^+\nu(\gamma(t))\bigr\}\qquad\text{for a.e. }t\ge0 ,
\end{equation}
$\gamma$ is a horizontal curve and we have
\begin{equation}\label{eq:gamma-1-lip}
d_{CC}(\gamma(s),\gamma(t))\le\operatorname{Length}_{CC}(\gamma|_{[s,t]})\le t-s\qquad(0\le s\le t),
\end{equation}
$t\mapsto\nu(\gamma(t))$ is nondecreasing on $[0,\infty)$, and, if $x_0\in\Sigma_H(\nu)$, there is
$\sigma>0$ with $\gamma(t)\in\Sigma_H(\nu)$ for all $t\in[0,\sigma]$.
\end{corollary}

\begin{proof}
Fix $x_0\in\Omega$. Since $\nu$ is $1$-Lipschitz with respect to $d_{CC}$, it is continuous on $G$. Clearly,
$\nu>0$ in $\Omega$ and $\nu=0$ on $G\setminus\Omega$. Hence the set $K:=\{x\in G:\ \nu(x)\ge\nu(x_0)\}$
is closed, since $\nu$ is continuous, and $K\subset\Omega$, since $\nu(x_0)>0$. Since $\Omega$ is bounded,
$K$ is a compact subset of $\Omega$. Let $V$ be an open set with
$K\subset V\Subset\Omega$. Since $D_H^+\nu$, $\Sigma_H(\nu)$ and the viscosity property are local
notions, Theorem~\ref{thm:selected-eikonal-branch} and Corollary~\ref{cor:selected-singular-persistence}
apply to $\nu|_V$ in $V$. By assumption $\nu$ is $h$-semiconcave in $V$, and so
Theorem~\ref{thm:selected-eikonal-branch} provides $\tau_K>0$ such that for every $y\in K$ there is a
generalised characteristic $\eta_y:[0,\tau_K]\to V$ of $\nu$ issued from $y$, i.e.\ a Lipschitz curve
with $\eta_y(0)=y$ satisfying (1)--(4) of Theorem~\ref{thm:selected-eikonal-branch}. By Theorem~\ref{thm:selected-eikonal-branch}(4) we have
$\nu(\eta_y(t))\ge\nu(y)\ge\nu(x_0)$, i.e.\ $\eta_y([0,\tau_K])\subset K$.

Set $T_k:=k\tau_K$, define the points $y_k\in K$ inductively by $y_0:=x_0$ and
$y_{k+1}:=\eta_{y_k}(\tau_K)$, and set
\[
\gamma(t):=\eta_{y_k}(t-T_k),\qquad t\in[T_k,T_{k+1}],\ k\ge0 .
\]
The curve $\gamma$ is well-defined and continuous, since $\eta_{y_k}(\tau_K)=y_{k+1}=\eta_{y_{k+1}}(0)$, and
$t\mapsto\gamma(T_k+t)=\eta_{y_k}(t)$ is the generalised characteristic $\eta_{y_k}$ issued from
$\gamma(T_k)=y_k$. Since each $\eta_{y_k}$ is Lipschitz continuous, $\gamma$ is locally Lipschitz on $[0,\infty)$. Hence $\gamma$ is a piecewise generalised
characteristic of $\nu$ issued from $x_0$. The rest of the proof only uses that the curves
$t\mapsto\gamma(T_k+t)$ are generalised characteristics of $\nu$, and so it applies to every piecewise
generalised characteristic $\gamma$ of $\nu$ issued from $x_0$, with $\eta_{y_k}:=\gamma(T_k+\cdot)$,
$y_k:=\gamma(T_k)$, and with $V$ replaced by an open set $V'\Subset\Omega$ which contains
$\gamma([0,T_1])$. By Theorem~\ref{thm:selected-eikonal-branch}(1) for $\eta_{y_k}$,
\eqref{eq:cor37-inclusion} holds on each $[T_k,T_{k+1}]$, hence for a.e.\ $t\ge0$. Thus, for a.e.\ $t\ge0$ there is $p_t\in D_H^+\nu(\gamma(t))$ with
$\dot\gamma(t)=p_t^\sharp\in H_{\gamma(t)}$. Since $\gamma$ is locally Lipschitz, it is a horizontal curve with $\dot\gamma(t)=\sum_ia_i(t)X_i(\gamma(t))$, where
$a(t)=\bigl((dL_{\gamma(t)})_e^*p_t\bigr)^\sharp$, so that $|a(t)|=|p_t|\le1$ by Lemma~\ref{lem:eikonal-superdiff}(2). Hence
\[
d_{CC}(\gamma(s),\gamma(t))\le\operatorname{Length}_{CC}(\gamma|_{[s,t]})=\int_s^t|a|\le t-s,
\]
which is \eqref{eq:gamma-1-lip}. Moreover, $\nu\circ\gamma$ is
nondecreasing on each $[T_k,T_{k+1}]$ by Theorem~\ref{thm:selected-eikonal-branch}(4), hence on $[0,\infty)$. Finally, if $x_0\in\Sigma_H(\nu)$, Corollary~\ref{cor:selected-singular-persistence},
applied in $V$ to $\eta_{x_0}$, gives $\sigma\in(0,\tau_K]$ with $\gamma(t)=\eta_{x_0}(t)\in\Sigma_H(\nu)$
for $t\in[0,\sigma]$, completing the proof.
\end{proof}

\begin{theorem}
\label{thm:finite-time-hit-singular}
Under the assumptions of Corollary~\ref{cor:global-piecewise-branch}, for every $x_0\in\Omega$ and every
piecewise generalised characteristic $\gamma$ issued from $x_0$, there exists $\tau_\Sigma(x_0)\in[0,R-\nu(x_0)]$, where $R:=\sup_\Omega\nu<\infty$,  such that
$\gamma(\tau_\Sigma(x_0))\in\Sigma_H(\nu)$.
\end{theorem}

\begin{proof}
We first show that every $x\in\Omega$ with $\nu(x)=R$ belongs to $\Sigma_H(\nu)$. Let $x$ be such a point and assume by contradiction that $x\notin\Sigma_H(\nu)$. Set $v:=\bigl((dL_x)_e^*\nabla_H\nu(x)\bigr)^\sharp\in V_1$. By Lemma~\ref{lem:eikonal-superdiff}(1) we have
$\langle\nabla_H\nu(x),(dL_x)_ev\rangle=|\nabla_H\nu(x)|^2=1$.
Hence, by \eqref{eq:dir-deriv} we get
\[
\nu(x\cdot\exp(\lambda v))=\nu(x)+\lambda+o(\lambda)>R\qquad\text{for }\lambda>0\text{ small},
\]
while $x\cdot\exp(\lambda v)\in\Omega$ for $\lambda$ small, a contradiction.

Next, let $\gamma$ be a piecewise generalised characteristic issued from $x_0$. If $x_0\in\Sigma_H(\nu)$
we take $\tau_\Sigma(x_0):=0$, so assume $x_0\notin\Sigma_H(\nu)$. We claim that if $T\ge0$ is such that
$\gamma(t)\notin\Sigma_H(\nu)$ for all $t\in[0,T]$, then
\begin{equation}\label{eq:nu-linear-growth}
\nu(\gamma(T))=\nu(x_0)+T .
\end{equation}
We set $f(t):=\nu(\gamma(t))$. Since $\nu$ is $1$-Lipschitz, by \eqref{eq:gamma-1-lip} the function $f$ is $1$-Lipschitz.
Let $t\in(0,T)$ be such that $\gamma$ is differentiable at $t$ and satisfies the differential inclusion
\eqref{eq:cor37-inclusion} at $t$, that is, we have $\dot\gamma(t)=p_t^\sharp$ for some $p_t\in D_H^+\nu(\gamma(t))$. Since
$\gamma(t)\notin\Sigma_H(\nu)$,
Proposition~\ref{prop:general.semiconcavity}(2) gives $p_t=\nabla_H\nu(\gamma(t))$. We set $x:=\gamma(t)$ and
$z_h:=x^{-1}\gamma(t+h)$, so that $d_{CC}(e,z_h)=d_{CC}(x,\gamma(t+h))\le|h|$ by \eqref{eq:gamma-1-lip}.
Since $\gamma$ is differentiable at $t$ and $\pi$ is additive, we have 
\[
\pi(z_h)=\pi(\gamma(t+h))-\pi(\gamma(t))=h\,\pi(\dot\gamma(t))+o(h)\qquad\text{as }h\to0 .
\]
Moreover $\dot\gamma(t)=p_t^\sharp\in H_x=(dL_x)_eV_1$, say $\dot\gamma(t)=(dL_x)_ea$ with $a\in V_1$. Now, since
$\pi(x\cdot\exp(sa))=\pi(x)+sa$ by additivity, differentiating at $s=0$ gives
$\pi(\dot\gamma(t))=\pi\bigl((dL_x)_ea\bigr)=a$, and therefore
\[
(dL_x)_e\pi(z_h)=h\,\dot\gamma(t)+o(h)\qquad\text{as }h\to0 .
\]
Now, by \eqref{eq:h-diff-expansion} we get
\[
\begin{aligned}
f(t+h)-f(t)=\nu(x\cdot z_h)-\nu(x)
&=h\,\langle\nabla_H\nu(x),\dot\gamma(t)\rangle+o(h)\\
&=h\,|\nabla_H\nu(x)|^2+o(h)=h+o(h),
\end{aligned}
\]
where we have used $\dot\gamma(t)=\nabla_H\nu(x)^\sharp$, $\langle p,p^\sharp\rangle=|p|^2$ for $p\in H_x^*$,
and the fact that $|\nabla_H\nu(x)|^2=1$. Hence $f'(t)=1$ for a.e.\ $t\in[0,T]$. Now, since
$f$ is Lipschitz, it is absolutely continuous, and so we have
\[
\nu(\gamma(T))-\nu(x_0)=f(T)-f(0)=\int_0^Tf'(t)\,dt=T,
\]
and we have proved \eqref{eq:nu-linear-growth}.

Now, for the last part, assume by contradiction that $\gamma(t)\notin\Sigma_H(\nu)$ for
all $t\in[0,R-\nu(x_0)]$. Then \eqref{eq:nu-linear-growth} gives $\nu(\gamma(R-\nu(x_0)))=R$. Since,
as shown at the beginning of the proof, every $x\in\Omega$ with $\nu(x)=R$ belongs to
$\Sigma_H(\nu)$, we get $\gamma(R-\nu(x_0))\in\Sigma_H(\nu)$, and we have reached a contradiction.
Hence $\gamma(\tau_\Sigma(x_0))\in\Sigma_H(\nu)$ for some $\tau_\Sigma(x_0)\in[0,R-\nu(x_0)]$, and
this completes the proof.
\end{proof}

\begin{corollary}\label{cor:component-meets-singular}
Under the assumptions of Theorem~\ref{thm:finite-time-hit-singular}, every connected component $U$
of $\Omega$ satisfies $U\cap\Sigma_H(\nu)\neq\varnothing$. In particular, $\Sigma_H(\nu)\neq\varnothing$
if $\Omega\neq\varnothing$.
\end{corollary}

\begin{proof}
Let $x_0\in U$ and let $\gamma$ be a piecewise generalised characteristic issued from $x_0$, which
exists by Corollary~\ref{cor:global-piecewise-branch}. By Theorem~\ref{thm:finite-time-hit-singular} we have
$\gamma(\tau)\in\Sigma_H(\nu)$ for some $\tau\ge0$. Since $\gamma([0,\tau])$ is a connected subset of
$\Omega$ containing $x_0$, it is contained in $U$, and so  $\gamma(\tau)\in U\cap\Sigma_H(\nu)$.
\end{proof}

\noindent If $\Omega\subset G$ is open, then the following identity is obvious
\[
d_{CC}(x,G\setminus\Omega)=d_{CC}(x,\partial\Omega)\qquad\text{for } x\in\Omega .
\]

\begin{remark}\label{rem:not-general-carnot}
In Carnot groups of step $3$, $\nu$ need not be locally $h$-semiconcave in $\Omega$, and so the hypothesis of
Corollary~\ref{cor:global-piecewise-branch} may fail. Consider for example the step-$3$ Engel group
$\mathcal B_4=\R^4$ with the horizontal frame
$X_1=\partial_1$, $X_2=\partial_2+x_1\partial_3+\frac{x_1^2}{2}\partial_4$, and let
$d_0:=d_{CC}(\cdot,e)$. For $p=(0,x_2,0,0)$ with $x_2\neq0$ the proof of (1.6) in
\cite[Section~4.1]{MM16} gives
\[
\lim_{\lambda\to0}\frac{d_0(p\cdot\exp(\lambda X_1))-d_0(p)}{\lambda^2}=+\infty ,
\]
and so
\[
\frac{d_0(p\cdot\exp(\lambda X_1))+d_0(p\cdot\exp(-\lambda X_1))-2\,d_0(p)}{\lambda^2}\to+\infty
\qquad\text{as }\lambda\to0 ,
\]
so that, by Definition~\ref{DEF:h-semiconcave}, $d_0$ is $h$-semiconcave in no neighbourhood of $p$.
Now fix $R>0$ and let $\Omega:=B_R(e)\setminus\{e\}$, a bounded open set with
$\partial\Omega=\partial B_R(e)\cup\{e\}$. For $x\in\Omega$ we have
$d_{CC}(x,\partial\Omega)=\min\{d_0(x),\,d_{CC}(x,\partial B_R(e))\}$ and, by the triangle
inequality, $d_{CC}(x,\partial B_R(e))\ge R-d_0(x)$. Hence $d_{CC}(\cdot,\partial\Omega)=d_0$ on
$B_{R/2}(e)\setminus\{e\}$. Since $d_0(p)=|x_2|$, the points $p$ with $0<|x_2|<R/2$ lie in
$B_{R/2}(e)\setminus\{e\}$, where $d_{CC}(\cdot,\partial\Omega)=d_0$ and so 
$d_{CC}(\cdot,\partial\Omega)$ is $h$-semiconcave in no neighbourhood of them, i.e.,  it is not
locally $h$-semiconcave in $\Omega$.
\end{remark}

\begin{proposition}\label{prop:dK-local-h-semiconcave}
Let \(G\) be a step $2$ Carnot group, and let \(K\subset G\) be nonempty and closed. Define
\[
d_K(x):=\inf_{z\in K} d_{CC}(x,z),\qquad x\in G.
\]
Then, $d_K^2$ is \(h\)-semiconcave on $G\setminus K$, and $d_K$ is locally \(h\)-semiconcave on $ G\setminus K$. 
\end{proposition}

\begin{proof}
The fact that $d_K^2$ is \(h\)-semiconcave on $G\setminus K$ is \cite[Proposition~6.5]{DLZ25}.
Let $C\ge0$ be the  $h$-semiconcavity constant of $d_K^2$ on $G\setminus K$. 

We now prove that $d_K$ is $h$-semiconcave in every nonempty open set $U\Subset G\setminus K$.
Fix such a set $U$ and set 
\(
\delta:=\min_{\overline U} d_K>0.
\)
Let \(x,y\in U\) with \(x^{-1}y\in \mathcal H_e\) and \([x,y]_H\subset U\). Then, for any  $\lambda\in[0,1]$ using  \eqref{eq:hconcavity.B} we get 
\begin{equation}\label{eq:dK-square-two-point}
d_K(x_\lambda)^2
\ge
(1-\lambda)d_K(x)^2+\lambda d_K(y)^2
-\frac{C}{2}\lambda(1-\lambda)d_{CC}(x,y)^2.
\end{equation}
Set
\[
m:=(1-\lambda)d_K(x)+\lambda d_K(y),
\qquad
\eta:=\frac{C}{2}\lambda(1-\lambda)d_{CC}(x,y)^2\ge0.
\]
Since $t\mapsto t^2$ is convex on $\R$, we have
\[
(1-\lambda)d_K(x)^2+\lambda d_K(y)^2 \ge \bigl((1-\lambda)d_K(x)+\lambda d_K(y)\bigr)^2=m^2.
\]
Together with \eqref{eq:dK-square-two-point} the latter gives
\begin{equation}\label{eq:dK-square-m}
d_K(x_\lambda)^2\ge m^2-\eta.
\end{equation}
We claim that
\begin{equation}\label{eq:dK-two-point-claim}
d_K(x_\lambda)\ge m-\frac{\eta}{\delta}.
\end{equation}
Since \(x,y\in U\), we have $d_K(x)\ge\delta$ and $d_K(y)\ge\delta$, and so $m\ge\delta$. Hence
$d_K(x_\lambda)+m\ge\delta$, and by \eqref{eq:dK-square-m} we get
\[
d_K(x_\lambda)-m=\frac{d_K(x_\lambda)^2-m^2}{d_K(x_\lambda)+m}\ge-\frac{\eta}{d_K(x_\lambda)+m}\ge-\frac{\eta}{\delta},
\]
which is \eqref{eq:dK-two-point-claim}.

Finally, we substitute the definitions of \(m\) and \(\eta\) in \eqref{eq:dK-two-point-claim} and obtain
\[
d_K(x_\lambda)
\ge
(1-\lambda)d_K(x)+\lambda d_K(y)
-\frac{C}{2\delta}\lambda(1-\lambda)d_{CC}(x,y)^2, 
\]
which is \eqref{eq:hconcavity.B} for $u=d_K$ in $U$ with constant $C/\delta$, and this
completes the proof.
\end{proof}

\begin{lemma}\label{lem:dist-viscosity}
Let  $K\subset G$ be nonempty and closed, and let $d_K(x)=\inf_{z\in K}d_{CC}(x,z)$ for $x\in G$.
Then $d_K$ is a viscosity solution of $|\nabla_Hd_K|=1$ in $G\setminus K$.
\end{lemma}

\begin{proof}
By \cite[Proposition~4.1]{EGV24}, it suffices to show that, for every $x_0\in G\setminus K$, we have
$|q|\le1$ for every $q\in\partial_X^+d_K(x_0)$ and $|q|\ge1$ for every $q\in\partial_X^-d_K(x_0)$. Recall
that $d_K$ is $1$-Lipschitz with respect to $d_{CC}$.

Let $x_0\in G\setminus K$ and $q\in\partial_X^+d_K(x_0)$ with $q\neq0$. For $t>0$ set
$x_t:=x_0\cdot\exp(-tq)$, so that $\pi(x_0^{-1}x_t)=-tq$ and $d_{CC}(x_0,x_t)=t|q|$. By the definition of
$\partial_X^+d_K(x_0)$ and by the Lipschitz continuity of $d_K$ we have
\[
-t|q|=-d_{CC}(x_0,x_t)\le d_K(x_t)-d_K(x_0)\le\langle q,-tq\rangle+o(t)=-t|q|^2+o(t)\qquad\text{as } t\to0^+.
\]
Dividing by $t$ and letting $t\to0^+$ gives $|q|^2\le|q|$, that is, $|q|\le1$.

Let now $q\in\partial_X^-d_K(x_0)$ and set $\delta:=d_K(x_0)>0$. Since $K$ is closed, there is $z\in K$ with $d_{CC}(x_0,z)=\delta$. Hence there
is a horizontal curve $c:[0,\delta]\to G$ connecting $x_0$ to $z$ such that 
$\dot c(s)=\sum_{i=1}^ma_i(s)X_i(c(s))$ with $|a(s)|=1$ for a.e.\ $s$. Next, we compare an upper and a lower
bound for $d_K(c(s))-d_K(x_0)$ as $s\to0^+$.

For the upper bound we have 
\begin{equation}\label{eq:dK-upper}
\begin{aligned}
d_K(c(s))-d_K(x_0)
&=\inf_{y\in K}d_{CC}(c(s),y)-\delta
\le d_{CC}(c(s),z)-\delta\\
&\le\operatorname{Length}_{CC}\bigl(c|_{[s,\delta]}\bigr)-\delta
=\int_s^\delta|a(r)|\,dr-\delta
=-s\quad\text{for all } s\in[0,\delta].
\end{aligned}
\end{equation}

For the lower bound we have 
\begin{equation}\label{eq:dK-pi}
\begin{aligned}
d_{CC}(x_0,c(s))&\le\operatorname{Length}_{CC}\bigl(c|_{[0,s]}\bigr)=\int_0^s|a(r)|\,dr=s ,\\
|\pi(x_0^{-1}c(s))|&=|\pi(c(s))-\pi(x_0)|=\Bigl|\int_0^sa(r)\,dr\Bigr|\le\int_0^s|a(r)|\,dr=s .
\end{aligned}
\end{equation}

Since $q\in\partial_X^-d_K(x_0)$, we have $d_K(x)-d_K(x_0)\ge\langle q,\pi(x_0^{-1}x)\rangle-o(d_{CC}(x_0,x))$
as $x\to x_0$. Taking $x=c(s)$ and using \eqref{eq:dK-pi} together with the Cauchy--Schwarz inequality we get
\begin{equation}\label{eq:dK-lower}
d_K(c(s))-d_K(x_0)\ge-|q|\,|\pi(x_0^{-1}c(s))|-o(s)\ge-|q|\,s-o(s)\qquad\text{as } s\to0^+.
\end{equation}

Finally, comparing \eqref{eq:dK-upper} and \eqref{eq:dK-lower} we get $-s\ge-|q|\,s-o(s)$ for small $s>0$.
Dividing by $s$ and letting $s\to0^+$ gives $|q|\ge1$, and the proof is complete.
\end{proof}

\begin{proof}[Proof of Theorem~\ref{thm:step2-distance}]
We apply Proposition~\ref{prop:dK-local-h-semiconcave} with $K=G\setminus\Omega$
to see that $\nu$ is locally $h$-semiconcave in $\Omega$. Moreover $\nu$ is a viscosity solution of the
eikonal equation in $\Omega$ by Lemma~\ref{lem:dist-viscosity}. Hence the assumptions of
Corollary~\ref{cor:global-piecewise-branch} hold, and so there is a piecewise generalised
characteristic of $\nu$ issued from $x_0$, and every such curve has the properties (1), (2) and (4) of
Theorem~\ref{thm:step2-distance}. Finally, property (3) of Theorem~\ref{thm:step2-distance} follows from
Theorem~\ref{thm:finite-time-hit-singular}.
\end{proof}

\section{Failure of global invariance in the Heisenberg group \texorpdfstring{$\mathbb H^1$}{H\textonesuperior}}\label{sec:heisenberg}

\noindent In this section we consider only  the case of the Heisenberg group, and we set  $G=\mathbb H^1$. Let $\Omega\subset\mathbb H^1$ be bounded and open.
From now on we set
\[
\nu(x):=d_{CC}(x,\partial\Omega),\qquad x\in\Omega .
\]
Whenever a curve is defined on an interval $[0,T)$, we allow $T\in(0,\infty]$.

\medskip\noindent Theorem~\ref{thm:step2-distance}(4) guarantees that any $\gamma$ initiating from a singular point $x_0$
remains singular for some time, as in \cite[Corollary~3.3]{CY09}. In the rest of this section we show
that this cannot be improved, in the sense that the counterpart of \eqref{eq:intro-invariance} does not
hold in general in the sub-Riemannian setting that we consider here. Additionally, let $U\subset\Omega$ be an open set as in Assumptions~\ref{ass:two-branches} below. In
Theorem~\ref{thm:two-branch-criterion} we show that every such curve $\gamma$ remains singular as long as it stays
in $U$ if and only if a geometric condition on $U$ holds. In Proposition~\ref{prop:two-branch-example} we give
an explicit $\Omega$ and $U$ for which this condition fails, and so there is such a curve $\gamma$ in $U$ which is
not singular at some time $T_*>0$.

\medskip\noindent
By Proposition~\ref{prop:dK-local-h-semiconcave} and
Lemma~\ref{lem:dist-viscosity} with $K=\mathbb H^1\setminus\Omega$, $\nu$ is locally $h$-semiconcave in
$\Omega$ and a viscosity solution of $|\nabla_H\nu|=1$ in $\Omega$. The group law of $\mathbb H^1$ is
\[
(x,y,z)\cdot(x',y',z')=\bigl(x+x',\,y+y',\,z+z'+\tfrac12(xy'-yx')\bigr),
\]
and the canonical vector fields are $X_1=X=\partial_x-\tfrac y2\,\partial_z$, $X_2=Y=\partial_y+\tfrac x2\,\partial_z$ and
$Z=\partial_z$, and they satisfy the canonical commutation relation $[X,Y]=Z$.

\subsection{A criterion for the propagation of singularities}\label{subsec:criterion}

\begin{assumptions}\label{ass:two-branches}
There are an open set $U\subset\Omega$, where $\Omega\subset\mathbb H^1$ is bounded and open, and two nonempty
closed sets $\Gamma_1,\Gamma_2\subset\partial\Omega$ (not necessarily disjoint) such
that, setting $d_i:=d_{CC}(\cdot,\Gamma_i)$ for $i=1,2$,
\begin{enumerate}
\item $\nu=\min\{d_1,d_2\}$ on $U$,
\item $d_1,d_2\in C^1(U)$.
\end{enumerate}
\end{assumptions}

\noindent Under Assumptions~\ref{ass:two-branches} we have
\begin{equation}\label{eq:two-branch-eikonal}
|\nabla_Hd_1|=|\nabla_Hd_2|=1\qquad\text{on } U .
\end{equation}
Indeed, $d_i$ is locally $h$-semiconcave in $\mathbb H^1\setminus\Gamma_i$ by
Proposition~\ref{prop:dK-local-h-semiconcave} and a viscosity solution of $|\nabla_Hd_i|=1$ in $\mathbb H^1\setminus\Gamma_i$ by
Lemma~\ref{lem:dist-viscosity}. Since $d_i\in C^1(U)$, $d_i$ is horizontally differentiable at every point
of $U$, so that Lemma~\ref{lem:eikonal-superdiff}(1), applied in every open $V\Subset\mathbb H^1\setminus\Gamma_i$,
gives \eqref{eq:two-branch-eikonal}.

\medskip\noindent Under Assumptions~\ref{ass:two-branches} we set
\begin{equation}\label{eq:two-branch-sheet}
S:=\{x\in U:\ d_1(x)=d_2(x)\},\qquad
p_*(x):=\tfrac12\bigl(\nabla_Hd_1(x)+\nabla_Hd_2(x)\bigr),\qquad x\in U,
\end{equation}
and we define $\theta(x)\in[0,\pi]$ for $x\in U$ by \[\cos\theta(x):=\langle\nabla_Hd_1(x),\nabla_Hd_2(x)\rangle.\]

\noindent In the next proposition we compute $D_H^+\nu$ on $S$, and we show that the singular points
of $\nu$ in $U$ are exactly the points $x\in S$ with $\nabla_Hd_1(x)\neq\nabla_Hd_2(x)$.

\begin{proposition}\label{prop:two-branch-characterisation}
Let Assumptions~\ref{ass:two-branches} hold. Then $U\setminus S\subset\mathbb H^1\setminus\Sigma_H(\nu)$,
and for every $x\in S$ we have: 
\begin{enumerate}
\item $D_H^+\nu(x)=\operatorname{co}\{\nabla_Hd_1(x),\nabla_Hd_2(x)\}$, the convex hull of $\nabla_Hd_1(x)$ and $\nabla_Hd_2(x)$, and  $m_\nu(x)=|p_*(x)|=\cos\frac{\theta(x)}2$ where $m_\nu$ is as in Lemma~\ref{lem:m_u-semicontinuous}.
\item $x\in\Sigma_H(\nu)$ if and only if $\nabla_Hd_1(x)\neq\nabla_Hd_2(x)$, if and only if $\theta(x)>0$.
\end{enumerate}
\end{proposition}

\begin{proof}
We first prove that $U\setminus S\subset\mathbb H^1\setminus\Sigma_H(\nu)$. Let $x\in U\setminus S$. Then
$d_1(x)\neq d_2(x)$, and we may assume $d_1(x)<d_2(x)$. Hence, there exists an open set $V$ with $x\in V\subset U$ and $d_1<d_2$ on $V$,  and we have 
$\nu=\min\{d_1,d_2\}=d_1$ on $V$. For $j=1,2$ and $|t|$ small we have $x\cdot\exp(tX_j)\in V$, so that
\[
\frac{d}{dt}\Big|_{t=0}\nu\bigl(x\cdot\exp(tX_j)\bigr)=X_jd_1(x),
\]
since $d_1\in C^1(U)$. Hence $X_j\nu(x)$ exists for $j=1,2$, and so 
$x\notin\Sigma_H(\nu)$. 

From now on we fix $x\in S$. For $v\in V_1$ small enough  we have
$x\cdot\exp(v)\in U$, and so on $U$ we have 
\[
\nu(x\cdot\exp(v))-\nu(x)=\min\bigl\{d_1(x\cdot\exp(v))-d_1(x),\,d_2(x\cdot\exp(v))-d_2(x)\bigr\} .
\]
Let $i\in\{1,2\}$.  Proposition~\ref{prop:dK-local-h-semiconcave}
with $K=\Gamma_i$ shows that $d_i$ is $h$-semiconcave in an open neighbourhood of $x$. Moreover $d_i$ is
horizontally differentiable at $x$. Hence by Proposition~\ref{prop:general.semiconcavity}(2) we get 
\[
d_i(x\cdot\exp(v))-d_i(x)=\langle\nabla_Hd_i(x),(dL_x)_ev\rangle+o(|v|)\qquad\text{as } v\to0 .
\]
Combining the above we obtain 
\begin{equation}\label{eq:two-branch-expansion}
\begin{aligned}
\nu(x\cdot\exp(v))-\nu(x)
&=\min\bigl\{\langle\nabla_Hd_1(x),(dL_x)_ev\rangle,\langle\nabla_Hd_2(x),(dL_x)_ev\rangle\bigr\}\\
&\qquad+o(|v|)\qquad\text{as } v\to0 .
\end{aligned}
\end{equation}
We now prove that, for $p\in H_x^*$, we have 
\begin{equation}\label{eq:two-branch-test}
p\in D_H^+\nu(x)\quad\Longleftrightarrow\quad
\langle p,\xi\rangle\ge\min\{\langle\nabla_Hd_1(x),\xi\rangle,\langle\nabla_Hd_2(x),\xi\rangle\}
\ \ \text{for every }\xi\in H_x .
\end{equation}
Set $g(\xi):=\min\{\langle\nabla_Hd_1(x),\xi\rangle,\langle\nabla_Hd_2(x),\xi\rangle\}-\langle p,\xi\rangle$
for $\xi\in H_x$, and observe that  $g(t\xi)=t\,g(\xi)$ for $t\ge0$. Therefore by  \eqref{eq:two-branch-expansion} we have that for $v\in V_1\setminus\{0\}$
\begin{equation}\label{eq:two-branch-quotient}
\frac{\nu(x\cdot\exp(v))-\nu(x)-\langle p,(dL_x)_ev\rangle}{|v|}
=g\Bigl(\frac{(dL_x)_ev}{|v|}\Bigr)+o(1)\qquad\text{as } v\to0 .
\end{equation}
If $g\le0$ on $H_x$, the $\limsup$ of the left-hand side of \eqref{eq:two-branch-quotient} as $v\to0$ is at
most $0$, which, in turn, implies that $p\in D_H^+\nu(x)$. Otherwise, there is $\xi_0\in H_x$ such that
$g(\xi_0)>0$, and by the homogeneity of $g$, we can assume that $|\xi_0|=1$. For $t>0$ let
$v_t:=t\,(dL_{x^{-1}})_x\xi_0\in V_1$. Then 
\[
(dL_x)_ev_t=t\,\xi_0,\qquad |v_t|=|(dL_x)_ev_t|=t .
\]
In particular $v_t\to0$ as $t\to0^+$, and \eqref{eq:two-branch-quotient} with $v=v_t$ shows that the $\limsup$ of the left-hand side of
\eqref{eq:two-branch-quotient} as $v\to0$ is at least $g(\xi_0)>0$, and so $p\notin D_H^+\nu(x)$.  Hence we have proved
\eqref{eq:two-branch-test}.

We now prove (1). Let $\lambda\in[0,1]$ and $p:=(1-\lambda)\nabla_Hd_1(x)+\lambda\nabla_Hd_2(x)$. For every
$\xi\in H_x$, we have
\[
\langle p,\xi\rangle=(1-\lambda)\langle\nabla_Hd_1(x),\xi\rangle+\lambda\langle\nabla_Hd_2(x),\xi\rangle
\ge\min\{\langle\nabla_Hd_1(x),\xi\rangle,\langle\nabla_Hd_2(x),\xi\rangle\} , 
\]
and so, by \eqref{eq:two-branch-test},
$\operatorname{co}\{\nabla_Hd_1(x),\nabla_Hd_2(x)\}\subset D_H^+\nu(x)$. Conversely, let $p\in D_H^+\nu(x)$ and assume by contradiction that
$p\notin\operatorname{co}\{\nabla_Hd_1(x),\nabla_Hd_2(x)\}$. By the strong separation theorem (see e.g.\ \cite[Cor.~11.4.2]{Roc70}), there are a linear
functional $\Lambda$ on $H_x^*$ and $\alpha\in\R$ such that $\Lambda(p)<\alpha\le\Lambda(q)$ for every
$q\in\operatorname{co}\{\nabla_Hd_1(x),\nabla_Hd_2(x)\}$. Since $H_x$ is finite dimensional, there is
$\xi\in H_x$ with $\Lambda(q)=\langle q,\xi\rangle$ for every $q\in H_x^*$. Hence we have
\[
\langle p,\xi\rangle<\alpha\le\langle q,\xi\rangle\qquad\text{for every } q\in\operatorname{co}\{\nabla_Hd_1(x),\nabla_Hd_2(x)\} .
\]
Taking $q=\nabla_Hd_1(x)$ and $q=\nabla_Hd_2(x)$ gives
$\langle p,\xi\rangle<\min\{\langle\nabla_Hd_1(x),\xi\rangle,\langle\nabla_Hd_2(x),\xi\rangle\}$, which
contradicts \eqref{eq:two-branch-test}. Therefore
$D_H^+\nu(x)=\operatorname{co}\{\nabla_Hd_1(x),\nabla_Hd_2(x)\}$.

Next, for $\lambda\in[0,1]$, since $|\nabla_Hd_1(x)|=|\nabla_Hd_2(x)|=1$, we have 
\[
\begin{aligned}
|(1-\lambda)\nabla_Hd_1(x)+\lambda\nabla_Hd_2(x)|^2&=(1-\lambda)^2+\lambda^2+2\lambda(1-\lambda)\cos\theta(x)\\
&=1-2\lambda(1-\lambda)\bigl(1-\cos\theta(x)\bigr).
\end{aligned}
\]
 Since $1-\cos\theta(x)\ge0$ and $\lambda(1-\lambda)\le\frac14$ with equality at
$\lambda=\frac12$, the minimum over $\lambda\in[0,1]$ is attained at $\lambda=\frac12$, that is, at $p_*(x)$.
Hence, by  the above we have  
\[
m_\nu(x)^2=|p_*(x)|^2=1-\tfrac12\bigl(1-\cos\theta(x)\bigr)=\frac{1+\cos\theta(x)}2=\cos^2\frac{\theta(x)}2, 
\]
and so $m_\nu(x)=|p_*(x)|=\cos\frac{\theta(x)}2$ since $\theta(x)\in[0,\pi]$. Moreover, 
Lemma~\ref{lem:m_u-semicontinuous} applies giving that  $p_*(x)$ is the only element of minimal
norm of $D_H^+\nu(x)$, and we have proved (1).

We now prove (2). Since $\nu$ is $h$-semiconcave in an open neighbourhood of $x$,
Proposition~\ref{prop:general.semiconcavity}(2) shows that $x\notin\Sigma_H(\nu)$ if and only if
$D_H^+\nu(x)$ is a singleton. By (1), the latter  holds if and only if $\nabla_Hd_1(x)=\nabla_Hd_2(x)$. Finally, using that $|\nabla_Hd_1(x)|=|\nabla_Hd_2(x)|=1$ and
$\langle\nabla_Hd_1(x),\nabla_Hd_2(x)\rangle=\cos\theta(x)$, we have
\[
|\nabla_Hd_1(x)-\nabla_Hd_2(x)|^2=2-2\cos\theta(x).
\]
Hence $\nabla_Hd_1(x)\neq\nabla_Hd_2(x)$
if and only if $\cos\theta(x)<1$, that is, since $\theta(x)\in[0,\pi]$, if and only if $\theta(x)>0$.
We have proved (2), and the proof is complete. 
\end{proof}

\begin{proposition}\label{prop:two-branch-flow}
Let Assumptions~\ref{ass:two-branches} hold and let $x_0\in S$. Then the Cauchy problem
\begin{equation}\label{eq:two-branch-flow}
\dot\gamma(t)=p_*(\gamma(t))^\sharp,\qquad\gamma(0)=x_0,
\end{equation}
has a $C^1$ solution $\gamma:[0,T)\to U$ for some $T>0$. Moreover, every $C^1$ solution
$\gamma:[0,T)\to U$ of \eqref{eq:two-branch-flow}, with $T\in(0,\infty]$, has the following properties:
\begin{enumerate}
\item $\gamma(t)\in S$ and $\frac{d}{dt}\nu(\gamma(t))=\cos^2\frac{\theta(\gamma(t))}2$ for $t\in[0,T)$.
\item $\gamma(t)\in\Sigma_H(\nu)$ if and only if $\theta(\gamma(t))>0$, for $t\in[0,T)$.
\item For every $\tau\in(0,T)$, the restriction of $\gamma$ to $[0,\tau]$ is a generalised characteristic
of $\nu$ issued from $x_0$. In particular,
$\dot\gamma(t)\in\bigl\{p^\sharp:\ p\in D_H^+\nu(\gamma(t))\bigr\}$ for $t\in[0,T)$.
\end{enumerate}
\end{proposition}

\begin{proof}
We first prove that \eqref{eq:two-branch-flow} has a $C^1$ solution. We have
\begin{equation}\label{eq:two-branch-pstar}
p_*(x)^\sharp=\sum_{j=1}^2p_*(x)(X_j(x))\,X_j(x)=\sum_{j=1}^2\tfrac12\bigl(X_jd_1+X_jd_2\bigr)(x)\,X_j(x),
\qquad x\in U .
\end{equation}
Since $d_1,d_2\in C^1(U)$, the functions $X_jd_i$, $i,j\in\{1,2\}$, are continuous on $U$, and so
$x\mapsto p_*(x)^\sharp$ is a continuous vector field on $U\subset\R^3$. Now, choose
 $r>0$ such that $\{y\in\R^3:\ \|y-x_0\|\le r\}\subset U$. Then there is
$M>0$ with $\|p_*(y)^\sharp\|\le M$ whenever $\|y-x_0\|\le r$. We apply the Cauchy--Peano theorem, cf.\
\cite[Chapter~1, Theorem~1.2 and Section~5]{CL84}, to \eqref{eq:two-branch-flow} on the set
$[-1,1]\times\{y:\ \|y-x_0\|\le r\}$. The latter provides a $C^1$ solution $\gamma$ of
\eqref{eq:two-branch-flow} on $|t|\le T:=\min\{1,r/M\}$, which satisfies $\|\gamma(t)-x_0\|\le M|t|\le r$
for such $t$. In particular $\gamma(t)\in U$ for $t\in[0,T)$.

Now let $\gamma:[0,T)\to U$ be any $C^1$ solution of \eqref{eq:two-branch-flow}, and let $i\in\{1,2\}$. Then,
for $t\in[0,T)$ we have
\begin{equation}\label{eq:two-branch-derivative}
\begin{aligned}
\frac{d}{dt}d_i(\gamma(t))
&=\nabla_Hd_i(\gamma(t))\bigl(\dot\gamma(t)\bigr)
=\nabla_Hd_i(\gamma(t))\bigl(p_*(\gamma(t))^\sharp\bigr)\\
&=\sum_{j=1}^2\tfrac12\bigl(X_jd_1+X_jd_2\bigr)(\gamma(t))\,\nabla_Hd_i(\gamma(t))\bigl(X_j(\gamma(t))\bigr)\\
&=\sum_{j=1}^2\tfrac12\bigl(X_jd_1+X_jd_2\bigr)(\gamma(t))\,X_jd_i(\gamma(t))
=\langle\nabla_Hd_i,p_*\rangle(\gamma(t)) .
\end{aligned}
\end{equation}
We now prove (1). Let $t\in[0,T)$. Then, since $|\nabla_Hd_1|=|\nabla_Hd_2|=1$, we have
\[
\frac{d}{dt}(d_1-d_2)(\gamma(t))
=\langle\nabla_Hd_1-\nabla_Hd_2,p_*\rangle(\gamma(t))
=\tfrac12\bigl(|\nabla_Hd_1|^2-|\nabla_Hd_2|^2\bigr)(\gamma(t))=0. 
\]
Hence $(d_1-d_2)(\gamma(t))=(d_1-d_2)(\gamma(0))=(d_1-d_2)(x_0)=0$, since $x_0\in S$, that is,
$\gamma(t)\in S$. Therefore $\nu(\gamma(t))=d_1(\gamma(t))$, and by \eqref{eq:two-branch-derivative} we have
\[
\frac{d}{dt}\nu(\gamma(t))=\langle\nabla_Hd_1,p_*\rangle(\gamma(t))
=\tfrac12\bigl(1+\cos\theta(\gamma(t))\bigr)=\cos^2\frac{\theta(\gamma(t))}2 .
\]

To see (2), notice that by (1) we have $\gamma(t)\in S$ for $t\in[0,T)$, so (2) is exactly
Proposition~\ref{prop:two-branch-characterisation}(2) at $\gamma(t)$.

Let us now prove (3). Let $\tau\in(0,T)$. It suffices to show that the restriction of $\gamma$ to
$[0,\tau]$ is a curve as in Theorem~\ref{thm:selected-eikonal-branch}. To this end, we check items
(1)--(4) of Theorem~\ref{thm:selected-eikonal-branch}. For $t\in[0,\tau]$ we have $\gamma(t)\in S$ by (1), hence $p_*(\gamma(t))\in D_H^+\nu(\gamma(t))$ by
Proposition~\ref{prop:two-branch-characterisation}(1), and
\[
\dot\gamma(t)=p_*(\gamma(t))^\sharp\in\bigl\{p^\sharp:\ p\in D_H^+\nu(\gamma(t))\bigr\} .
\]
The latter is item (1). Item (2) holds because $\gamma$ is $C^1$, so that $\dot\gamma_+(0)=\dot\gamma(0)=p_*(x_0)^\sharp$, and
$p_*(x_0)$ is the element of minimal norm of $D_H^+\nu(x_0)$ by
Proposition~\ref{prop:two-branch-characterisation}(1).

For item (3), note that 
\[
\begin{aligned}
&(dL_{\gamma(s)^{-1}})_{\gamma(s)}\dot\gamma(s)-(dL_{x_0^{-1}})_{x_0}p_*(x_0)^\sharp\\
&\qquad=\sum_{j=1}^2\tfrac12\Bigl(\bigl(X_jd_1+X_jd_2\bigr)(\gamma(s))-\bigl(X_jd_1+X_jd_2\bigr)(x_0)\Bigr)X_j(e) .
\end{aligned}
\]
The right-hand side tends to $0$ as $s\to0$. The latter
gives \eqref{eq:selected-control-limit}, which is item (3).

Finally, by (1), $t\mapsto\nu(\gamma(t))$ is $C^1$ on $[0,\tau]$ with derivative
$\cos^2\frac{\theta(\gamma(t))}2\ge0$. Hence it is nondecreasing on $[0,\tau]$, which is item (4). Summarising, the restriction of $\gamma$ to $[0,\tau]$ is a generalised characteristic of $\nu$ issued from $x_0$.
Since $\tau\in(0,T)$ is arbitrary, item (1) also gives the inclusion in (3) for $t\in[0,T)$. We have proved (3), and the proof is complete. 
\end{proof}

\begin{corollary}\label{cor:two-branch-coalescence}
Let Assumptions~\ref{ass:two-branches} hold, let $x_0\in S\cap\Sigma_H(\nu)$ and let $\gamma:[0,T)\to U$
be a $C^1$ solution of \eqref{eq:two-branch-flow}. Set
\[
T_{\mathrm c}:=\inf\{t\in(0,T):\ \theta(\gamma(t))=0\},\qquad\inf\varnothing:=\infty .
\]
Then $T_{\mathrm c}>0$, $\gamma(t)\in\Sigma_H(\nu)$ for $0\le t<\min\{T,T_{\mathrm c}\}$, and
$\gamma(T_{\mathrm c})\notin\Sigma_H(\nu)$ if $T_{\mathrm c}<T$.
\end{corollary}

\begin{proof}
Since $d_1,d_2\in C^1(U)$, the function $\theta=\arccos\langle\nabla_Hd_1,\nabla_Hd_2\rangle$ is continuous
on $U$, so that $\theta\circ\gamma$ is continuous on $[0,T)$. Since $x_0\in S\cap\Sigma_H(\nu)$,
Proposition~\ref{prop:two-branch-characterisation}(2) gives
\[
\theta(\gamma(0))=\theta(x_0)>0 .
\]
Hence there is $\delta\in(0,T)$ with $\theta(\gamma(t))>0$ for $t\in[0,\delta)$, and therefore
$T_{\mathrm c}\ge\delta>0$.

Let $0<t<\min\{T,T_{\mathrm c}\}$. By the definition of $T_{\mathrm c}$ we have $\theta(\gamma(t))\neq0$, and hence
$\theta(\gamma(t))>0$, since $\theta$ takes values in $[0,\pi]$. Summarising, we have shown that \[
\theta(\gamma(t))>0\qquad\text{for } 0\le t<\min\{T,T_{\mathrm c}\} ,
\]
and Proposition~\ref{prop:two-branch-flow}(2) gives $\gamma(t)\in\Sigma_H(\nu)$ for these $t$.

Finally, let $T_{\mathrm c}<T$. Then, since $\theta\circ\gamma$ is continuous, we have
$\theta(\gamma(T_{\mathrm c}))=0$, and Proposition~\ref{prop:two-branch-flow}(2) gives
$\gamma(T_{\mathrm c})\notin\Sigma_H(\nu)$, and this completes the proof.
\end{proof}

\noindent In the next proposition we show that, conversely to Proposition~\ref{prop:two-branch-flow}(3),
every curve which starts from $S$ and satisfies the differential inclusion \eqref{eq:cor37-inclusion}
stays in $S$ and is a $C^1$ solution of \eqref{eq:two-branch-flow}.

\begin{proposition}\label{prop:two-branch-sticking}
Let Assumptions~\ref{ass:two-branches} hold, let $T\in(0,\infty]$, and let $\gamma:[0,T)\to U$ be
absolutely continuous on every compact interval, with $\gamma(0)\in S$, satisfying \eqref{eq:cor37-inclusion}
for a.e.\ $t\in[0,T)$. Then $\gamma(t)\in S$ for every $t\in[0,T)$, and $\gamma$ is a $C^1$ solution of
\eqref{eq:two-branch-flow} with $x_0=\gamma(0)$.
\end{proposition}

\begin{proof}
We set $f:=(d_1-d_2)\circ\gamma$ and 
\begin{equation}\label{eq:sticking-times}
I:=\bigl\{t\in[0,T): \dot\gamma(t)\text{ exists and }\dot\gamma(t)=p^\sharp\text{ for some }p\in D_H^+\nu(\gamma(t))\bigr\}.
\end{equation}
By the assumptions on $\gamma$, $[0,T)\setminus I$ has measure zero. For $t\in I$ we denote by
$p_t\in D_H^+\nu(\gamma(t))$ the covector with $\dot\gamma(t)=p_t^\sharp$. For every $t\in I$, using \eqref{eq:two-branch-derivative} we have 
\begin{equation}\label{eq:sticking-chain}
f'(t)=\bigl(\nabla_Hd_1-\nabla_Hd_2\bigr)(\gamma(t))\bigl(p_t^\sharp\bigr)
=\bigl\langle(\nabla_Hd_1-\nabla_Hd_2)(\gamma(t)),p_t\bigr\rangle. 
\end{equation}
 Moreover, since $d_1-d_2\in C^1(U)$, the functions $f$ and $f^2$ are absolutely continuous on
$[0,\tau]$ for every $\tau\in(0,T)$. Next, we prove that $(f^2)'(t)\le0$ for every $t \in I$. 
Let $t\in I$ and set $x:=\gamma(t)$. We may assume that $f(t) \neq 0$. If $f(t)<0$, then
$d_1(x)<d_2(x)$. Hence,  there is $V$ open with $x\in V\subset U$ so that
\[
\nu=\min\{d_1,d_2\}=d_1\qquad\text{on } V .
\]
Therefore $D_H^+\nu(x)=D_H^+d_1(x)=\{\nabla_Hd_1(x)\}$, since $d_1\in C^1(U)$. Since
$p_t\in D_H^+\nu(x)$ by the definition of $I$, we get $p_t=\nabla_Hd_1(x)$. Hence, by \eqref{eq:sticking-chain} and since $|\nabla_Hd_1(x)|=|\nabla_Hd_2(x)|=1$, we have \[
f'(t)=\bigl\langle\nabla_Hd_1(x)-\nabla_Hd_2(x),\nabla_Hd_1(x)\bigr\rangle=1-\cos\theta(x)\ge0 ,
\]
and the latter combined with  the assumption $f(t)<0$ gives that $(f^2)'(t) \le 0$. Now, if  $f(t)>0$, exchanging $d_1$ and $d_2$, also gives $(f^2)'(t) \le 0$ following the same line of arguments. 
Since $\gamma(0)\in S$, we have $f(0)=0$. Hence, for every $\tau\in(0,T)$ we have
\[
f(\tau)^2=f(0)^2+\int_0^\tau(f^2)'(t)\,dt=\int_{[0,\tau]\cap I}(f^2)'(t)\,dt\le0. 
\]
 Therefore
\begin{equation}\label{eq:sticking-S}
f\equiv0\ \text{ on } [0,T),\qquad\text{i.e.}\qquad \gamma(t)\in S\quad\text{for every } t\in[0,T).
\end{equation}
Next, we prove that
\begin{equation}\label{eq:sticking-velocity}
\dot\gamma(t)=p_*(\gamma(t))^\sharp\qquad\text{for every } t\in I.
\end{equation}
For $t\in I$ and $x=\gamma(t)$, by \eqref{eq:sticking-S} and
Proposition~\ref{prop:two-branch-characterisation}(1), there is $\alpha\in[0,1]$ for which we can write
\[
p_t=(1-\alpha)\nabla_Hd_1(x)+\alpha\nabla_Hd_2(x).
\]
Moreover, by \eqref{eq:sticking-S} we have $f'(t)=0$. Hence, applying \eqref{eq:sticking-chain} we obtain
\[
0=\bigl\langle\nabla_Hd_1(x)-\nabla_Hd_2(x),\,(1-\alpha)\nabla_Hd_1(x)+\alpha\nabla_Hd_2(x)\bigr\rangle
=(1-2\alpha)\bigl(1-\cos\theta(x)\bigr) .
\]
If $\theta(x)>0$, then $\alpha=\frac12$, i.e.\ $p_t=p_*(x)$. If $\theta(x)=0$, then
$\nabla_Hd_1(x)=\nabla_Hd_2(x)$, and so $p_t=\nabla_Hd_1(x)=p_*(x)$.
Since $\dot\gamma(t)=p_t^\sharp$, we get \eqref{eq:sticking-velocity}. Finally, for $t\in[0,T)$ we have
\[
\gamma(t)=\gamma(0)+\int_0^t\dot\gamma(s)\,ds=\gamma(0)+\int_0^tp_*(\gamma(s))^\sharp\,ds,
\]
and so $\gamma$ is a $C^1$ solution of \eqref{eq:two-branch-flow} with $x_0=\gamma(0)$, and this
completes the proof.
\end{proof}

\noindent Assume now, in addition to Assumptions~\ref{ass:two-branches}, that $d_1,d_2\in C^2(U)$. Set
$w:=d_1-d_2\in C^2(U)$, so that $S=\{\xi\in U:\ w(\xi)=0\}$. We write
\[
Dw:=(\partial_xw,\partial_yw,\partial_zw),\qquad S_{\mathrm{reg}}:=\{\xi\in S:\ Dw(\xi)\neq0\}.
\]
Let $\xi=(x,y,z)\in S_{\mathrm{reg}}$. Then one of $\partial_xw(\xi),\partial_yw(\xi),\partial_zw(\xi)$ is
nonzero, say $\partial_zw(\xi)\neq0$,  with  the other two cases being  analogous. By the implicit function
theorem, there are open sets $V\ni(x,y)$ and $J\ni z$ and $\varphi\in C^2(V;J)$
such that $Dw\neq0$ on $V\times J$ and
\begin{equation}\label{eq:sreg-graph}
S_{\mathrm{reg}}\cap(V\times J)=\{(x',y',\varphi(x',y')):\ (x',y')\in V\}.
\end{equation}
that is  $S_{\mathrm{reg}}$ is a $C^2$ surface. Set $\Phi(x',y'):=(x',y',\varphi(x',y'))$ for $(x',y')\in V$, so
that $\Phi(x,y)=\xi$ and
\[
T_\xi S_{\mathrm{reg}}=\operatorname{span}\bigl\{\partial_{x'}\Phi(x,y),\ \partial_{y'}\Phi(x,y)\bigr\}.
\]
By \eqref{eq:sreg-graph} we have $\Phi(V)\subset S$, that is, $w\circ\Phi=0$ on $V$, and so
\[
Dw(\xi)[\partial_{x'}\Phi(x,y)]=\partial_{x'}(w\circ\Phi)(x,y)=0,\qquad
Dw(\xi)[\partial_{y'}\Phi(x,y)]=\partial_{y'}(w\circ\Phi)(x,y)=0 .
\]
Hence $T_\xi S_{\mathrm{reg}}\subset\ker Dw(\xi)$. Since $Dw(\xi):\R^3\to\R$ is linear and nonzero,
$\dim\ker Dw(\xi)=3-1=2$, and also 
$\dim T_\xi S_{\mathrm{reg}}=2$, we obtain 
\begin{equation}\label{eq:sreg-tangent}
T_\xi S_{\mathrm{reg}}=\ker Dw(\xi).
\end{equation}
We call $\xi\in S_{\mathrm{reg}}$ \emph{characteristic} if $H_\xi=T_\xi S_{\mathrm{reg}}$. Since
$H_\xi=\operatorname{span}\{X(\xi),Y(\xi)\}$ has dimension $2$, \eqref{eq:sreg-tangent} gives
\[
\begin{aligned}
H_\xi=T_\xi S_{\mathrm{reg}}\quad&\Longleftrightarrow\quad Dw(\xi)[X(\xi)]=Dw(\xi)[Y(\xi)]=0\\
&\Longleftrightarrow\quad Xw(\xi)=Yw(\xi)=0 .
\end{aligned}
\]
Since $X(\xi),Y(\xi),Z(\xi)$ is a basis of $T_\xi\mathbb H^1$, $Dw(\xi)\neq0$ if and only if
$(Xw(\xi),\allowbreak Yw(\xi),\allowbreak Zw(\xi))\neq(0,0,0)$. Therefore, for $\xi\in S$ we have
\begin{equation}\label{eq:characteristic-point}
\xi \text{ is a characteristic point of } S_{\mathrm{reg}}
\quad\Longleftrightarrow\quad Xw(\xi)=Yw(\xi)=0\ \text{ and }\ Zw(\xi)\neq0 .
\end{equation}

\begin{theorem}\label{thm:two-branch-criterion}
Let Assumptions~\ref{ass:two-branches} hold with $d_1,d_2\in C^2(U)$. For $T\in(0,\infty]$ and a curve
$\gamma:[0,T)\to U$ with $\gamma(0)\in\Sigma_H(\nu)$, whose restriction to every $[0,\tau]\subset[0,T)$ is a
generalised characteristic of $\nu$, we set
\begin{equation}\label{eq:criterion-regular-times}
E_\gamma:=\{t\in[0,T):\ \gamma(t)\notin\Sigma_H(\nu)\} .
\end{equation}
The following are equivalent:
\begin{enumerate}
\item $E_\gamma=\varnothing$ for every such $\gamma$.
\item $S_{\mathrm{reg}}{}=\{x\in S:\ D(d_1-d_2)(x)\neq0\}$ has no characteristic point.
\item $Zd_1(x)=Zd_2(x)$ for every $x\in S$ with $\nabla_Hd_1(x)=\nabla_Hd_2(x)$.
\end{enumerate}
Moreover, $E_\gamma$ has no accumulation point in $[0,T)$ for every such $\gamma$, and for every
$q\in S_{\mathrm{reg}}\setminus\Sigma_H(\nu)$ there are such a $\gamma$ and $T_*\in(0,T)$ with $\gamma(T_*)=q$ and $E_\gamma=\{T_*\}$.
\end{theorem}

\begin{proof}
We first prove that (2) and (3) are equivalent. Since $w=d_1-d_2$, we have $(Xw,Yw)=\nabla_Hd_1-\nabla_Hd_2$
and $Zw=Zd_1-Zd_2$. Hence, by \eqref{eq:characteristic-point}, for $x\in S$ we have
\begin{equation}\label{eq:criterion-char}
\begin{aligned}
&x\ \text{is a characteristic point of } S_{\mathrm{reg}}\\
&\qquad\Longleftrightarrow\quad \nabla_Hd_1(x)=\nabla_Hd_2(x)\ \text{ and }\ Zd_1(x)\neq Zd_2(x) .
\end{aligned}
\end{equation}
Therefore (2) holds if and only if $Zd_1(x)=Zd_2(x)$ for every $x\in S$ with $\nabla_Hd_1(x)=\nabla_Hd_2(x)$,
which is (3).

We now prove that every such $\gamma$ satisfies
\begin{equation}\label{eq:criterion-claim}
\gamma\in C^1([0,T)),\quad \dot\gamma=p_*(\gamma)^\sharp,\quad \gamma(t)\in S,\quad Dw(\gamma(t))\neq0
\quad\text{for every } t\in[0,T).
\end{equation}
Since $\gamma(0)\in\Sigma_H(\nu)$, Proposition~\ref{prop:two-branch-characterisation} gives $\gamma(0)\in S$ and
$\nabla_Hd_1(\gamma(0))\neq\nabla_Hd_2(\gamma(0))$, that is, $(Xw,Yw)(\gamma(0))\neq0$, and so also 
$Dw(\gamma(0))\neq0$. By the assumptions on $\gamma$ and Proposition~\ref{prop:two-branch-sticking}, $\gamma$ is a $C^1$
solution of \eqref{eq:two-branch-flow} with $\gamma(t)\in S$ for $t\in[0,T)$. It remains to prove that $Dw(\gamma(t))\neq0$, that is, $(Xw,Yw,Zw)(\gamma(t))\neq0$, for
$t\in[0,T)$. By \eqref{eq:two-branch-pstar} we have $p_*^\sharp=aX+bY$, where
$a:=\frac12(Xd_1+Xd_2)$ and $b:=\frac12(Yd_1+Yd_2)$ belong to $C^1(U)$. On $U$ we have
\begin{equation}\label{eq:criterion-Fw}
p_*^\sharp w=\langle p_*,\nabla_Hd_1-\nabla_Hd_2\rangle=\tfrac12\bigl(|\nabla_Hd_1|^2-|\nabla_Hd_2|^2\bigr)=0 .
\end{equation}
Applying $X$, $Y$ and $Z$ to \eqref{eq:criterion-Fw}, and using $[X,Y]=Z$ and $[X,Z]=[Y,Z]=0$, we get
\begin{equation}\label{eq:criterion-Fw-diff}
\begin{aligned}
p_*^\sharp(Xw)&=-(Xa)\,Xw-(Xb)\,Yw-b\,Zw,\\
p_*^\sharp(Yw)&=-(Ya)\,Xw-(Yb)\,Yw+a\,Zw,\\
p_*^\sharp(Zw)&=-(Za)\,Xw-(Zb)\,Yw
\end{aligned}
\qquad\text{on } U .
\end{equation}
Since $\dot\gamma=p_*^\sharp(\gamma)$, we have $\frac{d}{dt}(Ww)(\gamma(t))=\bigl(p_*^\sharp(Ww)\bigr)(\gamma(t))$
for $W\in\{X,Y,Z\}$, and so, by \eqref{eq:criterion-Fw-diff}, $t\mapsto(Xw,Yw,Zw)(\gamma(t))$ solves a
linear system $\dot v=A(t)v$ with $A$ continuous on $[0,T)$. Since $Dw(\gamma(0))\neq0$, uniqueness for
linear systems gives $Dw(\gamma(t))\neq0$ for every $t\in[0,T)$, which proves \eqref{eq:criterion-claim}.

For every such $\gamma$ we now obtain
\begin{equation}\label{eq:criterion-E}
\begin{aligned}
E_\gamma&=\{t\in[0,T):\ \nabla_Hd_1(\gamma(t))=\nabla_Hd_2(\gamma(t))\}\\
&=\{t\in[0,T):\ \gamma(t)\ \text{is a characteristic point of } S_{\mathrm{reg}}\} .
\end{aligned}
\end{equation}
The first equality follows from $\gamma(t)\in S$ and Proposition~\ref{prop:two-branch-characterisation}(2).
For the second, let $\nabla_Hd_1(\gamma(t))=\nabla_Hd_2(\gamma(t))$, that is, $Xw(\gamma(t))=Yw(\gamma(t))=0$.
Since $(Xw,Yw,Zw)(\gamma(t))\neq0$ by \eqref{eq:criterion-claim}, we get $Zw(\gamma(t))\neq0$, and so
$\gamma(t)$ is a characteristic point of $S_{\mathrm{reg}}$ by \eqref{eq:criterion-char}. The opposite
inclusion follows directly from \eqref{eq:criterion-char}.

To see  that (2) implies (1), notice that  if $S_{\mathrm{reg}}$ has no characteristic point, then \eqref{eq:criterion-E}
gives $E_\gamma=\varnothing$ for every such $\gamma$.

It remains to prove that (1) implies (2), as well as the last assertion of the theorem. We first construct,
for $q\in S_{\mathrm{reg}}\setminus\Sigma_H(\nu)$, such a $\gamma$ with $E_\gamma=\{T_*\}$, which also
gives that (1) implies (2), and then we prove that $E_\gamma$ has no accumulation point.

Let $q\in S_{\mathrm{reg}}\setminus\Sigma_H(\nu)$. Since $p_*^\sharp$ is a $C^1$ vector field on $U$, by the
Picard--Lindel\"of theorem there are $\varepsilon_0>0$ and a unique $\eta\in C^1((-\varepsilon_0,\varepsilon_0);U)$ with
\[
\dot\eta(t)=p_*(\eta(t))^\sharp,\qquad \eta(0)=q .
\]
For such $\eta$ there is $\varepsilon\in(0,\varepsilon_0]$ with
\begin{equation}\label{eq:criterion-crossing}
\eta(t)\in S\quad\text{for } |t|<\varepsilon,\qquad
\eta(t)\in\Sigma_H(\nu)\quad\text{for } 0<|t|<\varepsilon,\qquad
\eta(0)=q\notin\Sigma_H(\nu).
\end{equation}
To see this, notice that, since $\dot\eta=p_*(\eta)^\sharp$, we have
$\frac{d}{dt}f(\eta(t))=(p_*^\sharp f)(\eta(t))$ for $f\in\{w,Xw,Yw\}$. For $f=w$, by \eqref{eq:criterion-Fw}
we get $w(\eta(t))=w(q)=0$, that is, $\eta(t)\in S$, for $|t|<\varepsilon_0$. Since $q\in S\setminus\Sigma_H(\nu)$,
we have $\nabla_Hd_1(q)=\nabla_Hd_2(q)$, that is, $Xw(q)=Yw(q)=0$, and so, because $Dw(q)\neq0$, we get
$Zw(q)\neq0$. Hence, for $f=Xw$ and $f=Yw$, \eqref{eq:criterion-Fw-diff} gives
\[
\frac{d}{dt}\Big|_{t=0}(Xw,Yw)(\eta(t))=Zw(q)\,\bigl(-b(q),\ a(q)\bigr),
\]
where $|(-b(q),a(q))|=|p_*(q)|=|\nabla_Hd_1(q)|=1$. Since $(Xw,Yw)(\eta(0))=0$ and $Zw(q)\neq0$, the latter
gives $\varepsilon\in(0,\varepsilon_0]$ with $(Xw,Yw)(\eta(t))\neq0$, that is,
$\nabla_Hd_1(\eta(t))\neq\nabla_Hd_2(\eta(t))$, and so $\eta(t)\in\Sigma_H(\nu)$, for $0<|t|<\varepsilon$.
This proves \eqref{eq:criterion-crossing}.

We now construct $\gamma$ with $E_\gamma=\{T_*\}$. Let $\eta$ and $\varepsilon$ be as in
\eqref{eq:criterion-crossing}, fix $\delta\in(0,\varepsilon)$, and set
\[
T:=\delta+\varepsilon,\qquad T_*:=\delta,\qquad \gamma(t):=\eta(t-\delta),\quad t\in[0,T).
\]
For $t\in[0,T)$ we have $\dot\gamma(t)=\dot\eta(t-\delta)=p_*(\gamma(t))^\sharp$, and
$\gamma(0)=\eta(-\delta)\in S$ by \eqref{eq:criterion-crossing}. Hence $\gamma$ is a $C^1$ solution of
\eqref{eq:two-branch-flow} with $x_0=\gamma(0)$, and so, by Proposition~\ref{prop:two-branch-flow}(3),
the restriction of $\gamma$ to every $[0,\tau]\subset[0,T)$ is a generalised characteristic of $\nu$.
Moreover, $\gamma(0)=\eta(-\delta)\in\Sigma_H(\nu)$, since $0<\delta<\varepsilon$. For $t\in[0,T)\setminus\{T_*\}$ we have $0<|t-\delta|<\varepsilon$, hence
$\gamma(t)=\eta(t-\delta)\in\Sigma_H(\nu)$ by \eqref{eq:criterion-crossing}, while
$\gamma(T_*)=\eta(0)=q\notin\Sigma_H(\nu)$. By \eqref{eq:criterion-regular-times} we have $E_\gamma=\{T_*\}$.

We prove that (1) implies (2). If (2) does not hold, there is a characteristic point $q$ of
$S_{\mathrm{reg}}$, and $q\notin\Sigma_H(\nu)$ by \eqref{eq:criterion-char} and
Proposition~\ref{prop:two-branch-characterisation}(2). Hence the curve $\gamma$ above has
$E_\gamma=\{T_*\}\neq\varnothing$, and so (1) does not hold.

We prove that $E_\gamma$ has no accumulation point in $[0,T)$. Let $\gamma:[0,T)\to U$ be such a curve and let
$t_0\in E_\gamma$. Then $t_0>0$, since $\gamma(0)\in\Sigma_H(\nu)$, and $q:=\gamma(t_0)\in S_{\mathrm{reg}}\setminus\Sigma_H(\nu)$
by \eqref{eq:criterion-claim}. Since $\dot\gamma=p_*(\gamma)^\sharp$, the map $t\mapsto\gamma(t_0+t)$ solves
$\dot\eta=p_*(\eta)^\sharp$, $\eta(0)=q$, for $|t|<\min\{t_0,T-t_0\}$. By the uniqueness of $\eta$, \eqref{eq:criterion-crossing}
gives $\varepsilon\in(0,\min\{t_0,T-t_0\}]$ with
\begin{equation}\label{eq:criterion-isolated}
E_\gamma\cap(t_0-\varepsilon,t_0+\varepsilon)=\{t_0\}.
\end{equation}
By the first equality in \eqref{eq:criterion-E}, $E_\gamma$ is closed in $[0,T)$, and so an accumulation point of
$E_\gamma$ would belong to $E_\gamma$, which contradicts \eqref{eq:criterion-isolated}, and this completes the proof. 
\end{proof}

\subsection{Loss and persistence of singularity: two examples in \texorpdfstring{$\mathbb H^1$}{H\textonesuperior}}\label{subsec:examples}

\noindent In this subsection we compare the results of Subsection~\ref{subsec:criterion} with the Euclidean case,
and we give two examples in $\mathbb H^1$. In the first one, Proposition~\ref{prop:two-branch-example},
condition (2) of Theorem~\ref{thm:two-branch-criterion} fails, and in the second one,
Example~\ref{ex:two-branch-persistence}, it holds.

\begin{remark}\label{rem:two-branch-criterion}
The differential inclusion
\[
\dot\gamma(t)\in\bigl\{p^\sharp:\ p\in D_H^+\nu(\gamma(t))\bigr\}\qquad\text{for a.e. } t
\]
allows, at each time $t$, any choice of $p\in D_H^+\nu(\gamma(t))$, and so several curves satisfying it may
issue from the same point. If $d_1,d_2\in C^2(U)$, as in Theorem~\ref{thm:two-branch-criterion}, this does not
happen for curves issuing from $S$. Indeed, let $x_0\in S$ and let $\gamma_i:[0,T_i)\to U$, $i=1,2$, be absolutely
continuous on every compact interval, with $\gamma_i(0)=x_0$, satisfying the above differential inclusion for
a.e.\ $t\in[0,T_i)$. By Proposition~\ref{prop:two-branch-sticking} we have
\[
\gamma_i(t)\in S\qquad\text{and}\qquad \dot\gamma_i(t)=p_*(\gamma_i(t))^\sharp\qquad\text{for every }
t\in[0,T_i),
\]
that is, $p=p_*(\gamma_i(t))$ is the only possible choice in the above differential inclusion. Since $p_*^\sharp$
is a $C^1$ vector field on $U$, the Picard--Lindel\"of theorem gives $\gamma_1=\gamma_2$ on
$[0,\min\{T_1,T_2\})$. Hence from every $x_0\in S$ there issues exactly one such curve, namely the solution of
$\dot\gamma=p_*(\gamma)^\sharp$, $\gamma(0)=x_0$, given by Proposition~\ref{prop:two-branch-flow}.
\end{remark}

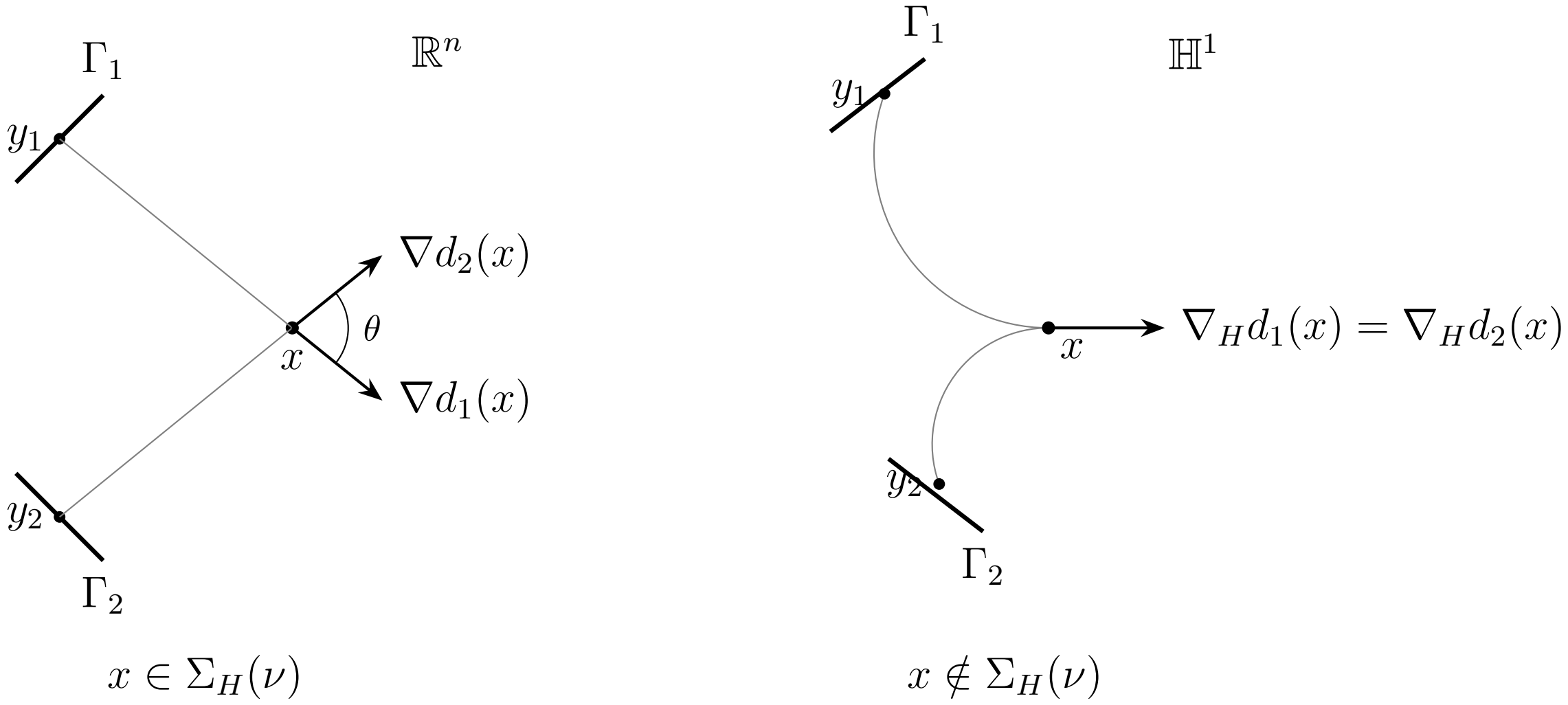
\begin{figure}[htb]
\centering
\begin{tikzpicture}[scale=1.4,>=Stealth]
  \begin{scope}
    \node at (1.0,1.9) {$\mathbb R^n$};
    \draw[very thick] (-1.9,1.0) -- (-1.3,1.6) node[above] {$\Gamma_1$};
    \draw[very thick] (-1.9,-1.0) -- (-1.3,-1.6) node[below] {$\Gamma_2$};
    \fill (-1.6,1.3) circle (0.04) node[left] {$y_1$};
    \fill (-1.6,-1.3) circle (0.04) node[left] {$y_2$};
    \fill (0,0) circle (0.045) node[below=2pt] {$x$};
    \draw[gray] (-1.6,1.3) -- (0,0);
    \draw[gray] (-1.6,-1.3) -- (0,0);
    \draw[->,thick] (0,0) -- (0.62,-0.5) node[right] {$\nabla d_1(x)$};
    \draw[->,thick] (0,0) -- (0.62,0.5) node[right] {$\nabla d_2(x)$};
    \draw (0.3,-0.24) arc (-39:39:0.38);
    \node at (0.55,0) {\footnotesize $\theta$};
    \node at (-0.6,-2.4) {$x\in\Sigma_H(\nu)$};
  \end{scope}
  \begin{scope}[xshift=5.2cm]
    \node at (1.0,1.9) {$\mathbb H^1$};
    \draw[very thick] (-1.5,1.35) -- (-0.85,1.85) node[above] {$\Gamma_1$};
    \draw[very thick] (-1.1,-0.9) -- (-0.45,-1.4) node[below] {$\Gamma_2$};
    \draw[gray] ([shift={(0,1.2)}]-200:1.2) arc (-200:-90:1.2);
    \draw[gray] ([shift={(0,-0.8)}]200:0.8) arc (200:90:0.8);
    \fill ([shift={(0,1.2)}]-200:1.2) circle (0.04) node[left] {$y_1$};
    \fill ([shift={(0,-0.8)}]200:0.8) circle (0.04) node[left] {$y_2$};
    \fill (0,0) circle (0.045) node[below right=-1pt] {$x$};
    \draw[->,thick] (0,0) -- (0.8,0) node[right] {$\nabla_Hd_1(x)=\nabla_Hd_2(x)$};
    \node at (-0.3,-2.4) {$x\notin\Sigma_H(\nu)$};
  \end{scope}
\end{tikzpicture}
\caption{Minimising geodesics from distinct boundary points $y_1\in\Gamma_1$, $y_2\in\Gamma_2$ to
$x\in S$. In $\R^n$ (left) they reach $x$ from different directions. In
$\mathbb H^1$ (right, projection to the $(x,y)$-plane) they may reach $x$ with the same horizontal
velocity, differing in curvature.}
\label{fig:euclid-vs-heisenberg}
\end{figure}

In the Euclidean case, that is for $G=\R^n$, Propositions~\ref{prop:two-branch-characterisation}
and~\ref{prop:two-branch-flow}, Corollary~\ref{cor:two-branch-coalescence} and
Proposition~\ref{prop:two-branch-sticking} hold with the same proofs. Moreover, in $\R^n$ every point of
$S$ belongs to $\Sigma_H(\nu)$ when $\Gamma_1\cap\Gamma_2=\varnothing$, so that the situation of
Theorem~\ref{thm:two-branch-criterion} cannot occur, see Figure~\ref{fig:euclid-vs-heisenberg}. Indeed, let $x\in S$ and, for $i=1,2$, let
$y_i\in\Gamma_i$ with $|x-y_i|=d_i(x)$. Since $d_i\in C^1(U)$ and $y_i\notin U$, the function
$z\mapsto|z-y_i|-d_i(z)$ is $C^1$ on $U$ and attains its minimum $0$ at $z=x$, hence
\[
\nabla d_i(x)=\frac{x-y_i}{|x-y_i|}=\frac{x-y_i}{d_i(x)},\qquad i=1,2 .
\]
Since $d_1(x)=d_2(x)$, we get $\nabla d_1(x)-\nabla d_2(x)=\frac{y_2-y_1}{d_1(x)}$. If
$\Gamma_1\cap\Gamma_2=\varnothing$, then $y_1\neq y_2$, hence $\nabla d_1(x)\neq\nabla d_2(x)$, and so
$x\in\Sigma_H(\nu)$ by Proposition~\ref{prop:two-branch-characterisation}(2), for every $x\in S$. Therefore, by
Proposition~\ref{prop:two-branch-flow}(1), for every $x_0\in S$, every solution $\gamma:[0,T)\to U$ of
$\dot\gamma=p_*(\gamma)^\sharp$, $\gamma(0)=x_0$, satisfies
\[
\gamma(t)\in\Sigma_H(\nu)\qquad\text{for every } t\in[0,T) .
\]
The latter is the local counterpart of \cite[Theorem~2]{ACNS13} (the
curve in \cite{ACNS13} is defined on $[0,\infty)$, since it is constructed in all of $\Omega$ and not only in $U$), which reads as follows: Let
$\Omega\subset\R^n$ be open, let $x_0\in\Omega$, and let $\gamma:[0,\infty)\to\Omega$ be the unique
Lipschitz curve with $\gamma(0)=x_0$ satisfying
$\dot\gamma(t)\in D^+d_{\partial\Omega}(\gamma(t))$ for a.e.\ $t\ge0$ \cite[Corollary~1]{ACNS13}.
Then
\[
\gamma(t_0)\in\Sigma(d_{\partial\Omega})\ \Longrightarrow\ \gamma(t)\in\Sigma(d_{\partial\Omega})\qquad\text{for every } t\ge t_0 .
\]

In $\mathbb H^1$ the counterpart of \eqref{eq:intro-invariance} may fail. Let $x\in S$ and, for $i=1,2$, let
$y_i\in\Gamma_i$ with $d_{CC}(x,y_i)=d_i(x)$. Then $\nabla_Hd_i(x)$ is the horizontal velocity at $x$ of a
minimising geodesic from $y_i$ to $x$, and two such geodesics, issued from distinct points $y_1$, $y_2$, may
reach $x$ with the same horizontal velocity, differing in curvature, see Figure~\ref{fig:euclid-vs-heisenberg}. At such a point
$\nabla_Hd_1(x)=\nabla_Hd_2(x)$, hence $x\notin\Sigma_H(\nu)$ by
Proposition~\ref{prop:two-branch-characterisation}(2). If moreover $x\in S_{\mathrm{reg}}$, the last
assertion of Theorem~\ref{thm:two-branch-criterion} gives a curve $\gamma$ with
$\gamma(0)\in\Sigma_H(\nu)$ and $\gamma(T_*)=x\notin\Sigma_H(\nu)$, whose restriction to $[0,T_*]$ is a
generalised characteristic of $\nu$.
Proposition~\ref{prop:two-branch-example} exhibits a domain in which the latter happens at $x=0$. In this domain we have
$\nabla_Hd_1(0)=\nabla_Hd_2(0)$ and $Zd_1(0)=-k\neq k=Zd_2(0)$, so that $0$ is a characteristic point of
$S_{\mathrm{reg}}$.

\begin{proposition}\label{prop:two-branch-example}
Let $k>0$, $0<\ell<2\pi/k$, $0<r<\min\bigl\{\ell,\frac{1-\cos k\ell}{k}\bigr\}$, $R_0>\ell+r$, and
\[
y_\pm:=\Bigl(\frac{\sin k\ell}{k},\ \pm\frac{1-\cos k\ell}{k},\ \pm\frac{k\ell-\sin k\ell}{2k^2}\Bigr),
\qquad
\Omega:=B_{R_0}(0)\setminus\bigl(\overline{B_r(y_+)}\cup\overline{B_r(y_-)}\bigr).
\]
Then $\Omega$ is bounded and open, $0\in\Omega$, and there is an open set $U\subset\Omega$ with $0\in U$ such
that Assumptions~\ref{ass:two-branches} hold with $\Gamma_1:=\partial B_r(y_+)$,
$\Gamma_2:=\partial B_r(y_-)$ and $d_1,d_2\in C^\infty(U)$, and $0$ is a characteristic point of
$S_{\mathrm{reg}}$. Consequently, there are a curve
$\gamma:[0,T)\to U$ as in Theorem~\ref{thm:two-branch-criterion} and $T_*\in(0,T)$ with $\gamma(T_*)=0$ and $E_\gamma=\{T_*\}$.
\end{proposition}

\begin{proof}
Notice that the open set $\Omega$ is bounded. The proof relies on the fact that $y_\pm$ are
the endpoints of two minimising geodesics issued from $0$, which we introduce first.

For $s\in\R$ let $\gamma_{\pm k}$ be the horizontal curve given by
\begin{equation}\label{eq:two-branch-geodesic}
\gamma_{\pm k}(s):=\Bigl(\frac{\sin ks}{k},\ \pm\frac{1-\cos ks}{k},\ \pm\frac{ks-\sin ks}{2k^2}\Bigr),\qquad k\neq0,
\end{equation}
see e.g.\ \cite[Section~2.4.1]{LeDonne} (see also \cite[Section~2]{Mon00} and \cite[Section~3]{AR04}). Since
$\dot\gamma_{\pm k}(s)=\bigl(\cos ks,\pm\sin ks,\pm\frac{1-\cos ks}{2k}\bigr)$, and the third component of
$\cos(ks)X\pm\sin(ks)Y$ at $(x,y,z)=\gamma_{\pm k}(s)$ is $-\frac y2\cos ks\pm\frac x2\sin ks=\pm\frac{1-\cos ks}{2k}$, we have
\begin{equation}\label{eq:two-branch-geodesic-dot}
\dot\gamma_{\pm k}(s)=\cos(ks)\,X(\gamma_{\pm k}(s))\pm\sin(ks)\,Y(\gamma_{\pm k}(s)).
\end{equation}
Hence, for $s_1\le s_2$ we have
\begin{equation}\label{eq:example-arclength}
\operatorname{Length}_{CC}\bigl(\gamma_{\pm k}|_{[s_1,s_2]}\bigr)=\int_{s_1}^{s_2}\sqrt{\cos^2ks+\sin^2ks}\,ds=s_2-s_1 .
\end{equation}
Notice also that $\gamma_{\pm k}$ minimises the length between its endpoints on $[0,2\pi/k]$, see
e.g.\ \cite[Section~2.4.1]{LeDonne}, and so
\begin{equation}\label{eq:example-minimizing}
d_{CC}(\gamma_{\pm k}(s_1),\gamma_{\pm k}(s_2))=|s_1-s_2|\qquad\text{for } s_1,s_2\in[0,2\pi/k].
\end{equation}
For $y\in\mathbb H^1$ set $d_y:=d_{CC}(\cdot,y)$. We have $\gamma_{\pm k}(0)=0$ and
$\gamma_{\pm k}(\ell)=y_\pm$, so that, since $\ell<2\pi/k$, \eqref{eq:example-minimizing} gives
\begin{equation}\label{eq:example-d0-y}
d_0(y_+)=d_0(y_-)=\ell ,
\end{equation}
and so, since $r<\ell$, we have $0\notin\overline{B_r(y_\pm)}$, hence $0\in\Omega$. Moreover, by the triangle
inequality, $d_0\le d_0(y_\pm)+r=\ell+r<R_0$ on $\overline{B_r(y_\pm)}$. Since
$|x^{(1)}-y^{(1)}|\le d_{CC}(x,y)$ for $x,y\in\mathbb H^1$, and by the assumption on $r$, we have
\[
d_{CC}(y_+,y_-)\ge|y_+^{(1)}-y_-^{(1)}|=\frac{2(1-\cos k\ell)}{k}>2r .
\]
Hence the closed balls $\overline{B_r(y_\pm)}$ are disjoint and contained in $B_{R_0}(0)$, and so
$\partial\Omega=\partial B_{R_0}(0)\cup\Gamma_1\cup\Gamma_2$.
Next we prove that
\begin{equation}\label{eq:example-dist-Gamma}
d_{CC}\bigl(x,\partial B_r(y_\pm)\bigr)=d_{y_\pm}(x)-r,\qquad x\in\Omega .
\end{equation}
Let $x\in\Omega$. For $z\in\partial B_r(y_\pm)$ we have $d_{CC}(x,z)\ge d_{y_\pm}(x)-d_{y_\pm}(z)=d_{y_\pm}(x)-r$,
hence $d_{CC}(x,\partial B_r(y_\pm))\ge d_{y_\pm}(x)-r$. For the reverse inequality, let $c$ be a minimising
geodesic from $y_\pm$ to $x$ with $d_{CC}(c(s),c(t))=|s-t|$ for $s,t\in[0,d_{y_\pm}(x)]$. Since $x\in\Omega$,
we have $r<d_{y_\pm}(x)$, and so $d_{y_\pm}(c(r))=r$, that is, $c(r)\in\partial B_r(y_\pm)$, and
$d_{CC}(c(r),x)=d_{y_\pm}(x)-r$, which gives $d_{CC}(x,\partial B_r(y_\pm))\le d_{y_\pm}(x)-r$.
Now, set 
\[
d_\pm:=d_{y_\pm}-r,\qquad \rho:=\tfrac12(R_0-\ell+r)>0 .
\]
Since $\partial\Omega=\partial B_{R_0}(0)\cup\partial B_r(y_+)\cup\partial B_r(y_-)$,
by \eqref{eq:example-dist-Gamma} we have
\[
\nu=\min\{d_{CC}(\cdot,\partial B_{R_0}(0)),d_+,d_-\}\qquad\text{on }\Omega ,
\]
and for $x\in\Omega\cap B_\rho(0)$, we have 
\[
d_\pm(x)\le d_0(x)+d_0(y_\pm)-r=d_0(x)+\ell-r<R_0-d_0(x)\le d_{CC}(x,\partial B_{R_0}(0)),
\]
by the triangle inequality, \eqref{eq:example-d0-y} and $d_0(x)<\rho$.
Hence
\begin{equation}\label{eq:two-branch-example-rep}
\nu=\min\{d_+,d_-\}\qquad\text{on }\Omega\cap B_\rho(0).
\end{equation}
By \cite[Theorem~3.1]{HZ15}, see also \cite[Section~3]{Mon00}, $d_0\in C^\infty(\mathbb H^1\setminus\mathcal Z)$, $\mathcal Z:=\{(0,0,z):\ z\in\R\}$,
and since $d_y(x)=d_0(y^{-1}x)$ by left-invariance, we have
\begin{equation}\label{eq:example-smooth}
d_y\in C^\infty(\mathbb H^1\setminus y\mathcal Z),\qquad y\in\mathbb H^1 .
\end{equation}
We set
\[
U:=\bigl(\Omega\cap B_\rho(0)\bigr)\setminus(y_+\mathcal Z\cup y_-\mathcal Z).
\]
Then $U$ is open, $0\in U$ since $y_\pm\mathcal Z=\{x:\ x^{(1)}=y_\pm^{(1)}\}$ and $y_\pm^{(1)}\neq(0,0)$, and
$d_\pm\in C^\infty(U)$ by \eqref{eq:example-smooth}. By \eqref{eq:example-dist-Gamma} and \eqref{eq:two-branch-example-rep}, Assumptions~\ref{ass:two-branches} hold in
$U$ with $d_1=d_+$, $d_2=d_-$, and \eqref{eq:two-branch-eikonal} reads
\begin{equation}\label{eq:example-eikonal}
|\nabla_Hd_+|=|\nabla_Hd_-|=1\qquad\text{on } U .
\end{equation}
It remains to prove that $0$ is a characteristic point of $S_{\mathrm{reg}}$, that is, that $w:=d_+-d_-$
satisfies $w(0)=Xw(0)=Yw(0)=0$ and $Zw(0)\neq0$.

Since $\gamma_{\pm k}(0)=0\in U$ and $U$ is open, there is $s_0\in(0,\ell)$ with $\gamma_{\pm k}(s)\in U$
for $s\in[0,s_0]$. For $s\in[0,s_0]$, by \eqref{eq:example-minimizing} and $\gamma_{\pm k}(\ell)=y_\pm$, we have
\begin{equation}\label{eq:example-d-along}
d_\pm(\gamma_{\pm k}(s))=d_{y_\pm}(\gamma_{\pm k}(s))-r=\ell-s-r .
\end{equation}
Differentiating \eqref{eq:example-d-along} in $s$, by \eqref{eq:two-branch-geodesic-dot} we get
\[
\begin{aligned}
-1&=\cos(ks)\,Xd_\pm(\gamma_{\pm k}(s))\pm\sin(ks)\,Yd_\pm(\gamma_{\pm k}(s))\\
&=\bigl\langle\nabla_Hd_\pm(\gamma_{\pm k}(s)),(\cos ks,\pm\sin ks)\bigr\rangle .
\end{aligned}
\]
Since both vectors in the latter inner product have norm $1$, we get
\begin{equation}\label{eq:example-grad-c}
\nabla_Hd_\pm(\gamma_{\pm k}(s))=-(\cos ks,\ \pm\sin ks),\qquad s\in[0,s_0].
\end{equation}
Taking $s=0$ in \eqref{eq:example-d-along} and \eqref{eq:example-grad-c} gives
\[
d_\pm(0)=\ell-r,\qquad Xd_\pm(0)=-1,\qquad Yd_\pm(0)=0 ,
\]
hence $w(0)=Xw(0)=Yw(0)=0$.

Since $\dot\gamma_{\pm k}(0)=X(0)$ by \eqref{eq:two-branch-geodesic-dot}, differentiating the second component
of \eqref{eq:example-grad-c} at $s=0$ we obtain
\[
XYd_\pm(0)=\frac{d}{ds}\Big|_{s=0}Yd_\pm(\gamma_{\pm k}(s))=\frac{d}{ds}\Big|_{s=0}(\mp\sin ks)=\mp k .
\]
Applying $Y$ to \eqref{eq:example-eikonal}, that is, to $(Xd_\pm)^2+(Yd_\pm)^2=1$ on $U$, we get
\[
(Xd_\pm)\,YXd_\pm+(Yd_\pm)\,YYd_\pm=0\qquad\text{on }U .
\]
At $0$, since $Xd_\pm(0)=-1$ and $Yd_\pm(0)=0$, the latter gives $YXd_\pm(0)=0$. Hence
\begin{equation}\label{eq:example-Zd}
Zd_\pm(0)=XYd_\pm(0)-YXd_\pm(0)=\mp k ,
\end{equation}
so that $Zw(0)=-2k\neq0$. Therefore $0$ is a characteristic point of $S_{\mathrm{reg}}$, and, since
$d_\pm\in C^2(U)$, Theorem~\ref{thm:two-branch-criterion} with $q=0$ gives $\gamma$ and $T_*$, and this completes the proof.
\end{proof}

\begin{example}\label{ex:two-branch-persistence}
Let $A>0$, $h\ge2A^2$ and
\[
\Omega:=\{(x,y,z)\in\mathbb H^1:\ |x|<A,\ |y|<A,\ |z|<h\},
\]
\[
U:=\{(x,y,z)\in\Omega:\ x>A/2,\ y>A/2,\ |z|<h/2\},
\]
and let
\[
\Gamma_1:=\{(A,y,z):\ |y|\le A,\ |z|\le h\},\qquad \Gamma_2:=\{(x,A,z):\ |x|\le A,\ |z|\le h\}
\]
be two faces of $\Omega$. We prove that the distance $\nu=d_{CC}(\cdot,\partial\Omega)$ from the whole boundary satisfies
\begin{equation}\label{eq:box-nu}
\nu=\min\{d_1,d_2\}\quad\text{on }U,\qquad\text{where}\quad d_1(x,y,z):=A-x,\quad d_2(x,y,z):=A-y .
\end{equation}

Let $c=(c_1,c_2,c_3):[0,T]\to\mathbb H^1$ be a horizontal curve, $\dot c=a_1X(c)+a_2Y(c)$. Since
$X=\partial_x-\frac y2\partial_z$ and $Y=\partial_y+\frac x2\partial_z$, the first two components give
$a_1=\dot c_1$, $a_2=\dot c_2$, and so we have
\begin{equation}\label{eq:box-length}
\operatorname{Length}_{CC}(c)=\int_0^T|(\dot c_1,\dot c_2)|\,dt\ge\max\bigl\{|c_1(T)-c_1(0)|,\ |c_2(T)-c_2(0)|\bigr\}.
\end{equation}
Let $\xi=(x,y,z)\in U$. If $c:[0,T]\to\mathbb H^1$ is a horizontal curve with $c(0)=\xi$ and $c(T)\in\Gamma_1$,
then $c_1(T)=A$, and \eqref{eq:box-length} gives $\operatorname{Length}_{CC}(c)\ge A-x$. Hence
$d_{CC}(\xi,\Gamma_1)\ge A-x$. On the other hand, the curve $c(t):=\xi\cdot(t,0,0)=(x+t,\,y,\,z-\tfrac{ty}2)$,
$t\in[0,A-x]$, satisfies $\dot c=X(c)$, hence it is horizontal with $\operatorname{Length}_{CC}(c)=A-x$, and
$c(A-x)=(A,\,y,\,z-\tfrac{(A-x)y}2)\in\Gamma_1$, because $|y|<A$ and
$|z-\tfrac{(A-x)y}2|\le|z|+\tfrac{A^2}2<\tfrac h2+\tfrac h4<h$. Hence $d_{CC}(\xi,\Gamma_1)=A-x=d_1(\xi)$, and
in the same way, we obtain $d_{CC}(\xi,\Gamma_2)=A-y=d_2(\xi)$.

Let now $q=(x',y',z')\in\partial\Omega\setminus(\Gamma_1\cup\Gamma_2)$, so that $x'=-A$, $y'=-A$ or $|z'|=h$,
and let $c:[0,T]\to\mathbb H^1$ be a horizontal curve with $c(0)=\xi$ and $c(T)=q$. If $x'=-A$ or $y'=-A$, then \eqref{eq:box-length} gives
$\operatorname{Length}_{CC}(c)\ge A+x>A$ or $\operatorname{Length}_{CC}(c)\ge A+y>A$. If $|z'|=h$, we claim that
$\operatorname{Length}_{CC}(c)>A/2$. Otherwise, by \eqref{eq:box-length}, for $t\in[0,T]$ we have
\[
|(c_1,c_2)(t)|\le|(x,y)|+\int_0^t|(\dot c_1,\dot c_2)|\,ds\le\sqrt2A+\tfrac A2<2A ,
\]
Moreover, the third component of $\dot c=\dot c_1X(c)+\dot c_2Y(c)$ gives $\dot c_3=\frac12(c_1\dot c_2-c_2\dot c_1)$,
and so, by the Cauchy--Schwarz inequality and \eqref{eq:box-length}, we have
\[
h-|z|\le|z'-z|\le\int_0^T|\dot c_3|\,dt\le\tfrac12\int_0^T|(c_1,c_2)|\,|(\dot c_1,\dot c_2)|\,dt
\le A\operatorname{Length}_{CC}(c)\le\tfrac{A^2}2\le\tfrac h4 ,
\]
which contradicts $|z|<h/2$. Taking the infimum over $c$, we get $d_{CC}(\xi,q)\ge A/2>A-x=d_1(\xi)$ for every
$q\in\partial\Omega\setminus(\Gamma_1\cup\Gamma_2)$. Since $d_{CC}(\xi,\Gamma_i)=d_i(\xi)$ for $i=1,2$, we get
$\nu(\xi)=d_{CC}(\xi,\partial\Omega)=\min\{d_1(\xi),d_2(\xi)\}$, which proves \eqref{eq:box-nu}.

By \eqref{eq:box-nu} and since $d_{CC}(\cdot,\Gamma_i)=d_i$ on $U$, Assumptions~\ref{ass:two-branches} hold with
$d_1,d_2\in C^\infty(U)$. Here $w=d_1-d_2=y-x$, hence $S=\{x=y\}\cap U$, and
\[
Dw=(-1,1,0)\neq0,\qquad Xw=\partial_xw-\tfrac y2\,\partial_zw=-1 ,
\]
so that $S_{\mathrm{reg}}=S$ and $S_{\mathrm{reg}}$ has no characteristic point. Hence condition (2) of
Theorem~\ref{thm:two-branch-criterion} holds, and so every $\gamma:[0,T)\to U$ as in that theorem satisfies
$\gamma(t)\in\Sigma_H(\nu)$ for every $t\in[0,T)$.
\end{example}

\section{Homotopy equivalence: comparison with the Euclidean and Riemannian case}\label{sec:topology}

Let $\Omega$ be a bounded open set, and $\nu:=d_{CC}(\cdot,\partial\Omega)$ when $\Omega\subset\mathbb H^1$, as in
Section~4. For a bounded open subset $\Omega$ of a complete Riemannian manifold, following \cite{ACNS13}, we denote by $d_{\partial\Omega}$  the
Riemannian distance from $\partial\Omega$ and
\[
\Sigma(d_{\partial\Omega}):=\{x\in\Omega:\ d_{\partial\Omega}\text{ is not differentiable at }x\}.
\]
By \cite[Theorem~6]{ACNS13}, $\Omega$ has the homotopy type of $\Sigma(d_{\partial\Omega})$. We recall the three
properties (a), (b), (c) of the generalised characteristics of $d_{\partial\Omega}$ used in the proof of
\cite[Theorem~6]{ACNS13}.

For $x\in\Omega$ let $\gamma_x$ be the generalised characteristic of $d_{\partial\Omega}$ issued from $x$, that
is, the Lipschitz curve with
\[
\gamma_x(0)=x,\qquad \dot\gamma_x(t)\in D^+d_{\partial\Omega}(\gamma_x(t))\quad\text{for a.e. } t\ge0 ,
\]
where covectors are identified with vectors through the Riemannian metric. The inclusion above is the Riemannian
counterpart of the differential inclusion $\dot\gamma(t)\in\{p^\sharp:\ p\in D_H^+\nu(\gamma(t))\}$ for a.e.\ $t\ge0$.
The three properties are:
\begin{enumerate}
\item[(a)] For every $x\in\Omega$, $\gamma_x:[0,\infty)\to\Omega$ exists and is unique, see
\cite[Theorem~4]{ACNS13}, and $(x,t)\mapsto\gamma_x(t)$ is continuous on $\Omega\times[0,\infty)$, see the
proof of \cite[Theorem~6]{ACNS13}, which relies on \cite[Lemma~1]{ACNS13}.
\item[(b)] There is $T>0$ with $\gamma_x(T)\in\Sigma(d_{\partial\Omega})$ for every $x\in\Omega$, see formula
(40) in the proof of \cite[Theorem~6]{ACNS13}, where $T$ can be taken equal to $2\operatorname{diam}\Omega$.
\item[(c)] If $\gamma_x(t_0)\in\Sigma(d_{\partial\Omega})$ for some $t_0\ge0$, then
$\gamma_x(t)\in\Sigma(d_{\partial\Omega})$ for every $t\ge t_0$, see \cite[Theorem~5]{ACNS13}.
\end{enumerate}
In the proof of \cite[Theorem~6]{ACNS13}, these properties show that $H(x,t):=\gamma_x(tT)$, with $T$ as
in (b), satisfies the assumptions of \cite[Lemma~2]{ACNS13}: by (a) $H$ is continuous on
$\Omega\times[0,1]$, by (b) $H(\Omega\times\{1\})\subset\Sigma(d_{\partial\Omega})$, and by (c)
$H\bigl(\Sigma(d_{\partial\Omega})\times[0,1]\bigr)\subset\Sigma(d_{\partial\Omega})$.
Our aim is to show that, in the particular sub-Riemannian case of the Heisenberg group $\mathbb H^1$, (a) is not
available, (b) holds only in a weaker form, and (c) can fail.

\medskip\noindent Let now $\Omega\subset\mathbb H^1$. By Theorem~\ref{thm:step2-distance}, for every
$x_0\in\Omega$ there is a piecewise generalised characteristic of $\nu$ issued from $x_0$, as given in
Corollary~\ref{cor:global-piecewise-branch}. These curves take the place of the generalised characteristics
$\gamma_x$ of $d_{\partial\Omega}$, and $\Sigma_H(\nu)$ takes the place of $\Sigma(d_{\partial\Omega})$.

Property (c) can fail. Let $\Omega$, $U$, $\gamma:[0,T)\to U$ and $T_*\in(0,T)$ be as in Proposition~\ref{prop:two-branch-example}. Then
$\gamma$ is as in Theorem~\ref{thm:two-branch-criterion} and $E_\gamma=\{T_*\}$, that is,
\[
\gamma(t)\in\Sigma_H(\nu)\quad\text{for } t\in[0,T)\setminus\{T_*\},\qquad \gamma(T_*)=0\notin\Sigma_H(\nu).
\]
Let $\tilde\gamma:[0,\infty)\to\Omega$ be a piecewise generalised characteristic issued from $\gamma(0)$,
which exists by Theorem~\ref{thm:step2-distance}, and set
\[
T':=\sup\{t\ge0:\ \tilde\gamma([0,t])\subset U\}\in(0,\infty].
\]
On $[0,T')$, $\tilde\gamma$ takes values in $U$, is locally Lipschitz and satisfies
$\dot{\tilde\gamma}(t)\in\{p^\sharp:\ p\in D_H^+\nu(\tilde\gamma(t))\}$ for a.e.\ $t$, and $\tilde\gamma(0)=\gamma(0)\in S$, since $\gamma(0)\in\Sigma_H(\nu)\cap U$ by the
choice of $\gamma$ and $U\setminus S\subset\mathbb H^1\setminus\Sigma_H(\nu)$ by
Proposition~\ref{prop:two-branch-characterisation}. So, by  Remark~\ref{rem:two-branch-criterion}, we see that 
\[
\tilde\gamma=\gamma\qquad\text{on } [0,\min\{T,T'\}).
\]
If $T'<T$, then $\tilde\gamma(T')=\gamma(T')\in U$ by continuity, and, since $U$ is open,
$\tilde\gamma([0,t])\subset U$ for some $t>T'$, which contradicts the definition of $T'$. Hence $T'\ge T>T_*$, and
\begin{equation}\label{eq:sec5-c-fails}
\tilde\gamma(0)=\gamma(0)\in\Sigma_H(\nu),\qquad \tilde\gamma(T_*)=\gamma(T_*)\notin\Sigma_H(\nu),
\end{equation}
and this shows that (c) can fail for the piecewise generalised characteristics of
Corollary~\ref{cor:global-piecewise-branch}.

Property (b) holds only in the weaker form of Theorem~\ref{thm:finite-time-hit-singular}: for every
$x_0\in\Omega$ and every piecewise generalised characteristic $\gamma$ issued from $x_0$,
\[
\gamma(\tau_\Sigma(x_0))\in\Sigma_H(\nu)\qquad\text{for some } \tau_\Sigma(x_0)\in[0,R-\nu(x_0)],\qquad
\text{where } R:=\sup_\Omega\nu<\infty .
\]
The time $\tau_\Sigma(x_0)$ depends on $x_0$ and on $\gamma$, and $\gamma$ may leave $\Sigma_H(\nu)$ after
$\tau_\Sigma(x_0)$, since (c) can fail, see, for example, the conditions \eqref{eq:sec5-c-fails} above. Hence Theorem~\ref{thm:finite-time-hit-singular} gives no $T>0$ with
$\gamma(T)\in\Sigma_H(\nu)$ for every $x_0$ and every $\gamma$. In the proof of \cite[Theorem~6]{ACNS13}, instead, (b) follows from (c).

Property (a) is not available. Theorem~\ref{thm:selected-eikonal-branch} and
Corollary~\ref{cor:global-piecewise-branch} give existence only, and uniqueness is proved only in
Remark~\ref{rem:two-branch-criterion}, under the conditions of this remark. In $\R^n$, for the differential inclusion
$\dot\gamma_x(t)\in D^+d_{\partial\Omega}(\gamma_x(t))$, (a) follows from the local semiconcavity of
$d_{\partial\Omega}$ in $\Omega$, see \cite[Proposition~2]{ACNS13}, which gives, by
\cite[Proposition~1(iii)]{ACNS13},
\begin{equation}\label{eq:euclid-monotonicity}
\langle q-p,\,y-x\rangle\le C|y-x|^2\qquad\text{for } p\in D^+d_{\partial\Omega}(x),\ q\in D^+d_{\partial\Omega}(y),
\end{equation}
for all $x,y$ in a ball $B\Subset\Omega$, with $C\ge0$ depending on $B$. For two generalised
characteristics $\gamma_x$, $\gamma_y$ contained in $B$, issued from $x,y\in B$,
\eqref{eq:euclid-monotonicity} with $\gamma_x(t),\gamma_y(t),\dot\gamma_x(t),\dot\gamma_y(t)$ in place of
$x,y,p,q$ and Gronwall's lemma give
\[
|\gamma_y(t)-\gamma_x(t)|\le e^{Ct}|y-x| ,
\]
see \cite[Lemma~1]{ACNS13}. For $y=x$ the last inequality is the uniqueness in (a), and for $y\neq x$ the continuity in (a). In $\mathbb H^1$
the counterpart of \eqref{eq:euclid-monotonicity} is
\[
\big\langle (dL_y)_e^{*}p_y-(dL_x)_e^{*}p_x,\ \exp^{-1}(x^{-1}y)\big\rangle\le C\,d_{CC}(x,y)^2
\quad\text{for } p_x\in D_H^+\nu(x),\ p_y\in D_H^+\nu(y),
\]
see \eqref{eq:monotonicity} in Proposition~\ref{prop:general.semiconcavity}(3), which holds only for
$y=x\cdot h$ with $h\in\mathcal H_e$. For two curves $\gamma$, $\tilde\gamma$ satisfying the differential inclusion
$\dot\gamma(t)\in\{p^\sharp:\ p\in D_H^+\nu(\gamma(t))\}$ we do not a priori have that
$\gamma(t)^{-1}\cdot\tilde\gamma(t)\in\mathcal H_e$. Hence the inequality above cannot be
applied with $x=\gamma(t)$, $y=\tilde\gamma(t)$, and the argument of
\cite[Lemma~1]{ACNS13} does not give the counterpart of $|\gamma_y(t)-\gamma_x(t)|\le e^{Ct}|y-x|$, that is,
\[
d_{CC}(\gamma(t),\tilde\gamma(t))\le e^{Ct}\,d_{CC}(\gamma(0),\tilde\gamma(0)),
\]
which would give the uniqueness and the continuity in (a).

Hence the proof of \cite[Theorem~6]{ACNS13}, which amounts to verifying conditions (a), (b) and (c), does
not apply to $\Sigma_H(\nu)$. Note also that, denoting by $\pi_0(X)$ the set of connected components of $X$,
\cite[Theorem~6]{ACNS13} implies that the map
\[
\pi_0(\Sigma(d_{\partial\Omega}))\to\pi_0(\Omega)
\]
induced by the inclusion $\Sigma(d_{\partial\Omega})\hookrightarrow\Omega$ is a bijection, since in its proof the
inclusion is a homotopy equivalence. In our case, Corollary~\ref{cor:component-meets-singular} guarantees that
$\Sigma_H(\nu)$ meets every connected component of $\Omega$, and therefore we only get that the map
\[
\pi_0(\Sigma_H(\nu))\to\pi_0(\Omega)
\]
induced by the inclusion $\Sigma_H(\nu)\hookrightarrow\Omega$ is surjective.

\medskip\noindent We now consider $M(\Omega)$, the points of $\Omega$ with at least two nearest points on
$\partial\Omega$. For $\Omega\subset\R^n$ let
\begin{equation}\label{eq:M-euclid}
M(\Omega):=\bigl\{x\in\Omega:\ \text{there are } y_1\neq y_2\in\partial\Omega \text{ with }
|x-y_1|=|x-y_2|=d_{\partial\Omega}(x)\bigr\}.
\end{equation}
By \cite[Corollary~3.4.5]{CS04}, $d_{\partial\Omega}$ is differentiable at $x\in\Omega$ if and only if $x$ has
exactly one nearest point on $\partial\Omega$, that is,
\[
M(\Omega)=\Sigma(d_{\partial\Omega}).
\]
Hence, in $\R^n$, \cite[Theorem~6]{ACNS13} is the theorem of Lieutier \cite[Theorem~4.19]{Lie04} which says that $\Omega$ has the homotopy
type of $M(\Omega)$. For $\Omega\subset\mathbb H^1$ let
\begin{equation}\label{eq:M-heis}
M(\Omega):=\bigl\{x\in\Omega:\ \text{there are } y_1\neq y_2\in\partial\Omega \text{ with }
d_{CC}(x,y_1)=d_{CC}(x,y_2)=\nu(x)\bigr\}.
\end{equation}
In $\mathbb H^1$ neither $M(\Omega)\subset\Sigma_H(\nu)$ nor $\Sigma_H(\nu)\subset M(\Omega)$ holds for every
$\Omega$, as the next proposition shows.

\begin{proposition}\label{prop:M-vs-Sigma}
\begin{enumerate}
\item If $\Omega$ is as in Proposition~\ref{prop:two-branch-example}, then $0\in M(\Omega)\setminus\Sigma_H(\nu)$,
while the function $z\mapsto\nu(0,0,z)$ is not differentiable at $0$.
\item If $\Omega=B_R(0)\setminus\{0\}$ with $R>0$, then $(0,0,z_0)\in\Sigma_H(\nu)\setminus M(\Omega)$ for
every $z_0\neq0$ with $d_{CC}((0,0,z_0),0)<R/2$.
\end{enumerate}
\end{proposition}

\begin{proof}
We first prove (1).  By
Proposition~\ref{prop:two-branch-example} there are a curve $\gamma$ as in Theorem~\ref{thm:two-branch-criterion} and $T_*\in E_\gamma$ with
$\gamma(T_*)=0$, and so $0\notin\Sigma_H(\nu)$. To see that
$0\in M(\Omega)$, we first compute $\nu(0)$. With $d_\pm=d_{CC}(\cdot,y_\pm)-r$,
\eqref{eq:two-branch-example-rep} and \eqref{eq:example-d0-y} give
\[
\nu(0)=\min\{d_+(0),d_-(0)\}=\ell-r .
\]
Next, let $\gamma_{\pm k}$ be the geodesics \eqref{eq:two-branch-geodesic}, so that $\gamma_{\pm k}(0)=0$ and
$\gamma_{\pm k}(\ell)=y_\pm$. Since $0<\ell-r<\ell<2\pi/k$, we obtain 
\[
d_{CC}\bigl(0,\gamma_{\pm k}(\ell-r)\bigr)=\ell-r,\qquad
d_{CC}\bigl(\gamma_{\pm k}(\ell-r),y_\pm\bigr)=r .
\]
The second equality gives $\gamma_{\pm k}(\ell-r)\in\partial B_r(y_\pm)$, and the first one gives
$d_{CC}(0,\gamma_{\pm k}(\ell-r))=\nu(0)$. Since $\partial B_r(y_+)$ and $\partial B_r(y_-)$ are disjoint
subsets of $\partial\Omega$, see the proof of Proposition~\ref{prop:two-branch-example}, we get that
$0\in M(\Omega)$.
Finally, by the proof of Proposition~\ref{prop:two-branch-example}, $d_\pm\in C^\infty(U)$ for an open set
$U$ with $0\in U$, and $Zd_\pm(0)=\mp k$, see \eqref{eq:example-Zd}. Since $\nu=\min\{d_+,d_-\}$ near $0$ by
\eqref{eq:two-branch-example-rep}, $d_+(0)=d_-(0)$ and $Z=\partial_z$, the function $z\mapsto\nu(0,0,z)$ has
right derivative $-k$ and left derivative $k$ at $0$.

We now prove (2). Let $d_0=d_{CC}(\cdot,0)$ and let $x\in\Omega$ with $d_0(x)<R/2$. For
$y\in\partial B_R(0)$, the triangle inequality gives
\[
d_{CC}(x,y)\ge d_0(y)-d_0(x)=R-d_0(x)>d_0(x) .
\]
Since $\partial\Omega=\partial B_R(0)\cup\{0\}$, the above inequality shows that $0$ is the only
$y\in\partial\Omega$ with $d_{CC}(x,y)=\nu(x)$. Hence
\begin{equation}\label{eq:punctured-ball-nu}
\nu=d_0\qquad\text{on } B_{R/2}(0)\setminus\{0\} ,
\end{equation}
and, taking $x=(0,0,z_0)$, we get $(0,0,z_0)\notin M(\Omega)$.

It remains to prove that $(0,0,z_0)\in\Sigma_H(\nu)$. Since the map $(x,y,z)\mapsto(-x,-y,z)$ is an
isometry of $d_{CC}$ which fixes $0$, for every $t\in\R$ we have 
\[
d_0(-t,0,z_0)=d_0(t,0,z_0),\qquad d_0(0,-t,z_0)=d_0(0,t,z_0) .
\]
Assume by contradiction that $(0,0,z_0)\notin\Sigma_H(\nu)$. Since $(0,0,z_0)\in B_{R/2}(0)\setminus\{0\}$,
\eqref{eq:punctured-ball-nu} and the above show that the functions
\[
t\mapsto\nu\bigl((0,0,z_0)\cdot\exp(tX)\bigr)=\nu(t,0,z_0),\qquad
t\mapsto\nu\bigl((0,0,z_0)\cdot\exp(tY)\bigr)=\nu(0,t,z_0)
\]
are even for $|t|$ small. Since
$(0,0,z_0)\notin\Sigma_H(\nu)$, $X\nu(0,0,z_0)$ and $Y\nu(0,0,z_0)$ exist. Since both functions are even, we
have $X\nu(0,0,z_0)=Y\nu(0,0,z_0)=0$, and so $\nabla_H\nu(0,0,z_0)=0$. On the other
hand, $|\nabla_H\nu(0,0,z_0)|=1$ by Lemma~\ref{lem:eikonal-superdiff}(1), a contradiction, and the proof is
complete.
\end{proof}

\begin{remark}\label{rem:related-results}
On a complete Riemannian manifold, \cite[Theorem~1.5]{Alb15} states that
$\operatorname{cut}(\partial\Omega)\cap\Omega$ has the homotopy type of $\Omega$, where
$\operatorname{cut}(\partial\Omega)$ is the cut locus of $\partial\Omega$, and
$\Sigma(d_{\partial\Omega})\subset\operatorname{cut}(\partial\Omega)$, see \cite[Section~1]{Alb15}. In
$\mathbb H^1$, \cite[Theorem~5.2]{Alb17} is a result of the same type for a set larger than $\Sigma_H(\nu)$.
In particular, for $\Omega\subset\mathbb H^1$ with $C^\infty$ boundary, to which it applies by
\cite[Theorem~2.5 and Example~4.1]{Alb17}, it states that $\Omega$ has the homotopy type of the singular support
$\operatorname{sing\,supp}\nu$ of $\nu$, see \cite[Definition~1.1]{ACS18b}, that is, of the set of the points
of $\Omega$ with no neighbourhood in which $\nu$ is $C^\infty$. Notice that for every bounded open set
$\Omega\subset\mathbb H^1$ we have
\begin{equation}\label{eq:three-singular-sets}
\Sigma_H(\nu)\subset\{x\in\Omega:\ \nu\text{ is not differentiable at }x\}\subset\operatorname{sing\,supp}\nu ,
\end{equation}
where differentiability is meant in the Euclidean sense. The first inclusion in
\eqref{eq:three-singular-sets} is strict for the $\Omega$ of Proposition~\ref{prop:two-branch-example}.
Indeed, by Proposition~\ref{prop:M-vs-Sigma}(1), $0\notin\Sigma_H(\nu)$, while $\nu$ is not differentiable at $0$.
Now, the boundary of this $\Omega$ is not of class $C^\infty$, as required above in order to apply
\cite[Theorem~5.2]{Alb17}. However, the nearest points on $\partial\Omega$ of every $x$ near $0$ are near the
two nearest points $\gamma_{\pm k}(\ell-r)$ of $0$, and $\partial\Omega$ is of class $C^\infty$ near these two
points by \eqref{eq:example-smooth}, since $\gamma_{\pm k}(\ell-r)^{(1)}\neq y_\pm^{(1)}$. So, modifying $\Omega$
away from these two points, we obtain a bounded open set $\Omega'$ with $C^\infty$ boundary such that
$d_{CC}(\cdot,\partial\Omega')=\nu$ near $0$, and so the first inclusion in \eqref{eq:three-singular-sets} is
strict also for $\Omega'$. Hence
\cite[Theorem~5.2]{Alb17} concerns a set which is in general larger than
$\Sigma_H(\nu)$.
\end{remark}

In the next proposition we show that, under Assumptions~\ref{ass:two-branches} with
$\Gamma_1\cap\Gamma_2=\varnothing$, every curve $\gamma$ with values in $U$ which satisfies
\eqref{eq:cor37-inclusion} and $\gamma(0)\in S$ remains in $S\subset M(\Omega)$, while it may leave
$\Sigma_H(\nu)$, see Proposition~\ref{prop:two-branch-example}.

\begin{proposition}\label{prop:S-in-M}
Let $\Omega\subset\mathbb H^1$ be a bounded open set, and let Assumptions~\ref{ass:two-branches} hold with $\Gamma_1\cap\Gamma_2=\varnothing$. Then
\begin{equation}\label{eq:S-in-M}
S\subset M(\Omega) .
\end{equation}
Moreover, if $T\in(0,\infty]$ and $\gamma:[0,T)\to U$ is absolutely continuous on every compact interval, with
$\gamma(0)\in S$, and satisfies $\dot\gamma(t)\in\{p^\sharp:\ p\in D_H^+\nu(\gamma(t))\}$ for a.e.\ $t\in[0,T)$,
then $\gamma(t)\in M(\Omega)$ for every $t\in[0,T)$.
\end{proposition}

\begin{proof}
Let $x\in S$. Since $d_{CC}(x,\cdot)$ is continuous, there are $y_1\in\Gamma_1$ and $y_2\in\Gamma_2$ with
\[
d_{CC}(x,y_1)=d_{CC}(x,y_2)=\nu(x),
\]
since $x\in S$, and since $y_1\neq y_2$, we get that $x\in M(\Omega)$.

By Proposition~\ref{prop:two-branch-sticking} and \eqref{eq:S-in-M} we have $\gamma(t)\in S\subset M(\Omega)$ for
every $t\in[0,T)$.
\end{proof}

In particular, Proposition~\ref{prop:S-in-M} suggests that, in $\mathbb H^1$, the set $M(\Omega)$, and not
$\Sigma_H(\nu)$, could play the role of $\Sigma(d_{\partial\Omega})$ in the homotopy equivalence of
\cite[Theorem~6]{ACNS13}. We now consider (b) and (c) with $M(\Omega)$ in place of $\Sigma(d_{\partial\Omega})$,
since (a) does not involve $\Sigma(d_{\partial\Omega})$. Proposition~\ref{prop:S-in-M} is a version of (c) which
is local in space, since it concerns only the curves issued from $S$, and only as long as they stay in $U$,
while Theorem~\ref{thm:step2-distance}(4) is a version of (c) for $\Sigma_H(\nu)$ which is local in time, since
it concerns only small times. We do not know whether (c) holds for all the piecewise generalised
characteristics of $\nu$ in $\Omega$. Property (b), instead, does not hold even in the weaker form of
Theorem~\ref{thm:finite-time-hit-singular}. Indeed, let $\Omega=B_R(0)\setminus\{0\}$ and $x_0:=(0,0,z_0)$ be as
in Proposition~\ref{prop:M-vs-Sigma}(2). As in the proof of Proposition~\ref{prop:M-vs-Sigma}(2), we have
$\nu(x_0\cdot\exp(v))=\nu(x_0\cdot\exp(-v))$ for $v\in V_1$ with $|v|$ small, and so $-p\in D_H^+\nu(x_0)$ for
every $p\in D_H^+\nu(x_0)$. Since $D_H^+\nu(x_0)$ is convex and nonempty, see
Proposition~\ref{prop:general.semiconcavity}(2), we get that $0\in D_H^+\nu(x_0)$. Hence the constant curve
$\gamma(t):=x_0$, $t\ge0$, satisfies (1)--(4) of Theorem~\ref{thm:selected-eikonal-branch} on every interval,
and so it is a piecewise generalised characteristic of $\nu$ issued from $x_0$. By
Proposition~\ref{prop:M-vs-Sigma}(2), $\gamma(t)\notin M(\Omega)$ for every $t\ge0$.

\medskip\noindent We end with an open question, suggested by Proposition~\ref{prop:S-in-M}: does every
bounded open set $\Omega\subset\mathbb H^1$ have the homotopy type of $M(\Omega)$, as in
\cite[Theorem~4.19]{Lie04} for $\Omega\subset\R^n$?

\addtocontents{toc}{\protect\setcounter{tocdepth}{0}}
\section*{Declarations}
\noindent\textbf{Funding.} The author is a postdoctoral fellow of the Research Foundation -- Flanders (FWO) under postdoctoral
grant no.~1210226N.

\noindent\textbf{Acknowledgements.} The author would like to thank Gerassimos Barbatis and Achilles Tertikas for several helpful discussions.

\noindent\textbf{Competing interests.} The author has no competing interests.

\noindent\textbf{Data availability.} No data was used for the research described in the article.

\noindent\textbf{(no) Use of AI tools.} No AI tools were used for the conception of any of the mathematical ideas or of any proof in this paper.

\end{document}